%% file: 2026-11-11-main.tex
\documentclass{amsart}
\usepackage{graphicx,amssymb}
\usepackage{subcaption}
\usepackage[all]{xy}   
\usepackage{hyperref}
\usepackage{verbatim}
\usepackage[dvipsnames]{xcolor}
\usepackage{tikz}
\usetikzlibrary{positioning,shapes,shadows,automata,arrows,decorations,cd, trees,patterns}
\usetikzlibrary{decorations.text, decorations.markings}
\usepackage{forest}
\usepackage{mathrsfs}
\usepackage[noabbrev,nameinlink,capitalise]{cleveref}

\usepackage{amsmath}
\usepackage{amsthm}
\usepackage{thmtools}
\usepackage{thm-restate}

\usepackage{enumitem}
\setlist[enumerate]{itemsep=\smallskipamount}

\usepackage[normalem]{ulem} 

\newtheorem{theorem}{Theorem}[section]
\newtheorem{proposition}[theorem]{Proposition}
\newtheorem{lemma}[theorem]{Lemma}

\newtheorem{corollary}[theorem]{Corollary}
\theoremstyle{definition}
\newtheorem{definition}[theorem]{Definition}
\newtheorem*{definition*}{Definition}

\newtheorem{remark}[theorem]{Remark}

\newtheorem{example}[theorem]{Example}

\let\emph\relax
\DeclareTextFontCommand{\emph}{\bfseries}

\newcommand{\newword}[1]{\textbf{#1}}
\newcommand{\Z}{\mathbb{Z}}
\newcommand{\N}{\mathbb{N}}
\newcommand{\R}{\mathcal{R}}

\newcommand{\C}{\mathfrak{C}}

\newcommand{\CAT}{\mathrm{CAT}}

\newcommand{\myendmarker}{{\dashv}}

\newcommand{\jbout}{\bgroup\markoverwith{\textcolor{RoyalBlue}{\rule[0.5ex]{2pt}{1pt}}}\ULon}

\newcommand{\qstart}{q_{\scriptscriptstyle\text{start}}}
\newcommand{\Qaccept}{Q_{\scriptscriptstyle\text{accept}}}

\newcommand{\emptystring}{\varepsilon}
\newcommand{\seteq}{:=}

\tikzset{initial text={}}
\makeatletter
\tikzstyle{initial by arrow}=   [after node path=
{
  {
    [to path=
    {
      [->,double=none,every initial by arrow]
      ([shift=(\tikz@initial@angle:\tikz@initial@distance)]\tikztostart.\tikz@initial@angle)
          node [shape=rectangle,anchor=\tikz@initial@anchor] {\tikz@initial@text}
        -- (\tikztostart)}]
    edge ()
  }
}]
\makeatother

\input{tikzpictures}

\definecolor{AuditPetrol}{RGB}{0,91,99}

\begin{document}

\title[Rational embeddings of continuous automatic groups]{Rational embeddings of continuous automatic groups}

\author[J.\ Belk]{James Belk}
\address{University of Glasgow}
\email{jim.belk@glasgow.ac.uk}

\author[C.\ Bleak]{Collin Bleak}
\address{University of St Andrews}
\email{cb211@st-andrews.ac.uk}

\author[I.\ Chatterji]{Indira Chatterji}
\address{University of C\^ote d'Azur}
\email{indira.chatterji@math.cnrs.fr}

\author[F.\ Matucci]{Francesco Matucci}
\address{Università di Milano--Bicocca}
\email{francesco.matucci@unimib.it}

\author[D.\ Perego]{Davide Perego}
\address{Karlsruher Institut für Technologie}
\email{dperego9@gmail.com}

\begin{abstract} 
We introduce the notion of continuous normal form to identify classes of continuous (asynchronous) automatic groups, and show that they all embed as subgroups of the rational group $\mathcal{R}_2$ of Grigorchuk, Nekrashevych, and Sushchanski\u\i{}.  We prove closure properties for both the continuous asynchronous automatic groups and the continuous automatic groups, showing they contain finite groups and $\mathbb{Z}$, and are closed under direct and free products and commensurability. We show that virtually torsion-free, cocompactly cubulated groups and Artin groups of finite type admit continuous automatic structures, and Baumslag--Solitar groups admit continuous asynchronous automatic structures; in particular,  these groups embed into the rational group $\mathcal{R}_2$ as well.
\end{abstract}

\maketitle
\tableofcontents

\section{Introduction}

A \newword{compactification} of a discrete group $G$ is an embedding of $G$ as a dense subset of some compact Hausdorff space $G\cup \partial G$, together with a continuous action of $G$ on $G\cup\partial G$ that extends the left action of $G$ on itself.  In this case, the set $\partial G$ is called a \newword{boundary} of~$G$.  Examples of such boundaries include the ends of a group \cite[Chapter 8.2]{Loh}, the Gromov boundary of a $\delta$\mbox{-}hyperbolic group \cite[Chapter~III.H.3]{BrHa}, \cite[Chapter 8.3]{Loh}, and the horofunction boundary of a discrete group~\cite[Chapter~II.8]{BrHa}.

We introduce a new class of boundaries for a discrete group $G$ with finite semigroup generating set $X$ (e.g.\ $X$ could be a symmetric generating set for $G$).  Recall that a \newword{normal form} for $G$ is a set $L\subseteq X^*$ consisting of one word to represent each element of $G$, where $X^*$ is the set of all finite words over~$X$.

There is a natural compactification $X^{\leq\omega}:=X^*\cup X^\omega$ of $X^*$ consisting of all finite and infinite words over~$X$: each finite word is isolated, and at an infinite word the neighborhoods are specified by finite prefixes. We can also put a metric $\rho$ (actually an ultrametric) on $X^{\leq\omega}$ by defining the distance between two distinct words to be~$2^{-n}$, where $n$ is the length of the greatest common prefix of the words.  The balls in this metric are precisely the sets of words that have a given finite prefix, together with singleton sets corresponding to finite words. These are the same as the basic open sets on $X^{\leq \omega}$, so the metric topology determined by $\rho$ is the same as our previously defined topology on~$X^{\leq \omega}$. 

\begin{definition}\label{def:continuous-normal-form}
 A normal form $L$ is \newword{continuous} if the natural action of $G$ on $L$ extends continuously to an action of $G$ on the closure of $L$ in $X^*\cup X^\omega$.  In this case, we refer to the topological boundary $\partial L\subseteq X^\omega$ as a \newword{normal form boundary} of~$G$. 
\end{definition}

For example, if $G$ is a free group then the set $L$ of all finite reduced words is a continuous normal form; the corresponding normal form boundary $\partial L$ is the set of all infinite reduced words, which can be identified with the ends of~$G$.
We are interested in normal form boundaries for automatic groups.  Recall that a group $G$ is \newword{automatic} if it has a normal form $L\subseteq X^*$ which is a regular language, such that the left action of each generator on $L$ can be described by a certain kind of finite-state automaton.  (See Subsection~\ref{ssec:AAA-groups} for the precise definition, as well as a discussion of the more general class of \newword{asynchronous automatic}.)  Such groups were introduced by Epstein, Cannon, Holt, Levy, Paterson, and Thurston \cite{ECHLPT} as a generalization of $\delta$-hyperbolic groups, and have received much attention in the literature---see \cite{Rees} for a modern survey.  We say that a group $G$ is \newword{continuous automatic} if it has an automatic structure $L\subseteq X^*$ which is also a continuous normal form for~$G$.  In this case the normal form boundary $\partial L$ is naturally a follower set in a sofic shift (\Cref{rem:sofic}).

Our first main result is the following.

\begin{theorem}\label{thm:MainTheorem2}
Every continuous asynchronous automatic group (and hence every continuous  automatic group) embeds into the rational group~$\mathcal{R}_2$. \end{theorem}

The group $\mathcal{R}_2$ was defined by Grigorchuk, Nekrashevych, and Sushchanski\u\i{} in~\cite{GNS}, and consists of all homeomorphisms of the Cantor set $\{0,1\}^\omega$ which can be described by asynchronous transducers (see \Cref{sec:transducers-background}).  It is known that $\mathcal{R}_2$ is simple but not finitely generated~\cite{BHMAsyncRational}.  Theorem~\ref{thm:MainTheorem2} is one of the first known connections between the theory of automatic groups introduced by Epstein, Cannon, Holt, Levy, Paterson, and Thurston, and the theory of automata groups introduced by Grigorchuk, Nekrashevych, and Sushchanski\u\i. (See also~\cite{BarAutomaticActions}.)

We prove \Cref{thm:MainTheorem2} by developing a theory of rational homeomorphisms of closed rational sets such as the normal form boundary.  In particular, we show that a homeomorphism of a closed rational set is rational if and only if its graph is accepted by some  deterministic path automaton (\Cref{thm:CharacterizeRationality}), and that the multiplier automata for a continuous asynchronous automatic group can be interpreted in this fashion (\Cref{cor:RationalAction}).  We then show that the group of rational homeomorphisms of a closed rational set is, under certain conditions, isomorphic to~$\mathcal{R}_2$ (\Cref{prop:IsomorphismRationalGroups}).  Finally, we use free products to embed every continuous asynchronous automatic group into a continuous asynchronous automatic group which acts faithfully on its boundary and whose boundary satisfies these conditions (\Cref{cor:EmeddingContinuousAutomatic}).

An embedding of a given group into the rational group can be interesting for a variety of reasons.  For example, concrete realizations of group elements via transducers allow for detailed examination of how these elements act on Cantor space (which in many cases will be a form of boundary for the group), and other properties of the transducers give new avenues for investigation (see, e.g., \cite{BBMHyperbolic,BCO}).  Recently, OpenAI~\cite{BHOpenAI} has claimed the resolution of the famous Boone--Higman conjecture (see \cite{BBMZSurvey}) which asserts that every finitely generated group with solvable word problem embeds into a finitely presented simple group.  Our rational group embeddings may provide a more natural approach to Boone--Higman embeddings.  For example, the rational group embeddings arise from a group's action on its boundary, so that in many cases we may have an embedding into the topological full group of the group's own action on its boundary, which itself may already be finitely presented and simple. For example, a similar strategy was used in \cite{BBMHyperbolic} to obtain Boone--Higman embeddings for hyperbolic groups by the first, second, and fourth authors as well as Matthew Zaremsky.

Specifically, \cite{BBMHyperbolic} describes a symbolic encoding of the horofunction boundary of a hyperbolic group, and proves that the action is by asynchronous transducers.  We can enlarge the hyperbolic group to a topological full group, which is also contained in~$\mathcal{R}_2$, and consists  of all piecewise homeomorphisms of the horofunction boundary that locally agree with elements of the hyperbolic group.  In \cite{BBMZHyperbolic}, it is proven that this topological full group is contracting in $\mathcal{R}_2$, and is therefore finitely presented.  This then embeds into a finitely presented, simple twisted Brin--Thompson group (see \cite{BeZa}).

 The present paper describes a class of boundaries for such groups that have natural symbolic encodings, and any continuous automatic group which acts faithfully on its normal form boundary can be enlarged to a topological full group acting on the same boundary.  The trouble is that such groups need not be contracting, so the proof of finite presentation in \cite{BBMZHyperbolic} does not immediately apply.  If the topological full groups could be shown to be finitely presented, they would presumably embed into finitely presented, simple twisted Brin--Thompson groups, thereby constructing  a new class of Boone--Higman embeddings for continuous automatic groups.  

Note that Neumann and Shapiro have also defined a boundary for any automatic group \cite{NeShEquivalentStructures,NeShGraphsGroups}, obtained by identifying together infinite rays in a prefix-closed regular language that fellow travel.  Their boundary is less likely to be useful for embeddings into the rational group and applications to Boone--Higman embeddings since it is not typically totally disconnected.

Our second main result is that many well-known automatic groups are actually continuous automatic.  For the following theorem, we say that a group $G$ is \newword{cocompactly cubulated} if it acts properly, cocompactly, and cellularly by isometries on a $\CAT(0)$ cubical complex.

\begin{theorem}\label{thm:MainTheorem1}\quad
\begin{enumerate}
    \item Every torsion-free, cocompactly cubulated group is continuous automatic.
    \item Every Artin group of finite type is continuous automatic. In particular, braid groups are continuous automatic.
    \item Every Baumslag--Solitar group is continuous asynchronous automatic.
\end{enumerate}
Thus all of these groups embed into the asynchronous rational group~$\mathcal{R}_2$.
\end{theorem}

The proof of \Cref{thm:MainTheorem1} consists of showing that various known automatic structures are actually continuous normal forms.  In particular, we prove (1) by showing that the automatic structure for torsion-free, cocompactly cubulated groups introduced by Niblo and Reeves \cite{NiReGeometryCubeComplexes} is continuous (\Cref{thm:CubulatedGroups}).  For such groups, we also prove that the corresponding normal form boundary is homeomorphic to a subset of the Roller boundary of the $\CAT(0)$ cube complex (\Cref{rem:ItsTheRollerBoundary}).  We prove (2) by showing the automatic structure of Garside normal forms for Artin groups of finite type introduced by Charney~\cite{CharBiautomaticArtin} is continuous (\Cref{thm:ArtinGroups}).  In this case, the normal form boundary is a certain subshift of finite type, which contains the boundary of the positive monoid introduced by Abbes, Gou\"{e}zel, Jug\'{e}, and Mairesse \cite{AGJM}, and does not seem to have previously appeared in the literature. We prove (3) by showing that the asynchronous automatic structure for Baumslag--Solitar groups introduced by Thurston~\cite[Section~7.4]{ECHLPT} is continuous (\Cref{thm:BSAuto}). None of these classes of groups were previously known to embed into the rational group, though embeddings of the solvable Baumslag--Solitar groups $\mathrm{BS}(1,n)$ were previously given by Bartholdi and \v{S}uni\'{c}~\cite{BaSu}. 

The recurring criterion is \Cref{prop:ContinuityConditionMN}, which turns continuity into a condition on common prefixes of normal forms. We also prove that the classes of continuous automatic groups and continuous asynchronous automatic groups are closed under direct products (\Cref{pro:DirectProduct}), free products (\Cref{thm:free-products-continuous-automatic}), and commensurability (\Cref{pro:AutoCommensurable1,pro:AutoCommensurable2}).  Note that the commensurability result generalizes part~(1) of  \Cref{thm:MainTheorem1} to virtually torsion-free, cocompactly cubulated groups.  Sam Hughes has proven that not all cocompactly cubulated groups are virtually torsion-free~\cite{HugLatticesTrees}, but this hypothesis does hold for cocompactly cubulated groups which are residually finite (see~\cite[III.$\Gamma$ Theorem~1.1(2)]{BrHa}).

While the classes of continuous automatic groups and continuous asynchronous automatic groups are both broad, as we can see from the results above, we still do not know if every (asynchronous) automatic group admits a continuous (asynchronous) automatic structure.  Example \ref{eg:3LanguagesZ2} gives three different automatic structures on $\Z^2$ (actually, they are even biautomatic), two of these are continuous automatic structures, and only one of these has a continuous automatic structure with a faithful $\Z^2$ action on it. 

\subsection*{Acknowledgements and Licence}
We thank Sean O'Brien for suggesting additional historical references for the theory of finite-type Artin groups.

The first and second authors thank Mike Whittaker for helpful conversations on the subject matter.

The third author was partially supported by ANR-GOFR and ANR-GALS, as well as by IUF.

The fourth author is a member of the
Gruppo Nazionale per le Strutture Algebriche, Geometriche e le loro Applicazioni (GNSAGA) of the Istituto Nazionale di Alta Matematica (INdAM)
and of the
PRIN 2022 ``Group theory and its
applications'' research group and gratefully acknowledges the support of the PRIN project 2022-NAZ-0286. Moreover, the fourth author gratefully acknowledges the support of the Università degli Studi di Milano–Bicocca (FA
projects 2023-ATE-0083, 2024-ATE-0423, 2025-ATE-0301, 2026-ATE-0666 “Strutture Algebriche”) and the INdAM project PRR-20260215-165933-591.

The fifth author was supported by the Swiss NSF grant 200020-200400, by the Swiss Government Excellence Scholarships No.\ 2024.0010, and the research project PID2022-138719NAI00 financed by the Spanish Ministry of Science and Innovation.

For the purpose of open access, the authors shall apply a CC BY public copyright Licence to any Author Accepted Manuscript version arising.

\subsection*{Declaration on the use of AI} None of the ideas in this paper were produced in consultation with~AI. We used AI (specifically ChatGPT 5.6 Sol and 6 Astra) for proofreading writing, checking bibliographic information, and spotting minor mathematical errors in proofs.

\section{Automata and automatic groups: Classical background}
\label{sec:automata}

In this section we introduce the various classes of automata that we will need for the proof of \Cref{thm:MainTheorem2}. 

\subsection{Automata in general}
Given a finite set $X$, we let $X^*$ denote the set of all finite words over~$X$, i.e.\ the free monoid generated by~$X$. This includes the identity element~$\varepsilon$, which we call the \newword{empty word}.  
An \newword{automaton} over a monoid $X^*$ is a triple $A=(Q,T,\qstart)$, where:
\begin{enumerate}
    \item $Q$ is a finite set of \newword{states}, which we think of as the vertices of a directed graph.
    \item $T$ is a finite set of \newword{transitions}, which we think of as the edges of the directed graph.  Each transition is labeled by an element from the monoid $X^*$.
    \item $\qstart\in Q$ is a distinguished state called the \newword{start state}.
\end{enumerate}

Given an automaton $A=(Q,T,\qstart)$, we write
\[
q_1 \xrightarrow{\alpha} q_2
\]
to mean that there is a transition in $A$ from state $q_1$ to state $q_2$ with label~$\alpha$.  A \newword{path} in $A$ is a finite sequence
\[
q_0 \xrightarrow{\alpha_1} q_1 \xrightarrow{\alpha_2} \cdots \xrightarrow{\alpha_n} q_n
\]
of states and transitions.  The \newword{label} of such a path is the product $\alpha_1\alpha_2\cdots \alpha_n$.

\subsection{Acceptors over \texorpdfstring{$\boldsymbol{X^*}$}{X*} and \texorpdfstring{$\boldsymbol{X^*\times Y^*}$}{X* x Y*} }
A subset of $X^*$ is called a \newword{language}. An \newword{acceptor} over $X^*$ is a quadruple $A=(Q,T,\qstart,\Qaccept)$, where $(Q,T,\qstart)$ is an automaton over~$X^*$, and $\Qaccept\subseteq Q$ is a set of \newword{accept states}.  See \cref{fig:automata} for an example.  We say that $A$  \newword{accepts} a word $\alpha\in X^*$ if there exists a path in $A$ that begins at the start state, ends at an accept state, and has label~$\alpha$.  The set of all accepted words is the \newword{regular language accepted by~$\boldsymbol{A}$}. Two acceptors over $X^*$ are \newword{equivalent} if they accept the same regular language.

If $X$ and $Y$ are finite alphabets, an \newword{acceptor over $\boldsymbol{X^*\times Y^*}$} is defined similarly, but the transitions are labeled by elements of the direct product $X^*\times Y^*$.  Thus the label for a path  
\[
q_0 \xrightarrow{(\alpha_1,\beta_1)} q_1 \xrightarrow{(\alpha_2,\beta_2)}\cdots \xrightarrow{(\alpha_n,\beta_n)} q_n
\]
is the pair $(\alpha_1\cdots\alpha_n,\beta_1\cdots\beta_n)$.  The set of all pairs in $X^*\times Y^*$ accepted by such an acceptor is called a \newword{rational relation}.  See \cite[Chapter~IV]{Sak} for an introduction to such relations.

\subsection{Simplifying acceptors}\label{subsec:SimplifyingAcceptors}

If $A$ is an acceptor over~$X^*$, we say that $A$ is:
\begin{enumerate}
    \item \newword{trim} if every non-start state lies on at least one path from the start state to an accept state.
    \item \newword{deterministic} if no state $q$ has two distinct transitions $q\xrightarrow{\alpha} q'$ and $q\xrightarrow{\beta} q''$  for which $\alpha$ is a prefix of~$\beta$.
    \item \newword{single-letter} if every transition in $A$ is labeled by an element of~$X$.
\end{enumerate}
Note that a single-letter acceptor is deterministic if and only if the transitions out of each state are labeled by distinct letters.
\begin{figure}
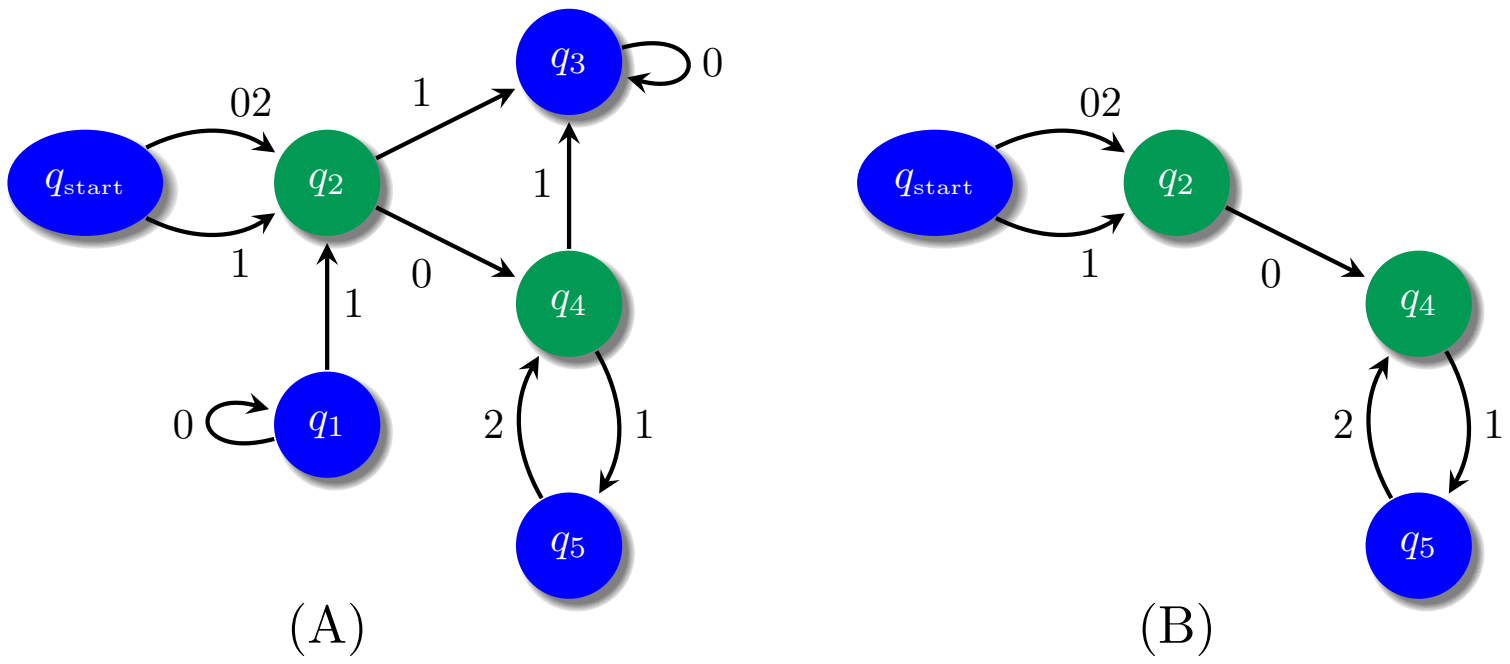
\centering
$\underset{\textstyle\text{(A)}}{\AcceptorNotTrim}$
\qquad
$\underset{\textstyle\text{(B)}}{\AcceptorTrim}$
\caption{(A) An acceptor over $\{0,1,2\}^*$ with six states and ten transitions, where $\Qaccept = \{q_2,q_4\}$. This accepts the regular language consisting of $1$, $10(12)^{n}$, $02$, and $020(12)^{n}$ for $n \in \N$. (B)~An equivalent trim acceptor.}
\label{fig:automata}
\end{figure}
By removing from $A$ any transitions and non-start states that do not lie on a path from the start state to an accept state one obtains an acceptor equivalent to $A$ and trim (see \cref{fig:automata}, this is called trimming).  The following well-known proposition shows that we can also arrange for acceptors to be deterministic and single-letter.

\begin{proposition}\label{prop:NormalizationOfAcceptors}
Given a finite set $X$, every regular language $L\subseteq X^*$ is accepted by some trim, deterministic, single-letter acceptor.
\end{proposition}
\begin{proof}
If $L$ is empty, then the single-state automaton with no transitions or accept states suffices, so assume that $L$ is nonempty.

First observe that we can accept $L$ with an acceptor $A$ whose transitions are labeled by elements of $X\cup\{\varepsilon\}$.  Specifically, such an $A$ can be obtained from any acceptor that accepts $L$ by replacing each transition $q\xrightarrow{x_1x_2\cdots x_n} q'$ labeled by a word of length $n\geq 2$ by a path $q\xrightarrow{x_1} q_1\xrightarrow{x_2}\cdots \xrightarrow{x_{n-1}}q_{n-1}\xrightarrow{x_n}q'$, where $q_1,\ldots,q_{n-1}$ are new non-accept states.

Given such an $A$, we will define a new acceptor $A'=(Q',T',\qstart',\Qaccept')$ which is equivalent to $A$, but is deterministic and single-letter.  For each $\alpha\in X^*$, let
\[
Q(\alpha) = \{q\in Q\mid \text{there is a path in $A$ from $\qstart$ to $q$ labeled $\alpha$}\}.
\]
We let $Q'=\{Q(\alpha) \mid \alpha\in X^*\}$, so each state of $Q'$ is a subset of $Q$, of which there are finitely many.  Let $\qstart'=Q(\varepsilon)$, and let $\Qaccept'$ be the collection of all sets in $Q'$ that contain an accept state.  Finally, let $T'$ be the set of all transitions of the form $Q(\alpha)\xrightarrow{x} Q(\alpha x)$ for $\alpha\in X^*$ and $x\in X$.  Note that $Q(\alpha x)=Q(\beta x)$ whenever $Q(\alpha)=Q(\beta)$, so there is exactly one transition starting from each state in $Q'$ labeled by each element of~$X$.  Then $A'$ is deterministic, and it accepts exactly the same words as~$A$.

Finally, if $A'$ is not trim, we can find an equivalent trim acceptor contained in~$A'$, which will still be deterministic and single-letter.
\end{proof}

The construction of the automaton $A'$ in this proof is known as the \newword{powerset construction}.

\subsection{Deterministic acceptors over \texorpdfstring{$\boldsymbol{X^*\times Y^*}$}{X* x Y*} }

If $X$ and $Y$ are finite alphabets, the definition of a deterministic acceptor over $X^*\times Y^*$ is slightly more involved.  First we introduce a new letter $\myendmarker$ called the \newword{endmarker}, and we consider the expanded alphabets $X_\myendmarker=X\cup \{\myendmarker\}$ and $Y_\myendmarker=Y\cup \{\myendmarker\}$.
A \newword{deterministic acceptor} over $X^*\times Y^*$ is an acceptor $A$ over $X_\myendmarker^*\times Y_\myendmarker^*$
that has the following properties:
\begin{enumerate}
    \item For every state $q$ in~$A$, either all of the transitions from $q$ are labeled by distinct elements of $X_\myendmarker \times \{\varepsilon\}$, or all of the transitions from~$q$ are labeled by distinct elements of $\{\varepsilon\}\times Y_\myendmarker$.  States of the first type are called \newword{$\boldsymbol{X}$-states}, and states of the second type are called \newword{$\boldsymbol{Y}$-states}.
    \item Every element of $X_\myendmarker^*\times Y_\myendmarker^*$ accepted by $A$ has the form $(\alpha\myendmarker,\beta\myendmarker)$ for some $(\alpha,\beta)\in X^*\times Y^*$.
\end{enumerate}
If $A$ is a deterministic acceptor, we refer to the set
\[
R=\{(\alpha,\beta)\in X^*\times Y^* \mid A\text{ accepts }(\alpha\myendmarker,\beta\myendmarker)\}
\]
as the \newword{deterministic rational relation} accepted by~$A$.  Note that $R$ is indeed a rational relation, namely the relation accepted by the acceptor $A'$ over $X^*\times Y^*$ obtained from $A$ by replacing all $(\myendmarker,\varepsilon)$ and $(\varepsilon,\myendmarker)$ labels by $(\varepsilon,\varepsilon)$ labels.

A \newword{synchronous acceptor} over $X^*\times Y^*$ is a deterministic acceptor such that every finite path starting at the start state has transition labels that alternate between $X\times \{ \varepsilon \}$ and $\{ \varepsilon \}\times Y$ until the first endmarker is reached. (This is equivalent to the usual definition of a synchronous acceptor involving labels in $X\times Y$ and padding.  See~\cite[Lemma~7.1.2]{ECHLPT}).  A relation $R\subseteq X^*\times Y^*$ is \newword{synchronous rational} if it is accepted by some synchronous acceptor.

\begin{example}
If $X=\{0\}$ and $Y=\{1\}$, then the relation
\[
\{(0^n,1^{2n}) \mid n\geq 0\}
\]
is deterministic rational but not synchronous rational, while the relation
\[
\{(0^n,1^{2n}) \mid n\geq 0\} \cup \{(0^{2n},1^n) \mid n\geq 0\} 
\]
is rational but not deterministic rational.
\end{example}

\subsection{Automatic and asynchronous automatic groups}\label{ssec:AAA-groups}
If $G$ is a group, a \newword{semigroup generating set} for $G$ is any set $X$ that generates $G$ as a semigroup.  As in \cite[Section~2.1]{ECHLPT}, we allow $X$ to contain repeated generators, which are nonetheless different symbols when $X$ is viewed as an alphabet. There is a canonical surjection $\pi\colon X^*\to G$ that interprets any word over $X$ as an element of~$G$, where the empty word maps to the identity in~$G$.

An \newword{automatic structure} on a group $G$ is a pair $(X,L)$, where $X$ is a finite semigroup generating set for $G$ and $L\subseteq X^*$ is a regular language such that $\pi(L)=G$ and such that for each $x\in X$, the relation
\[
R_x = \{(\alpha,\beta)\in L\times L \mid \pi(\beta)=x\,\pi(\alpha)\}
\]
is synchronous rational as a subset of $X^*\times X^*$.  A group $G$ is \newword{automatic} if it has an automatic structure.  Note in this case that the set $R_g$ is synchronous rational for every $g\in G$.

If we instead require that the relations $R_x$ for $x\in X$ (or equivalently $R_g$ for $g\in G$) are deterministic rational instead of synchronous rational, then $(X,L)$ is called an \newword{asynchronous automatic structure} on~$G$, and $G$ is \newword{asynchronous automatic}.  Every automatic group is asynchronous automatic, but the converse does not hold.  In particular, Thurston proved that the Baumslag--Solitar group $BS(m,n) = \langle x,y \mid yx^m = x^ny\rangle$ is asynchronous automatic for all $m,n \neq0$, but is only automatic if $m=\pm n$ (see \cite[Section~7.4]{ECHLPT}). 

\begin{remark}
Pairs $(X,L)$ for which the relations $R_x$ are only required to be rational are called a ``quasi-automatic structure'', and a group that admits such a structure is a ``quasi-automatic group''. Blanchette has proven that a group is quasi-automatic if and only if it is asynchronous automatic~\cite{Blanche}.
\end{remark}

Note that a language of normal forms for $G$ is simply a language $L\subseteq X^*$ that maps bijectively to~$G$ under~$\pi$.  The following theorem is proven in \cite[Theorem~7.3.2]{ECHLPT}.

\begin{theorem}
Let $G$ be an asynchronous automatic group and let $X$ be a finite semigroup generating set for $G$.  Then there exists a language of normal forms $L\subseteq X^*$ such that $(X,L)$ is an asynchronous automatic structure for~$G$.
\end{theorem}

\begin{figure}
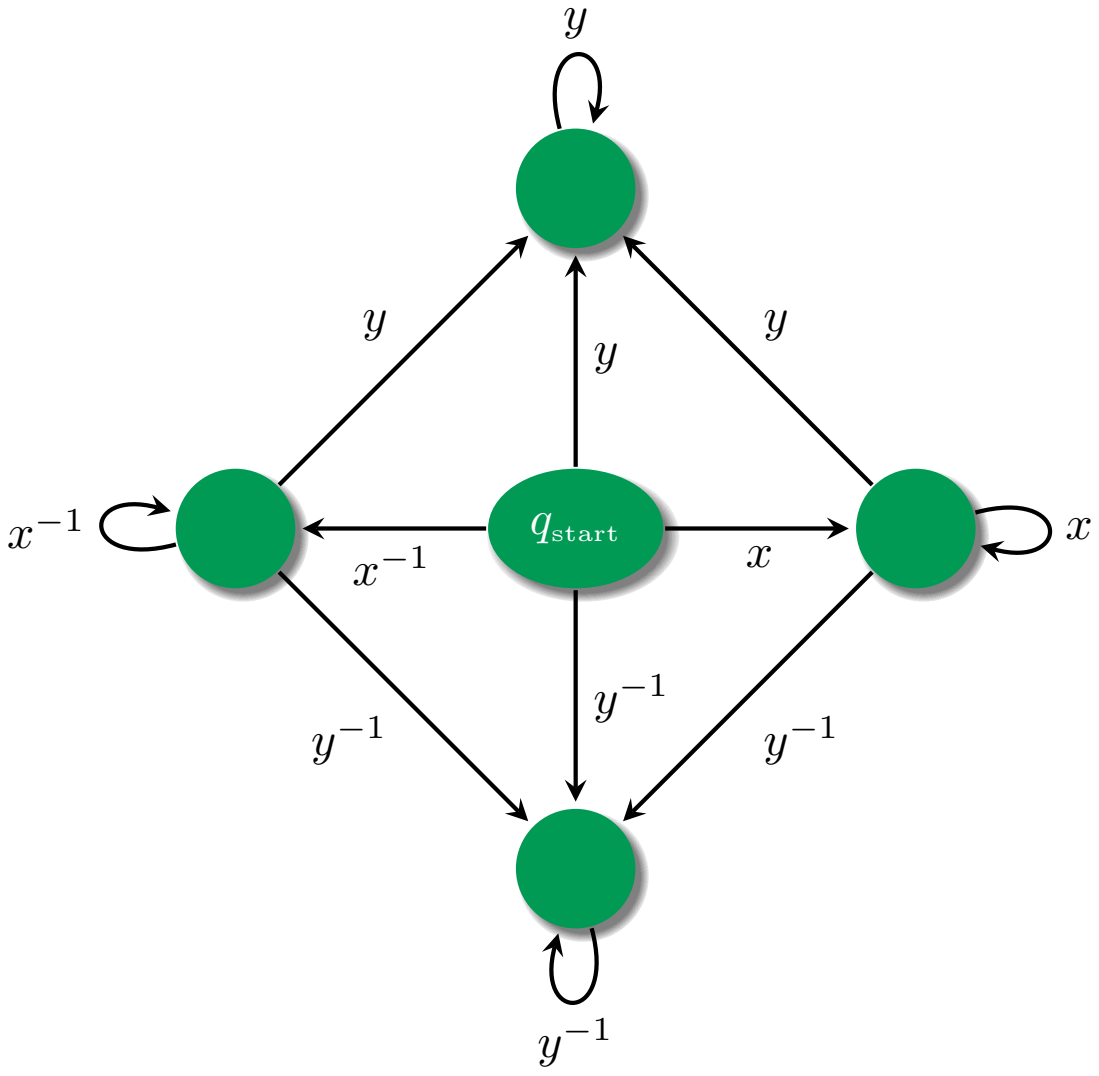
\centering
\NormalFormAcceptor
\caption{A deterministic acceptor for the normal form in \cref{ex:ZxZ-automatic}. Here all the states are accept states.}
\label{fig:ZxZ-automatic}
\end{figure}

\begin{figure}
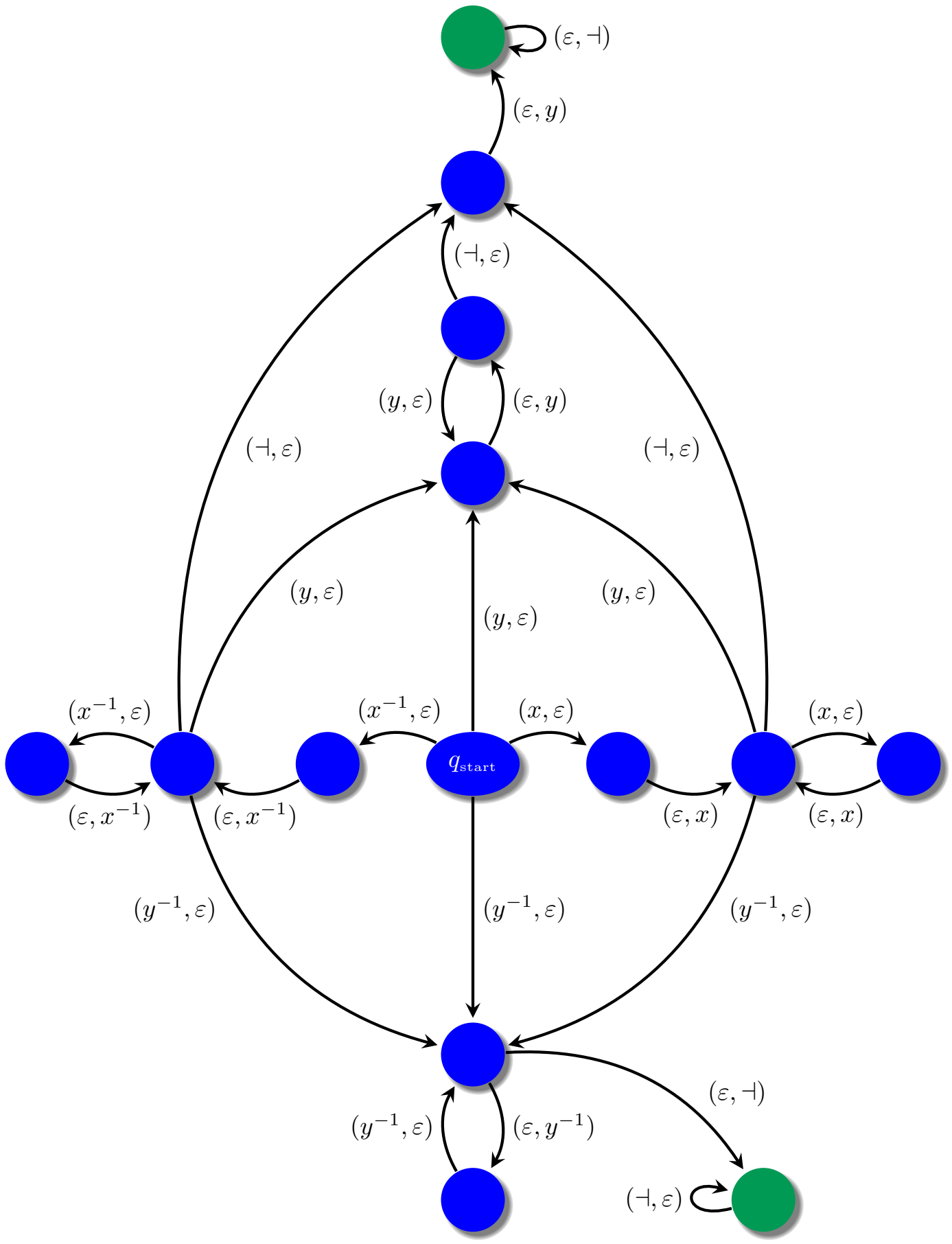
\centering
\SynchronousAcceptor
\caption{The synchronous acceptor for the relation $R_y$ in \cref{ex:ZxZ-automatic}. Here the accept states are in green.}
\label{fig:ZxZ-automatic-2}
\end{figure}

\begin{example} \label{ex:ZxZ-automatic}
Let $G=\langle x,y\mid xy=yx\rangle \cong \Z\times \Z$, and let $X=\{x,y,x^{-1},y^{-1}\}$.  Then the set 
\[
L = \{x^my^n \mid m,n\in\Z\}
\]
is a language of normal forms for~$G$, and is an automatic structure. See \cref{fig:ZxZ-automatic} for the deterministic acceptor of $L$ and \cref{fig:ZxZ-automatic-2} for the synchronous relation 
\[
R_y = \{(x^my^n,x^my^{n+1}) \mid m,n \in \Z \}.
\]
\end{example}

\subsection{Transducers and the rational group}

\label{sec:transducers-background}

Here we briefly review the definition of the rational group $\mathcal{R}_2$, and more generally $\mathcal{R}_X$ for any finite alphabet~$X$, as introduced by Grigorchuk, Nekrashevych, and Sushchanski\u{\i} \cite{GNS}.  In general, the group $\mathcal{R}_X$ acts by homeomorphisms on the Cantor space $\C_X \seteq X^\omega$ of all infinite sequences over a finite alphabet~$X$.

For a fixed finite alphabet $X$ with $|X|=n>1$ a prototypical example of Cantor space is the space $\mathfrak{C}_n$ that arises from the product topology on $X^{\omega}$ where $X$ has the discrete topology.  In this space, the basic open sets consist of the sets $\alpha\C$ defined for $\alpha\in X^*$ as
\[
\alpha\C_n\seteq \{\alpha \zeta\mid \zeta\in \C_n\}
\]
that is, the set of all elements in $\C_n$ that have prefix $\alpha$.  More generally, Brouwer's criteria from \cite{Brouwer1910} states that a nonempty space $Z$ is a Cantor Space if and only if $Z$ is a compact totally disconnected metric space
without isolated points, in which case $Z\cong \{0,1\}^{\omega}$.

An \newword{asynchronous transducer} is an automaton $A$ with the following properties:
\begin{enumerate}
\item The edges of $A$ are labeled by elements of $X\times Y^*$, where $X$ is some finite \textbf{input alphabet} and $Y$ is some finite \newword{output alphabet}.
\item For each state $q$ in $A$ and each $x\in X$, there exists a unique transition starting at $q$ whose label is in $\{x\}\times Y^*$.
\end{enumerate}
A transducer $A$ is \newword{nondegenerate} if there are no directed cycles in $A$ whose edges are all labeled by elements of $X\times \{\varepsilon\}$.  

Every nondegenerate transducer $A$ over $X\times Y^*$ determines a \newword{rational map} $f\colon X^\omega\to Y^\omega$.  Specifically, given any element $\alpha=x_1x_2x_3\cdots$ in $X^\omega$, we find the unique infinite path in $A$ of the form
\[
\qstart \xrightarrow{(x_1,\beta_1)} q_1 \xrightarrow{(x_2,\beta_2)} q_2 \xrightarrow{(x_3,\beta_3)} \cdots,
\]
and then $f(\alpha)$ is the infinite concatenation $\beta_1\beta_2\beta_3\cdots$.  Note that, since $A$ is nondegenerate, infinitely many of the $\beta_i$ must be nonempty, so the concatenation $\beta_1\beta_2\beta_3\cdots$ is indeed an infinite word in~$Y^\omega$.

Grigorchuk, Nekrashevych, and Sushchanski\u{\i} proved that if $X$ is any finite alphabet, then the set of all rational homeomorphisms $X^\omega\to X^\omega$ forms a group under composition~\cite[Theorem~1]{GNS}.  This is the \newword{(asynchronous) rational group}~$\mathcal{R}_X$. It turns out that $\R_X\cong \R_Y$ whenever $|X|,|Y|\geq 2$ \cite[Proposition~3]{GNS}, so up to isomorphism there is only one nontrivial rational group.  Specifically, the canonical version of the rational group is the group $\mathcal{R}_2$ of all rational homeomorphisms $\{0,1\}^\omega\to \{0,1\}^\omega$.

In Section \ref{subsec:GeneralizedTransducers} we will be generalizing transducers and the rational group to the setting of homeomorphisms of closed rational sets, i.e.\ follower sets in sofic shifts (\Cref{rem:sofic}).

\section{Infinite words, transducers, and acceptors}\label{sec:passageInfiniteWords}

While the previous section is mostly made up of background material, the current one presents new material, starting from the definition of a path automaton, which can be seen as a special case of a B\"uchi automaton (\cref{rmk:Buchi}).

In this section we prove \Cref{thm:MainTheorem2}, modulo some additional hypotheses that we will eliminate later on in \Cref{subsec:FreeProducts}, by replacing $G$ with $G*\Z$.  Given a group $G$ with a continuous automatic structure $(X,L)$, we first show that $\partial L$ is a closed rational subset of $X^\omega$, meaning that it is accepted by some finite ``path automaton'' (\cref{prop:BoundaryLanguageAccepted}).  We then develop a theory of generalized rational homeomorphisms of closed rational sets, and prove that $G$ acts on $\partial L$ by generalized rational homeomorphisms (\cref{cor:RationalAction}).  The main technical tool here is a characterization of generalized rational homeomorphisms as those which can be described by deterministic path automata (\cref{thm:CharacterizeRationality}); such automata are closely related to the deterministic acceptors used for multiplication by a generator in the definition of asynchronous automatic groups.  Finally, we prove that the set of generalized rational homeomorphisms of $\partial L$ forms a group (\cref{cor:GeneralizedRationalGroup}), and that this group is typically isomorphic to the rational group~$\mathcal{R}_2$ (\cref{prop:IsomorphismRationalGroups}).

\subsection{Path automata}
Unlike the finite-word acceptors reviewed in the preceding section, the path automata defined here accept infinite paths, with no designated terminal states. The underlying labeled graph can be identical; the acceptance semantics are different.    

We begin by defining a new kind of automaton to accept families of infinite words.  First, observe that if $\{\alpha_n\}$ is a sequence of words in $X^*$, then the infinite concatenation $\alpha_1 \alpha_2\cdots$ lies in $X^{\leq\omega} = X^*\cup X^\omega$, with the product lying in $X^*$ if and only if all but finitely many of the $\alpha_n$'s are empty. 

If $X$ is a finite alphabet, a \newword{path automaton} $A$ over $X^*$ is any automaton whose transitions are labeled by elements of~$X^*$.  In this case, every infinite path
\[
q_0\xrightarrow{\alpha_1} q_1 \xrightarrow{\alpha_2} q_2 \xrightarrow{\alpha_3} \cdots
\]
in $A$ has a corresponding \newword{label} $\alpha_1\alpha_2\alpha_3\cdots$\!, which might lie in $X^*$ or $X^\omega$, depending on whether infinitely many of the $\alpha_i$'s are nonempty. We say that $A$ is \newword{nondegenerate} if every infinite path in $A$ is labeled by an element of $X^\omega$, or equivalently if $A$ has no directed cycles whose transitions are all labeled by the empty word.

We say that a nondegenerate path automaton $A$ \newword{accepts} an infinite word $\alpha\in X^\omega$ if there exists an infinite path in $A$ starting at $\qstart$ whose label is~$\alpha$.  The set of all elements of $X^\omega$ accepted by a nondegenerate path automaton is always closed in the product topology, and is called a \newword{closed rational set}.  (Such sets are referred to simply as ``rational sets'' in \cite[Section~2.6]{GNS}.)

Two nondegenerate path automata over $X^*$ are \newword{equivalent} if they accept the same closed rational set.  A path automaton is \newword{trim} if every non-start state lies on an infinite path that begins at the start state.  It is easy to see that every path automaton is equivalent to a trim path automaton, obtained by removing any non-start states and transitions that do not lie on any infinite path that begins at the start state.

We can also consider path automata over $X^*\times Y^*$ for two finite alphabets $X$ and~$Y$.  Such an automaton is nondegenerate if it has no directed cycles labeled entirely by elements of either $X^*\times \{\emptystring\}$ or $\{\emptystring\}\times Y^*$, in which case every infinite path is labeled by an element of $X^\omega\times Y^\omega$. See, for example, \cref{fig:ex-path-automaton}.  Again, we refer to the subset of $X^\omega \times Y^\omega$ accepted by such an automaton as a closed rational set.

\begin{remark}\label{rmk:Buchi}
Our path automata are a special case of \newword{B\"uchi automata}, which also have a collection $\Qaccept\subseteq Q$ of accept states, and only accept labels for paths starting at $\qstart$ that pass through accept states infinitely often.  The subsets of $X^\omega$ accepted by B\"uchi automata are known as \newword{rational sets}---see \cite{PePi} for a thorough introduction.  A path automaton is just a B\"uchi automaton whose states are all accept states, which forces the corresponding rational set to be closed
(see \cite[Theorem~III.3.9]{PePi}).
\end{remark}

\subsection{Boundaries of regular languages}
We recall that there is a natural topology on $X^{\leq \omega}$, where a basic open set consists of all words that have a given finite prefix, together with singleton sets corresponding to finite words.  Under this topology, a sequence $\{\alpha_n\}$ of finite words converges to an infinite word $\beta$ if and only if each finite prefix of $\beta$ is also a prefix of $\alpha_n$ for all but finitely many~$n$.  This space $X^{\leq \omega}$ is compact and metrizable, see \cref{def:continuous-normal-form}.  

If $L\subseteq X^*$ is a language, the \newword{boundary} of $L$ is the set $\partial L$ of accumulation points of $L$ in~$X^\omega$.  The following proposition describes the boundaries of regular languages.

\begin{proposition}\label{prop:BoundaryLanguageAccepted}
If $L\subseteq X^*$ is a regular language, then $\partial L$ is a closed rational set in $X^\omega$. 
\end{proposition}
\begin{proof}
If $A=(Q,T,\qstart,\Qaccept)$ is any acceptor over $X^*$, we can forget about the accept states to obtain a path automaton $A'=(Q,T,\qstart)$ over~$X^*$.  If $A$ accepts the regular language $L$, we might guess that $A'$ accepts $\partial L$, but this is not exactly right---if we are not careful, $A'$ will not even be nondegenerate. For example, an acceptor may have a reachable loop labeled by the empty word; after forgetting the final states, that loop supports an infinite path with finite label, violating nondegeneracy.

To solve this problem, recall from \cref{prop:NormalizationOfAcceptors} that any regular language $L\subseteq X^*$ is accepted by some trim, single-letter acceptor~$A$.  The corresponding path automaton $A'$ has no transitions labeled by~$\varepsilon$, and is therefore nondegenerate.  Let $E\subseteq X^\omega$ be the closed rational set accepted by~$A'$.  We claim that $E=\partial L$.

Viewing the set $T$ of transitions as an alphabet, we can consider the compact space $T^{\leq \omega} = T^*\cup T^\omega$ of all sequences of transitions in~$A$.  This has a closed subspace $P\subseteq T^{\leq \omega}$ consisting of all finite paths in $A$ from the start state to an accept state, together with all infinite paths in $A$ beginning at the start state.  Since $A$ is trim, every infinite path in $P$ is a limit of finite paths in~$P$, so $P\cap T^*$ is dense in~$P$.  Labeling determines a continuous function $\varphi\colon T^{\leq\omega}\to X^{\leq \omega}$, which satisfies $\varphi(P\cap T^*)=L$ and $\varphi(P\cap T^\omega) = E$.  Since $P$ is compact and $P\cap T^*$ is dense in~$P$, it follows that $L\cup E = \varphi(P)$ is compact and $L$ is dense in $L\cup E$.  Thus $L\cup E$ is precisely the closure of $L$ in $X^{\leq\omega}$, so $E$ must be equal to~$\partial L$. \end{proof}

It is not hard to prove that every closed rational subset $E\subseteq X^\omega$ is the boundary of at least one regular language, namely the set of all finite prefixes of elements of~$E$.  That is, in the language of symbolic dynamics, the closed rational subsets of $X^\omega$ are precisely the follower sets in sofic subshifts. 

\begin{remark}
\label{rem:sofic}
A one-sided sofic shift is a closed, shift-invariant set of sequences presented by a finite labeled directed graph. A follower set specifies the right-infinite continuations allowed after a fixed finite word (or, equivalently, from a specified set of graph states). Closed rational subsets can be presented by the same finite labeled graphs with a distinguished starting state; conversely, the continuations from a state of such a graph form a closed rational set. Allowing a distinguished initial marker $\#$ realizes the initial-state condition in a sofic presentation, and hence every rational subset of $X^\omega$ is a follower set in a sofic subshift over $X\cup \{\#\}$.
\end{remark}

\subsection{Generalized transducers}\label{subsec:GeneralizedTransducers}
Asynchronous transducers are actually a special case of path automata.  In particular, any asynchronous transducer for a rational map $f\colon X^\omega\to Y^\omega$ can be viewed as a path automaton over $X^*\times Y^*$, where the rational subset of $X^\omega\times Y^\omega$ accepted by this automaton is precisely the graph of~$f$.

We will refer to a path automaton $A$ over $X^*\times Y^*$ as a \newword{generalized transducer} if it satisfies the following conditions:
\begin{enumerate}
    \item Each transition of $A$ is labeled by an element of $X\times Y^*$, and
    \item For each state $q$ of $A$ and each $x\in X$, there exists \textit{at most one} transition starting from $q$ whose label is in $\{x\}\times Y^*$.
\end{enumerate}
Such a transducer is \newword{nondegenerate} if there are no directed cycles whose edges are all labeled by elements of $X\times \{\varepsilon\}$.  
Because condition (2) requires at most one transition instead of exactly one transition, a generalized transducer defines only a partial map $X^\omega\to Y^\omega$.  Specifically, if $A$ is a generalized transducer, we can define the corresponding \newword{domain automaton} to be the path automaton obtained from $A$ by replacing each transition label $(x,\beta)\in X\times Y^*$ with simply~$x$.  Assuming $A$ is nondegenerate, this domain automaton accepts some closed rational set $E\subseteq X^\omega$, and the generalized transducer $A$ defines a map $E\to Y^\omega$, which we refer to as the \newword{generalized rational map} determined by~$A$. 

If $E\subseteq X^\omega$ is any closed rational set, the corresponding \newword{generalized rational group} $\mathcal{R}_E$ is the set of all rational homeomorphisms $E\to E$.  We will prove in Subsection~\ref{ssec:genRatGrp} that $\mathcal{R}_E$ forms a group under composition.    In the case where $E$ is the full shift~$X^\omega$, this specializes to the rational group $\mathcal{R}_X$ defined by Grigorchuk, Nekrashevych, and Sushchanski\u{\i}.  In the case where $E$ is an edge shift in~$X^\omega$, this specializes to the rational group for a shift of finite type defined by the first author, the second author, the fourth author, and Matthew Zaremsky in~\cite{BBMHyperbolic}.

\subsection{Deterministic path automata and boundaries of maps}\label{subsec:BoundariesOfMaps}

A path automaton over $X^*\times Y^*$ is \newword{deterministic} if for every state $q$, either all of the transitions from $q$ are labeled by distinct elements of $X\times \{\varepsilon\}$, or all of the transitions from $q$ are labeled by distinct elements of $\{\varepsilon\}\times Y$.  As with deterministic acceptors, we refer to the first kind of state as an \mbox{\newword{$\boldsymbol{X}$-state}}, and the second kind of state as a \newword{$\boldsymbol{Y}$-state}.  A set $E\subseteq X^\omega\times Y^\omega$ which is accepted by a nondegenerate deterministic path automaton is \newword{deterministic rational closed set}.

The following proposition is an analog of \cref{prop:BoundaryLanguageAccepted}, but for functions instead of languages.

\begin{proposition}\label{prop:BoundaryDeterministicRationalGraph}
Let $X$ and $Y$ be finite alphabets, let $L\subseteq X^*$ be a regular language, and let $f\colon L\cup \partial L\to Y^{\leq \omega}$ be a continuous function with $f(L)\subseteq Y^*$ and $f(\partial L)\subseteq Y^\omega$.
\begin{enumerate}
\item If the graph of $f|_L$ is a rational relation in $X^*\times Y^*$, then the graph of $f|_{\partial L}$ is a closed rational set in $X^\omega \times Y^\omega$.
\item Furthermore, if the graph of $f|_L$ is a deterministic rational relation, then the graph of $f|_{\partial L}$ is a deterministic closed rational set.
\end{enumerate}
\end{proposition}
\begin{proof}
We begin by proving (1).  Suppose the graph of $f|_L$ is a rational relation, and let $A=(Q,T,\qstart,\Qaccept)$ be a trim acceptor over $X^*\times Y^*$ that accepts this graph.  Let $A'=(Q,T,\qstart)$ be the path automaton over~$X^*\times Y^*$ that corresponds to~$A$, obtained by forgetting which states are accept states.  As in the proof of \cref{prop:BoundaryLanguageAccepted}, we must modify $A$ to ensure that $A'$ is nondegenerate, which in this case means that no directed cycle in $A'$ is labeled by an element of $(X^*\times\{\emptystring\})\cup (\{\emptystring\}\times Y^*)$.

First suppose that some directed cycle in $A$ is labeled by $(\emptystring,\emptystring)$.  In this case, we can modify $A$ by removing all of the edges of the cycle, and collapsing all of the states of the cycle into a single state.  Repeating as necessary, we obtain a trim acceptor $A$ that accepts the graph of $f|_{L}$ and has no directed cycles labeled $(\emptystring,\emptystring)$.

We claim that $A'$ is nondegenerate. Suppose to the contrary that $A$ has a directed cycle labeled by some element $(\alpha,\emptystring)\in X^*\times \{\emptystring\}$.  That is, there is a state $q$ on the cycle so that going once around starting at $q$ has label $(\alpha,\emptystring)$.    By the previous paragraph, we know that $\alpha\ne \emptystring$.  Since $A$ is trim, there is a path from $\qstart$ to $q$ with some label $(\beta,\beta')$, and some path from $q$ to an accept state with some label $(\gamma,\gamma')$.  Then $f(\beta\alpha^n\gamma) = \beta'\gamma'$ for all $n\geq 0$, so by continuity $f(\beta\overline{\alpha})=\beta'\gamma'$, contradicting the assumption that $f(\partial L)\subseteq Y^\omega$.  We conclude that $A$ has no directed cycles labeled by elements of $X^*\times \{\emptystring\}$, and a similar argument shows that $A$ has no directed cycles labeled by elements of $\{\emptystring\}\times Y^*$, so $A'$ is nondegenerate.

Let $E\subseteq X^{\leq \omega}\times Y^{\leq \omega}$ be the set of all labels of infinite paths in $A'$ starting at~$\qstart$.  As in the proof of \cref{prop:BoundaryLanguageAccepted}, we can consider the compact space $T^{\leq \omega}=T^*\cup T^\omega$, and let $P\subseteq T^{\leq \omega}$ be the closed subspace consisting of all finite paths in $A$ from the start state to an accept state, together with all infinite paths in $A$ beginning at the start state.  Since $A$ is trim, we know that $P\cap T^*$ is dense in~$P$. Let $\varphi\colon T^{\leq \omega}\to X^{\leq\omega}\times Y^{\leq\omega}$ be the labeling map, which is continuous on $P$ since $A'$ is nondegenerate.  Then $\varphi(P\cap T^*)$ is the graph of $f|_L$ and $\varphi(P\cap T^\omega)=E$.  Since $P$ is compact and $P\cap T^*$ is dense in~$P$, the image $\varphi(P)$ is compact and the graph of $f|_L$ is dense in $\varphi(P)$.   But since $f$ is continuous, the graph of $f$ is closed in $X^{\leq\omega}\times Y^{\leq \omega}$, and in particular the graph of $f$ is the closure of the graph of $f|_L$.  We conclude that $\varphi(P)$ is the graph of~$f$, so $E$ is equal to the graph of $f|_{\partial L}$. Then $A'$ is a nondegenerate path automaton that accepts the graph of $f|_{\partial L}$, and therefore the graph of $f|_{\partial L}$ is a closed rational set.

For (2), suppose the graph of $f|_L$ is a deterministic rational relation.  This means that this graph is accepted by some trim, deterministic acceptor $A=(Q,T,\qstart,\Qaccept)$ over $X^*\times Y^*$.  Then $A$ is actually an acceptor over $X_\myendmarker^*\times Y_\myendmarker^*$ which accepts the set
\[
\bigl\{\bigl(\alpha\myendmarker, f(\alpha)\myendmarker\bigr) \;\bigr|\; \alpha\in L\bigr\}.
\]
Let $L\myendmarker = \{\alpha\myendmarker \mid \alpha\in L\}$, and note that $L\myendmarker$ is a regular language with $\partial(L\myendmarker)=\partial L$.  Let $f_\myendmarker\colon L\myendmarker\cup \partial L\to Y_{\myendmarker}^{\leq\omega}$ be the function that maps each $\alpha\myendmarker\in L\myendmarker$ to $f(\alpha)\myendmarker$, and agrees with $f$ on $\partial L$.  Then $f_\myendmarker$ is continuous, $f_\myendmarker(L\myendmarker)\subseteq Y_{\myendmarker}^*$, and $f_\myendmarker(\partial L)\subseteq Y^\omega$.  Furthermore, the graph of $f_\myendmarker|_{L\myendmarker}$ is a rational relation in $X_\myendmarker^*\times Y_\myendmarker^*$, since it is accepted by~$A$.  By part (1), it follows that the graph of $f|_{\partial L}$ is a closed rational set in $X_\myendmarker^\omega \times Y_\myendmarker^\omega$.  Indeed, the path automaton $A'=(Q,T,\qstart)$ is nondegenerate and accepts this graph. 

Now, $A'$ is path automaton over $X_\myendmarker^*\times Y_\myendmarker^*$, whose transitions are labeled by elements of $(X_\myendmarker \times \{\varepsilon\})\cup (\{\varepsilon\}\times Y_\myendmarker)$.   But 
since the graph of $f|_{\partial L}$ is contained in $X^\omega\times Y^\omega$, no infinite path in $A'$ beginning at the start state passes through a transition labeled $(\myendmarker,\varepsilon)$ or  $(\varepsilon,\myendmarker)$.  If we remove all such transitions, we obtain a path automaton $A''$ over $X^*\times Y^*$ which also accepts $f|_{\partial L}$.  Each state of $A''$ is still either an $X$-state or a $Y$-state with distinct outgoing transitions, so $A''$ is deterministic and therefore the graph of $f|_{\partial L}$ is a deterministic closed rational set.
\end{proof}

\subsection{Adding delay}
\label{sec:AddingDelay}
Next we describe a construction that takes a deterministic path automaton $A=(Q,T,\qstart)$ over $X^*\times Y^*$ and defines an equivalent automaton $A^{(n)}$ over $X^*\times Y^*$ whose input in the second coordinate is delayed by $n$ steps.

The construction stores the next $n$ letters on the first (input) tape in a finite queue, so a transition of the original machine is simulated after the input has been read $n$ letters ahead.

To define $A^{(n)}$ we need the following terminology.  A word $\alpha\in X^*$ will be called an \newword{input word} at a state $q\in Q$ if there exists a finite path in~$A$ beginning at~$q$ whose label has the form $(\alpha,\beta)$ for some~$\beta\in Y^*$.  Given $n\geq 1$, the corresponding \newword{delayed automaton} $A^{(n)}$ has the following states:
\begin{enumerate}
\item[(S1)] All pairs $(\qstart,x_1\cdots x_k)$, where $x_1\cdots x_k$ is an input word at $\qstart$ of length less than~$n$, and
\item[(S2)] All pairs $(q,x_1\cdots x_n)$, where $q\in Q$ and $x_1\cdots x_n$ is an input word at $q$ of length~$n$.
\end{enumerate}  
The start state of $A^{(n)}$ is $(\qstart,\varepsilon)$, and $A^{(n)}$ has the following transitions:
\begin{enumerate}
    \item[(T1)] One transition $(\qstart,x_1\cdots x_{k-1})\xrightarrow{(x_k,\varepsilon)}(\qstart,x_1\cdots x_k)$ for each nonempty input word $x_1\cdots x_k$ at $\qstart$ of length at most~$n$.
    \item[(T2)] One transition $(q,x_1\cdots x_n)\xrightarrow{(x_{n+1},\varepsilon)}(q',x_2\cdots x_{n+1})$ for each transition  in $A$ of the form $q\xrightarrow{(x_1,\varepsilon)} q'$ and each input word $x_2\cdots x_{n+1}$ at $q'$ of length~$n$.
    \item[(T3)] One transition $(q,x_1\cdots x_n)\xrightarrow{(\varepsilon,y)}(q',x_1\cdots x_n)$ for each transition in $A$ of the form $q\xrightarrow{(\varepsilon,y)} q'$ and each input word $x_1\cdots x_n$ at $q'$ of length~$n$.
\end{enumerate}

We now show that, under the hypotheses of \Cref{prop:DelayAutomatonEquivalent},
this construction guarantees equivalence for the nondegenerate, trim, deterministic path automata, since the delayed automaton changes the timing of transitions but not the accepted pairs of infinite words.

\begin{proposition}\label{prop:DelayAutomatonEquivalent}
Let $A$ be a nondegenerate, trim, deterministic path automaton over $X^*\times Y^*$.  Then for each $n\geq 1$, the delayed automaton $A^{(n)}$ is nondegenerate, trim, deterministic, and is equivalent to~$A$.
\end{proposition}

\begin{proof}
Observe first that $A^{(n)}$ is indeed deterministic, with each state of type (S1) being an $X$-state, and each state $(q,x_1\cdots x_n)$ of type (S2) being  an \mbox{$X$-state} or $Y$-state depending on whether $q$ is.  In particular, each (S1) state  has at most one outgoing (T1) transition for each element of~$X$, while each (S2) state either has at most one outgoing (T2) transition for each element of~$X$, or at most one outgoing (T3) transition for each element of~$Y$.

Now, every infinite path in $A^{(n)}$ beginning at $(\qstart,\varepsilon)$ has the form
\begin{multline*}
(\qstart,\varepsilon)\xrightarrow{(x_1,\varepsilon)} (\qstart,x_1) \xrightarrow{(x_2,\varepsilon)} (\qstart,x_1x_2) \xrightarrow{(x_3,\varepsilon)} \cdots   \\[3pt]
\cdots \xrightarrow{(x_n,\varepsilon)} (\qstart,\gamma_0)\xrightarrow{(\alpha_1,\beta_1)} (q_1,\gamma_1) \xrightarrow{(\alpha_2,\beta_2)} (q_2,\gamma_2) \xrightarrow{(\alpha_3,\beta_3)} \cdots
\end{multline*}
for some $x_1,\ldots,x_n\in X$ and $q_i\in Q$, where each $\gamma_i\in X^*$ consists of the last $n$ letters of $x_1\cdots x_n \alpha_1\cdots \alpha_i$.
Such a path has the same label as the path
\[
\qstart \xrightarrow{(\mu_1,\nu_1)} q_1 \xrightarrow{(\mu_2,\nu_2)} q_2 \xrightarrow{(\mu_3,\nu_3)} \cdots
\]
in $A$, where for each~$i$ we have $(\mu_i,\nu_i)=(\alpha_i,\beta_i)$ if $(\alpha_i,\beta_i)\in \{\varepsilon\}\times Y$, and $(\mu_i,\nu_i)=(x,\varepsilon)$ if $(\alpha_i,\beta_i)\in X\times \{\varepsilon\}$, where $x$ is the first letter of~$\gamma_{i-1}$.
Conversely, given an infinite path in $A$ as above, we can recover the corresponding path in $A^{(n)}$ by letting $x_1,\ldots,x_n$ be the first $n$ letters of $\mu_1\mu_2\cdots$, letting $\gamma_i$ be first $n$ letters of $\mu_{i+1}\mu_{i+2}\cdots$, letting $(\alpha_i,\beta_i)=(\mu_i,\nu_i)$ if $(\mu_i,\nu_i)\in \{\varepsilon\}\times Y$, and letting $(\alpha_i,\beta_i)=(x,\varepsilon)$ if $(\mu_i,\nu_i)\in X\times \{\varepsilon\}$, where $x$ is the last letter of~$\gamma_{i}$.  We conclude that the infinite paths in $A^{(n)}$ starting at $(\qstart,\varepsilon)$ have exactly the same labels as the infinite paths in $A$ starting at~$\qstart$.

We claim that $A^{(n)}$ is trim.  Since $A$ is trim, we know there is a finite path from $\qstart$ to any state $q\in Q$.  Moreover, if $x_1\cdots x_n$ is an input word at $q$, there is a finite path from $q$ to some state $q'$ with label in $\{x_1\cdots x_n\}\times Y^*$.  Finally, there is an infinite path starting at $q'$ since $A$ is trim.  Concatenating these three paths gives an infinite path in $A$ starting at $\qstart$, and the corresponding infinite path in $A^{(n)}$ starts at $(\qstart,\varepsilon)$ and passes through $(q,x_1\cdots x_n)$.  Similarly, if $x_1\cdots x_k$ is any input word at $\qstart$ with $k<n$, then there exists a finite path from $\qstart$ to some state $q$ with label in $\{x_1\cdots x_k\}\times Y^*$.  Since $A$ is trim, there exists an infinite path starting at $q$. Concatenating these two paths yields an infinite path in $A$ starting at $\qstart$, and the corresponding infinite path in $A^{(n)}$ starts at $(\qstart,\varepsilon)$ and passes through $(\qstart,x_1\cdots x_k)$.  Thus every state in $A^{(n)}$ lies on an infinite path that starts at $(\qstart,\varepsilon)$, so $A^{(n)}$ is trim.

Since $A$ is nondegenerate, every infinite path in $A$ starting at $\qstart$ is labeled by an infinite word.  It follows that every infinite path in $A^{(n)}$ starting at $(\qstart,\varepsilon)$ is labeled by an infinite word, and since $A^{(n)}$ is trim, we conclude that $A^{(n)}$ is nondegenerate.   Then $A^{(n)}$ is equivalent to $A$, since it is  nondegenerate and the infinite paths in $A^{(n)}$ starting at $(\qstart,\varepsilon)$ have the same labels as the infinite paths in $A$ starting at~$\qstart$.
\end{proof}

See \cref{fig:ex-path-automaton} and \cref{fig:delayed-automaton} for a deterministic path automaton $A$ and the corresponding delayed automaton $A^{(1)}$.

\subsection{Characterization of rational maps}

The goal of this section is to prove the following characterization of rational maps.

\begin{theorem}\label{thm:CharacterizeRationality}Let $X$ and $Y$ be finite alphabets, let $E\subseteq X^\omega$ be a closed rational set, and let $f\colon E\to Y^\omega$ be a continuous function.  Then $f$ is a generalized rational map if and only if the graph of $f$ is a deterministic closed rational set in $X^\omega\times Y^\omega$.
\end{theorem}

Essentially, this theorem says that generalized rational maps can be described using deterministic path automata (as defined in \Cref{subsec:BoundariesOfMaps}) instead of transducers.  One reason this is remarkable is that such automata are completely symmetric between the domain and range, as opposed to transducers which asymmetrically involve labels from $X\times Y^*$.  As far as we know, this is the first symmetric description of asynchronous rational maps to appear in the literature.

This theorem has the  following corollary, which forms the bulk of the proof of \cref{thm:MainTheorem2} from the introduction.

\begin{corollary}\label{cor:RationalAction}
Any continuous asynchronous automatic group acts on its normal form boundary by rational homeomorphisms.
\end{corollary}
\begin{proof}
Let $G$ be a group with continuous asynchronous automatic structure $(X,L)$.  Let $g\in G$, and let $f\colon L\cup \partial L \to L \cup \partial L$ be the homeomorphism corresponding to the left action of~$g$.  The graph of $f$ is the set
\[
R_g = \{(\alpha,\beta)\in L\times L \mid \pi(\beta)=g\,\pi(\alpha)\}
\]
which is a deterministic rational relation by the definition of an asynchronous automatic group.  By \cref{prop:BoundaryDeterministicRationalGraph}, it follows that the graph of $f|_{\partial L}$ is a deterministic closed rational set in $X^\omega \times X^\omega$. By \cref{thm:CharacterizeRationality}, we conclude that  $f|_{\partial L}$ is a rational homeomorphism of~$\partial L$, so $G$ acts on $\partial L$ by rational homeomorphisms.
\end{proof}

The proof of \cref{thm:CharacterizeRationality} occupies the remainder of this section.  We begin with the following lemma.

\begin{lemma}\label{lem:HedgeWords}
Let $A$ be a nondegenerate, trim, deterministic path automaton over $X^*\times Y^*$.  If $A$ accepts the graph of some function $f\colon E\to Y^\omega$, where $E\subseteq X^\omega$, then there exists an $n\geq 1$ such that every $Y$-state in $A^{(n)}$ has exactly one outgoing transition.
\end{lemma}
\begin{proof}
Let $A=(Q,T,\qstart)$. Given a state $q\in Q$, we call a word $\alpha\in X^*$ a \newword{hedge word} at $q$ if there exist finite paths beginning at $q$ with labels $(\alpha,\beta)$ and $(\alpha,\beta')$ such that $\beta$ and $\beta'$ start with different letters.  We claim that every state in $Q$ has finitely many hedge words.  

To prove this, let $q\in Q$, and suppose to the contrary that $q$ has infinitely many distinct hedge words $\{\alpha_n\}$.  Let $T^{\leq \omega}=T^*\cup T^\omega$ with labeling map $\varphi\colon T^{\leq \omega}\to X^{\leq \omega} \times Y^{\leq \omega}$, and let $P\subseteq T^{\leq \omega}$ be the closed subspace of all finite or infinite paths starting at~$q$.  Since each $\alpha_n$ is a hedge word, we can find paths $\{\sigma_n\}$ and $\{\sigma_n'\}$ in $P\cap T^*$ so that $\varphi(\sigma_n)=(\alpha_n,\beta_n)$ and $\varphi(\sigma_n')=(\alpha_n,\beta_n')$ for each $n$, where $\beta_n$ and $\beta_n'$ start with different letters.  Since $P$ is compact, so is $P\times P$, which means that the set of all pairs $(\sigma_n,\sigma_n')$ has an accumulation point $(\sigma,\sigma')\in P\times P$.  Then $\sigma$ and $\sigma'$ are infinite paths starting at~$q$ with $\varphi(\sigma)=(\alpha,\beta)$ and $\varphi(\sigma')=(\alpha,\beta')$ for some $\alpha\in X^\omega$ and $\beta,\beta'\in Y^\omega$, where $\beta$ and $\beta'$ start with different letters.  Since $A$ is trim, there exists a finite path $\sigma_0$ in $A$ from $\qstart$ to $q$, which has some label~$(\alpha_0,\beta_0)$.  Then $\sigma_0\sigma$ and $\sigma_0\sigma'$ are infinite paths in $A$ starting at $\qstart$ with labels $(\alpha_0\alpha,\beta_0\beta)$ and $(\alpha_0\alpha,\beta_0\beta')$, respectively.  Since $A$ accepts the graph of~$f$, it follows that $\beta_0\beta=f(\alpha_0\alpha)=\beta_0\beta'$, which is impossible since $\beta\ne \beta'$. We conclude that each state in $Q$ has only finitely many hedge words.

Since $Q$ is finite and each state in $Q$ has only finitely many hedge words, there exists an $n\geq 1$ so that no state in $Q$ has a hedge word of length~$n$.  Then every $Y$-state $(q,x_1\cdots x_n)$ of $A^{(n)}$ has at most one outgoing transition $(q,x_1\cdots x_n)\xrightarrow{(\varepsilon,y)} (q',x_1\cdots x_n)$, where $y$ is the unique first letter of all possible $\beta\in Y^*$ for which $(x_1\cdots x_n,\beta)$ is the label of some finite path starting at~$q$, and $q'$ is the end state of the unique transition from $q$ labeled $(\varepsilon,y)$.  Since $A^{(n)}$ is trim by \cref{prop:DelayAutomatonEquivalent} every $Y$-state in $A^{(n)}$ must have at least one outgoing transition, and therefore every $Y$-state has exactly one outgoing transition.
\end{proof}

\begin{proof}[Proof of \cref{thm:CharacterizeRationality}]
Note that the graph of $f$ is closed in $X^\omega\times Y^\omega$ since $E$ is compact and $f$ is continuous. If $f$ is rational and $A$ is a nondegenerate transducer for~$f$, then we can construct a nondegenerate deterministic path automaton that accepts~$f$ by replacing each transition $q\xrightarrow{(x,y_1\cdots y_n)} q'$ in $A$ by a path
\[
q \xrightarrow{(x,\varepsilon)} q_1 \xrightarrow{(\varepsilon,y_1)} \cdots \xrightarrow{(\varepsilon,y_{n-1})} q_{n} \xrightarrow{(\varepsilon,y_n)} q'
\]
where $q_1,\ldots,q_{n}$ are new $Y$-states, and each original state $q$ becomes an $X$-state.

For the converse, suppose that $A=(Q,T,\qstart)$ is a nondegenerate, deterministic path automaton that accepts the graph of~$f$. By \cref{lem:HedgeWords}, there exists an $n\geq 1$ so that every $Y$-state in $A^{(n)}$ has at most one outgoing transition.  Then every $Y$-state $(q_0,\alpha)$ in $A^{(n)}$ is the beginning of a unique path
\[
(q_0,\alpha)\xrightarrow{(\varepsilon,y_1)}(q_1,\alpha)\xrightarrow{(\varepsilon,y_2)} \cdots \xrightarrow{(\varepsilon,y_k)} (q_k,\alpha)
\]
where $(q_k,\alpha)$ is an $X$-state.  If $(q,\beta)\xrightarrow{(x,\varepsilon)}(q_0,\alpha)$ is a transition from an $X$-state into $(q_0,\alpha)$, then removing this transition from $A^{(n)}$ and adding the transition $(q,\beta)\xrightarrow{(x,y_1\cdots y_k)} (q_k,\alpha)$ yields an equivalent path automaton.  Applying this change to every transition in $A^{(n)}$ from an $X$-state to a \mbox{$Y$-state} and then removing all of the \mbox{$Y$-states}, we obtain a path automaton equivalent to $A^{(n)}$ which is a transducer.  Since $A^{(n)}$ is equivalent to $A$ by \cref{prop:DelayAutomatonEquivalent}, this transducer accepts the graph of~$f$, so $f$ is rational.
\end{proof}

See \cref{subsec:example} for an example which illustrates the proof. In particular, it describes a path automaton, then it computes a delayed version and retrieves a transducer. 

\subsection{Generalized rational groups}\label{ssec:genRatGrp}

We can now use
\cref{thm:CharacterizeRationality} to show that the rational homeomorphisms of a closed rational set form a group, and to prove a weak form of \cref{thm:MainTheorem2}.

\begin{proposition}\label{prop:RationalGroupoid}
Let $X$, $Y$, and $Z$ be finite alphabets, and let $E\subseteq X^\omega$ and $E'\subseteq Y^\omega$ be closed rational sets.
\begin{enumerate}
    \item If $f\colon E\to E'$ is a rational homeomorphism, then the inverse $f^{-1}$ is rational.
    \item If $f\colon E\to E'$ and $g\colon E'\to Z^\omega$ are rational maps, then the composition $g\circ f\colon E\to Z^\omega$ is rational.
\end{enumerate}
\end{proposition}
\begin{proof}
Statement (1) follows immediately from the symmetry between the domain and range in \cref{thm:CharacterizeRationality}.  For (2), the proof is essentially the same as the one in \cite[Section~2.3]{GNS}. Let $A=(Q,T,\qstart)$ and $A'=(Q',T',\qstart')$ be generalized transducers for $f$ and~$g$, respectively.  Then a transducer $A''$ for $g\circ f$ can be constructed as follows.  First, the states of $A''$ are all pairs $(q,q')\in Q\times Q'$, and the start state is $(\qstart,\qstart')$. For each transition $q_0\xrightarrow{(x,y_1\cdots y_n)} q_1$ in $A$ and each path
\[
q_0' \xrightarrow{(y_1,\alpha_1)} q_1' \xrightarrow{(y_2,\alpha_2)} \cdots  \xrightarrow{(y_n,\alpha_n)} q_n',
\]
in $A'$, there is one corresponding transition $(q_0,q_0')\xrightarrow{(x,\alpha_1\cdots \alpha_n)} (q_1,q_n')$ in~$A''$.   Note that such a path, if it exists, is uniquely determined by~$q_0'$, so $A''$ is a generalized transducer, and it is not hard to show that $A''$ determines $g\circ f$.
\end{proof}

\begin{corollary}\label{cor:GeneralizedRationalGroup}
If $E\subseteq X^\omega$ is a closed rational set, then the collection $\mathcal{R}_E$ of all rational homeomorphisms $E\to E$ forms a group under composition.\hfill\qedsymbol
\end{corollary}

Grigorchuk, Nekrashevych, and Sushchanski\u{\i} prove in \cite[Proposition~2.14]{GNS} that the rational groups associated to the full shifts $X^\omega$ and $Y^\omega$ are isomorphic as long as $X$ and $Y$ are finite and have at least two letters.  The following proposition generalizes this statement.

\begin{proposition}\label{prop:IsomorphismRationalGroups}
If a closed rational set $E\subseteq X^\omega$ is nonempty and has no isolated points, then the corresponding rational group $\mathcal{R}_E$ is isomorphic to~$\mathcal{R}_2$.
\end{proposition}
\begin{proof}
It is proven in \cite[Proposition~2.11]{GNS} that there exists a rational homeomorphism $f\colon \{0,1\}^\omega\to E$.  By~\cref{prop:RationalGroupoid}, it follows that the mapping $g\mapsto f\circ g\circ f^{-1}$ is an isomorphism $\mathcal{R}_2\to \mathcal{R}_E$.
\end{proof}

The following corollary nearly completes our proof of the main \cref{thm:MainTheorem2}, except for some additional hypotheses.  We will eliminate the extra hypotheses later in \cref{subsec:FreeProducts} by embedding $G$ into the free product $G*\Z$. 

\begin{corollary}\label{cor:OftenEmbedsR2}
Let $G$ be a group with continuous asynchronous automatic structure~$(X,L)$.  If the corresponding normal form boundary $\partial L$ is nonempty and has no isolated points, and $G$ acts faithfully on $\partial L$, then $G$ embeds into the rational group~$\mathcal{R}_2$.
\end{corollary}
\begin{proof}
By \cref{cor:RationalAction}, the group $G$ acts on $\partial L$ by rational homeomorphisms.  Since the action is faithful, $G$ embeds into the generalized rational group $\mathcal{R}_{\partial L}$.  Since $\partial L$ is nonempty and has no isolated points, \cref{prop:IsomorphismRationalGroups} tells us that $\mathcal{R}_{\partial L}\cong \mathcal{R}_2$, and hence $G$ embeds into $\mathcal{R}_2$.
\end{proof}

\subsection{An example} \label{subsec:example}
In order to better understand the proof of \cref{thm:CharacterizeRationality} and the related notions such as delayed automata and hedge words, we provide an explicit example.
We will construct the original path automaton first, then the delayed automaton by one bit, and finally the resulting transducer. Keeping the figures in this order makes the change in states visible without requiring the reader to compare separate arguments.

\begin{figure}
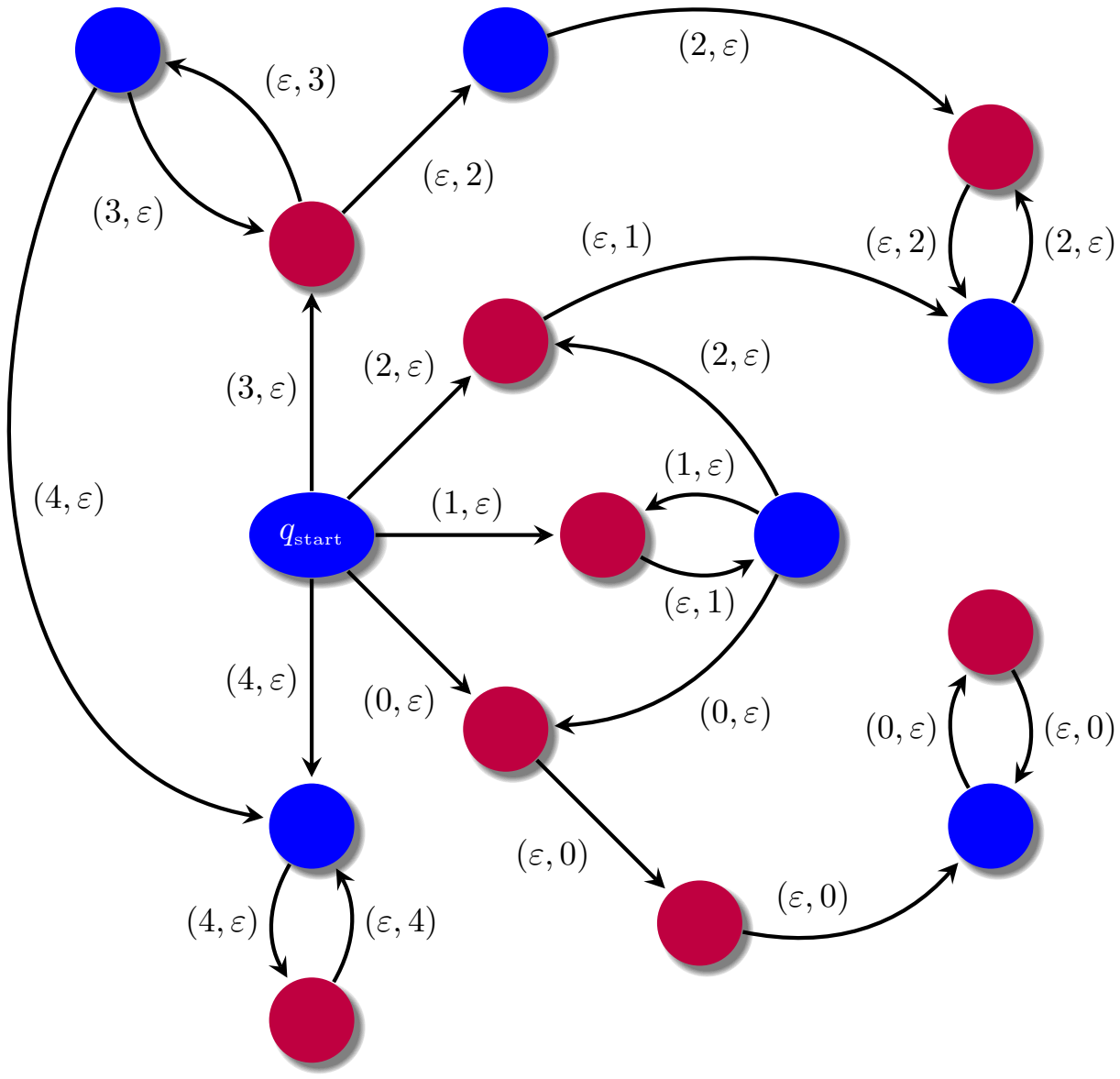

\centering
\PathAutomaton
\caption{A nondegenerate path automaton $A$ on the language described above.}
    \label{fig:ex-path-automaton}
\end{figure}

We work with the following language 
\begin{equation*}
    \{1^n0^m \mid m,n \in \N\} \cup \{1^n2^m \mid n,m \in \N\} \cup \{3^n2^m \mid m,n \in \N\} \cup \{3^n4^m \mid n,m \in \N\},
\end{equation*} 

and we consider the nondegenerate path automaton $A$ in \cref{fig:ex-path-automaton}. It is easy to see that the only hedge word is `$3$'.

\begin{figure}
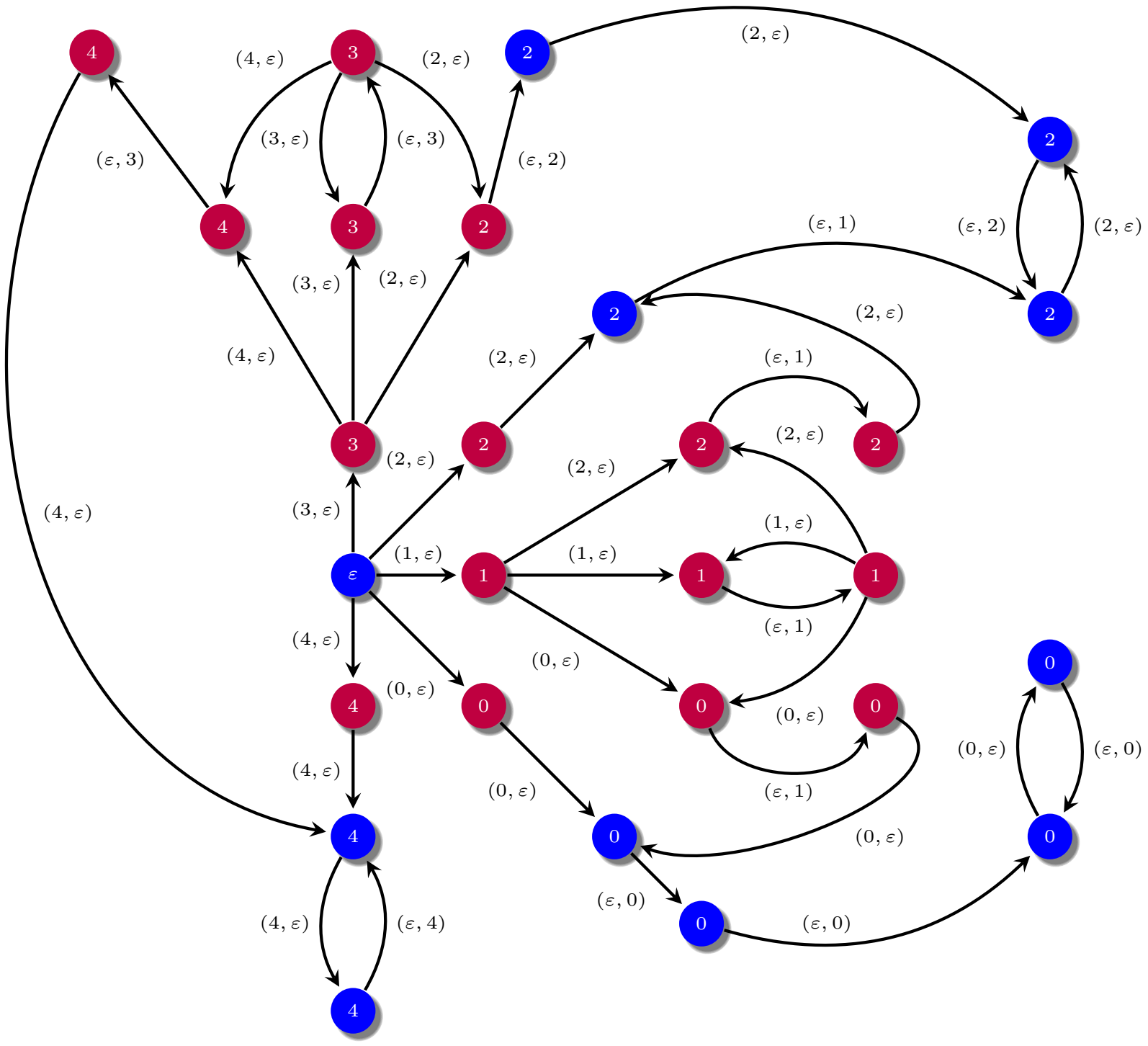

    \centering
\DelayedAutomaton
   \caption{The delayed automaton $A^{(1)}$ with $A$ the path automaton described in \cref{fig:ex-path-automaton}. A state $(q,\alpha)$ is labeled by $\alpha$. The blue states are essentially unchanged with respect to the original construction, while the red ones arise from different labelings of the original states that occupied the same position.}
    \label{fig:delayed-automaton}
\end{figure}

Following the strategy of the proof of \cref{thm:CharacterizeRationality}, we compute the delayed automaton $A^{(1)}$ (see \cref{fig:delayed-automaton}).

\begin{figure}
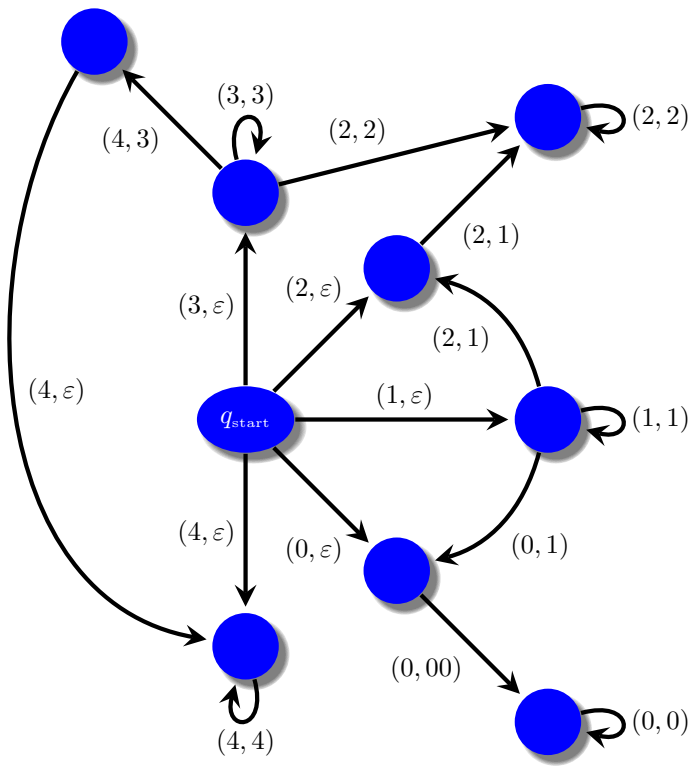

    \centering
\ConstructedTransducer
\caption{A transducer constructed from the automaton in \cref{fig:delayed-automaton} and following the observation in the proof of \cref{thm:CharacterizeRationality}. Again, the shape of the machine should help with tracking the states in the original automaton from which the new states originate.}
    \label{fig:ex-transducer}
\end{figure}

One can see that $A^{(1)}$ is such that every $Y$-state is the beginning of a unique path
\[
(q_0,\alpha)\xrightarrow{(\varepsilon,y_1)}(q_1,\alpha)\xrightarrow{(\varepsilon,y_2)} \cdots \xrightarrow{(\varepsilon,y_k)} (q_k,\alpha)
\]
where $(q_k,\alpha)$ is an $X$-state. As a last step we retrieve the transducer pictured in \cref{fig:ex-transducer}.

The associated rational map is the following:
\begin{align*}
f(2 \psi) &= 1 \psi  &   \\
f(0 \psi) &= 00\psi  &  f(4 \psi) &= \psi \\
f(1 \psi) &= 1\,f(\psi)  &  f(3 \psi) &=  h(\psi)\\
\end{align*}
where
\begin{align*}
h(4 \psi) &= 3 \psi  &  h(3 \psi) &= 3\, h(\psi) &
h(2 \psi) &= 2\psi &  \\
\end{align*}

The map $f$ is a representation of the map $\widetilde{f}: \Z \times \Z_{\geq0} \rightarrow \Z \times \Z_{\geq0}$ defined as $\widetilde{f}(x,y):=(x+1,y)$.

\section{Continuous automatic groups}

In this section we prove our main criterion for the continuity of a normal form in terms of common prefixes (\cref{prop:ContinuityConditionMN}). 
We then use it prove closure under direct and free products and under passage between finite-index subgroups and overgroups. Finally, we apply our main criterion to Baumslag--Solitar and finite-type Artin groups.

\subsection{Basic properties}\label{subsec:ClosureProperties}

We begin with a few basic examples of continuous automatic groups.

\begin{proposition}\label{prop:FiniteAndFree}
Finite groups and free groups are continuous automatic.
\end{proposition}
\begin{proof}
If $G$ is a finite group and $L$ is any language of normal forms for $G$, then $\partial L=\emptyset$, so the action of $G$ on $L$ extends continuously to the action of $G$ on $L\cup \partial L$.

For free groups, let $F_n$ be a free group with free generating set~$S$.  Let $X=S\cup S^{-1}$, and let $L\subseteq X^*$ be the language of all reduced words, including the empty word.  Then $L$ is a language of normal forms for~$F_n$ and $(X,L)$ is an automatic structure.  The normal form boundary $\partial L$ is the usual Gromov boundary for~$F_n$, and the action of $F_n$ on $L$ extends continuously to $L\cup \partial L$ in the usual way, so~$F_n$ is continuous automatic.  
\end{proof}

\begin{proposition}\label{pro:DirectProduct}
If $G$ and $H$ are continuous automatic or continuous asynchronous automatic groups, then so is the direct product~$G\times H$.
\end{proposition}
\begin{proof}
Let $(X,L)$ and $(Y,M)$ be continuous automatic or continuous asynchronous automatic structures on $G$ and $H$, and let
\[
LM = \{\lambda\mu \mid \lambda\in L,\mu\in M\} \subseteq (X\cup Y)^*.
\]
Clearly $LM$ is a normal form for $G\times H$, and it is proven in \cite[Theorems~4.1.1 and~7.3.5]{ECHLPT} that $(X\cup Y,LM)$ is an automatic or asynchronous automatic structure for $G\times H$.  Thus we need only show that $LM$ is a continuous normal form.

To prove this, observe first that $\partial(LM) = \partial L \cup L(\partial M)$, where $L(\partial M)$ denotes all concatenations of finite words in $L$ and infinite words in $\partial M$.  There is a natural quotient map
\[
q\colon (L\cup \partial L)\times (M\cup \partial M) \to LM\cup \partial(LM)
\]
which is defined as follows:
\begin{enumerate}
    \item It maps $L\times M\to LM$ by the natural bijection.
    \item It maps $L\times \partial M$ homeomorphically to $L(\partial M)\subseteq \partial(LM)$.
    \item It maps $\partial L\times (M\cup \partial M)$ to $\partial L\subseteq \partial(LM)$ via projection onto the first factor.
\end{enumerate}
The continuous action of $G\times H$ on $(L\cup \partial L)\times (M\cup \partial M)$ permutes the fibers of~$q$, and therefore descends to a continuous action of $G\times H$ on the quotient $LM \cup \partial(LM)$, as desired.
\end{proof}

\begin{corollary}
Any finitely generated abelian group is continuous automatic.\hfill\qedsymbol
\end{corollary}

\begin{figure}
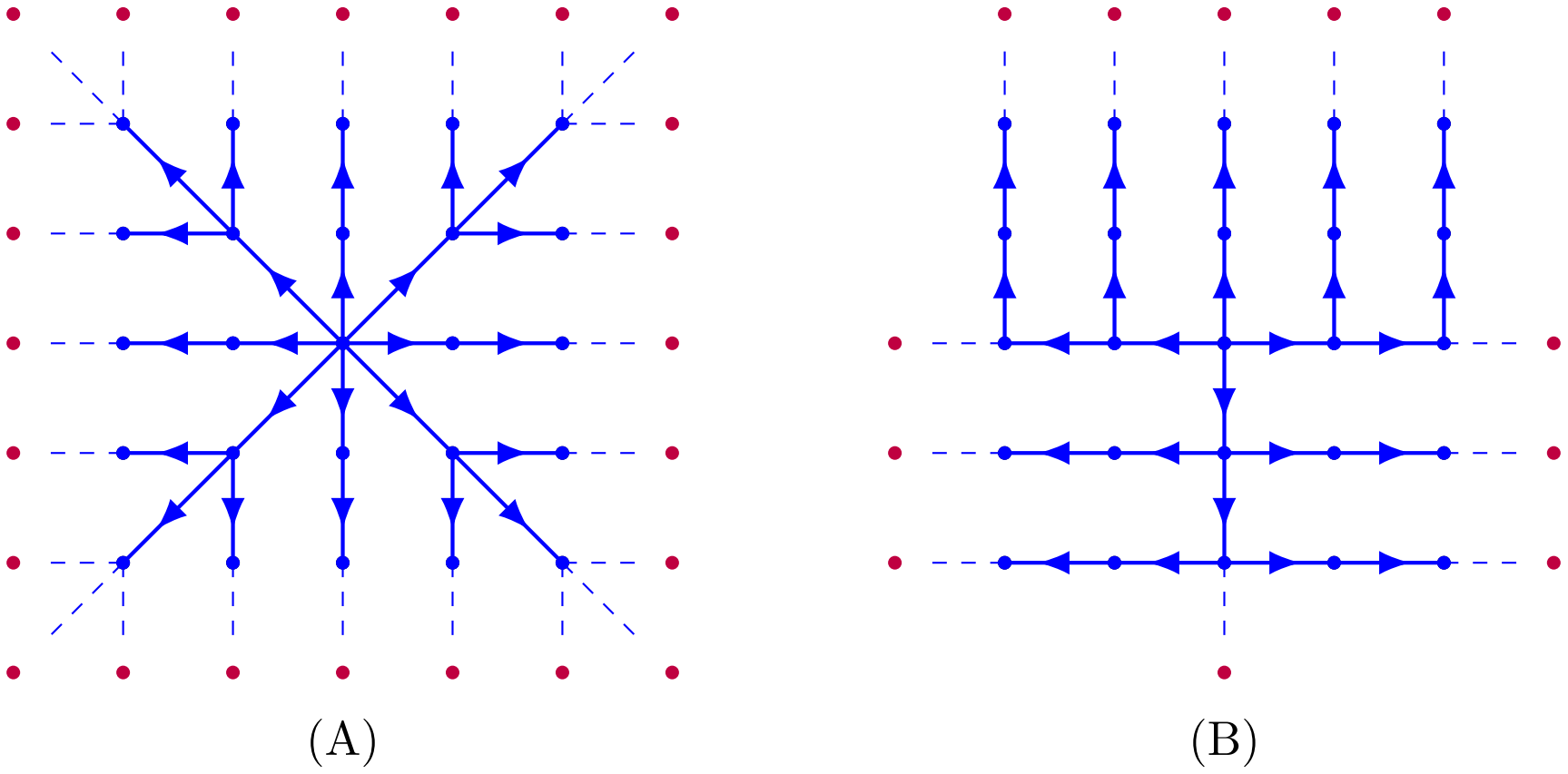

\centering
$\underset{\textstyle\rule{0pt}{14pt}\text{(A)}}{\LTwoLanguage}$
\qquad\qquad
$\underset{\textstyle\rule{0pt}{14pt}\text{(B)}}{\LThreeLanguage}$
\caption{(A) The continuous normal form $L_2$ and its boundary~$\partial L_2$ from \cref{eg:3LanguagesZ2}, where each $x^{\pm 1}y^{\pm 1}$ is drawn as a diagonal edge. (B) The discontinuous normal form $L_3$ from the same example and its boundary $\partial L_3$.}
\label{fig:langBounds}
\end{figure}

\begin{remark}Though we have phrased \cref{pro:DirectProduct} as a statement about continuous automatic groups, the proof shows in general that if $L$ and $M$ are continuous normal forms for groups $G$ and $H$, then $LM$ is a continuous normal form for $G\times H$.
\end{remark}
\begin{example}[A free abelian group]\label{eg:3LanguagesZ2}
Let $G=\langle x,y \mid xy=yx\rangle$ be a free abelian group of rank two, and consider the following normal forms on~$G$:
\begin{enumerate}
    \item The normal form $L_1$ of all words $x^m y^n$ for $m,n\in \Z$.
    \item The normal form $L_2$ of all words of the form $(ab)^ma^n$ or $(ab)^mb^n$, for $a\in\{x,x^{-1}\}$, $b\in\{y,y^{-1}\}$, and $m,n\geq 0$.
    \item The normal form $L_3$ of all words of the form $x^my^n$ ($m\in \Z$ and $0\leq n\in\Z$) or $y^{-m}x^{n}$ ($m>0$ and $n\in\Z$).
\end{enumerate}
The first language $L_1$ is a continuous normal form.  Its boundary consists of the two points $x^{\pm\infty}$ and all words $x^my^{\pm\infty}$ for $m\in\Z$.  The action of $G$ on $\partial L_1$ is not faithful, with $y$ acting trivially.  

The second language $L_2$ is also a continuous normal form, with boundary consisting of all words $(ab)^\infty$, $(ab)^ma^\infty$ and $(ab)^mb^\infty$ for $a\in\{x,x^{-1}\}$, $b\in\{y,y^{-1}\}$, and $m\geq0$. (This coincides with the horofunction boundary of~$\Z^2$.) Note that the action of $G$ on $\partial L_2$ is faithful.

The third language $L_3$ is not a continuous normal form for~$G$.  Specifically,  $\partial L_3$ consists of the words  $x^n y^\infty$, $y^{-m}x^{\infty}$, $y^{-m}x^{-\infty}$, and $y^{-\infty}$ where ($m,n\in\Z$ with $0\leq m$).  There is no natural action  of $G$ on~$\partial L_3$. To see this, consider the two families of finite words $\{x^my\mid 0\leq m\in\Z\}$ and $\{x^m\mid 0\leq m\in\Z\}$.  Both families limit to $x^{\infty}$ but if we multiply them by $y^{-1}$  and put the results into normal form, the first resultant family limits to $x^{\infty}$ while the second limits to $y^{-1}x^{\infty}$.  Also, $L_3$ supports a biautomatic structure on $G$, so even biautomatic structures need not be continuous automatic.

See  \cref{fig:langBounds} for a depiction of the normal forms for languages $L_2$ and $L_3$, together with their boundaries.

The order of languages given above is perhaps deceptive.  We are unaware of an automatic group where we know that it does not admit a continuous automatic structure, one might expect that a generic automatic structure on an arbitrary automatic group is not continuous.
\end{example}

\subsection{Criterion for continuity}\label{subsec:CriterionContinuity}

In this section we prove a useful criterion for the continuity of normal forms.  Given a group $G$ and language $L$ of normal forms for~$G$, let $|g|_L$ denote the length of the normal form for an element $g\in G$, and let $|g\land h|_L$ denote the length of the greatest common prefix of the normal forms for  elements $g,h\in G$.  Note then that $|g\land g|_L = |g|_L$.

\begin{proposition}\label{prop:ContinuityConditionMN}
Let $G$ be a group, let $X$ be a semigroup generating set for~$G$, and let $L\subseteq X^*$ be a language of normal forms for~$G$.  Then $L$ is continuous if and only if for every semigroup generating set $Y$, every $y\in Y$ and $N\in \N$ there exists an $M\in \N$ so that
\[
|g\land h|_L \geq M \quad\Rightarrow\quad 
|yg\land yh|_L \geq N
\]
for all $g,h\in G$.
\end{proposition}
\begin{proof}
Since $Y$ generates $G$ as a monoid, $L$ is continuous if and only if the natural left action of each $y\in Y$ on $L$ extends to a continuous function $L\cup \partial L\to L\cup \partial L$.

The metric $\rho$ on $X^{\leq\omega}$ restricts to a metric on $L\cup \partial L$, and since $L\cup \partial L$ is compact and $L$ is dense in $L\cup \partial L$, a function $f\colon L\to L$ extends to a continuous function $\overline{f}\colon L\cup \partial L\to L\cup \partial L$ if and only if $f$ is uniformly continuous on $L$ with respect to~$\rho$ (see \cite[§II.3.6, Theorem~2]{BouTopology1to4}).

Suppose first that the given condition holds.  Let $y\in Y$, and let $f\colon L\to L$ be the left action of $y$ on~$L$, i.e.\ the function satisfying $\pi(f(\alpha)) = y\, \pi(\alpha)$ for all $\alpha\in L$.  Then the given condition says that for every $N\in \N$, there exists an $M\in\N$ so that
\[
\rho(\alpha,\beta)\leq 2^{-M}\quad\Rightarrow\quad \rho\bigl(f(\alpha),f(\beta)\bigr)\leq 2^{-N}
\]
for all $\alpha,\beta\in L$. It follows that $f$ is uniformly continuous, and hence extends to a continuous map $L\cup \partial L\to L\cup \partial L$.

For the converse, suppose $L$ is continuous, and let $y\in Y$ and $N\in \N$.  Let $f\colon L\to L$ denote the left action of $y$ on $L$.  Then $f$ must be uniformly continuous, so there exists a $\delta>0$ such that
\[
\rho(\alpha,\beta)<\delta \quad\Rightarrow\quad \rho\bigl(f(\alpha),f(\beta)\bigr) < 2^{-N}
\]
for all $\alpha,\beta\in L$.  Let
\[
k=\max\bigl\{|f^{-1}(\alpha)| \;\bigr|\; \alpha\in L\text{ and }|\alpha|< N\bigr\},
\]
where $|\alpha|$ denotes the length of a word~$\alpha$, and where $k=0$ if there are no such~$\alpha$. Let $M=1+\max\bigl(k,\lceil {-}{\log_2 \delta}\rceil\bigr)$, and let $g,h\in G$ so that $|g\land h|_L\geq M$.  If $g\ne h$, then the normal forms $\alpha$ and $\beta$ for $g$ and $h$ satisfy $\rho(\alpha,\beta)= 2^{-|g\land h|_L}\leq 2^{-M} < \delta$, so $\rho\bigl(f(\alpha),f(\beta)\bigr)<2^{-N}$, and hence $|yg\land yh|_L \geq N$.  If $g=h$, then since $|g|_L \geq M \geq k$, we must have $|yg|_L\geq N$, so $|yg\land yh|_L = |yg|_L \geq N$.
\end{proof}

\begin{remark}\label{ex:L3noninj}
\cref{prop:ContinuityConditionMN} does \textit{not} hold if $Y$ is merely a generating set for $G$ as a group.  Even if the elements of $Y$ act uniformly continuously on~$L$, the resulting continuous extensions $L\cup \partial L \to L\cup \partial L$ might not be bijections.  For example, if $L_3$ is the normal form for a free abelian group of rank two given in ~\cref{eg:3LanguagesZ2}, then $x$, $x^{-1}$, and $y$ all act as uniformly continuous bijections of~$L_3$, but the action of $y$ extends to a non-injective map on $L_3\cup\partial L_3$. \end{remark}

\subsection{Free products}\label{subsec:FreeProducts}

The following theorem about free products will allow us to complete the proof of \cref{thm:MainTheorem2}.

\begin{theorem}\label{thm:free-products-continuous-automatic}
If $G$ and $H$ are continuous automatic or continuous asynchronous automatic groups, then so is the free product~$G*H$.  Indeed, as long as $|G|\geq 3$ and $|H|\geq 2$, the group $G*H$ has a normal form boundary $\partial L$ which is a Cantor space, and $G*H$ acts faithfully on~$\partial L$. 
\end{theorem}

Before proving it, we need the following result. 

\begin{lemma}\label{lem:ContainsEmptyWord}
Let $G$ be a continuous automatic or continuous asynchronous automatic group.  Then there exists a continuous automatic or continuous asynchronous automatic structure $(X,L)$ on $G$ such that $L$ contains the empty word.
\end{lemma}
\begin{proof}
Suppose first that $G$ is continuous automatic, and let $(X,L)$ be any continuous automatic structure on~$G$.  Then $L$ is a normal form for $G$, so there exists a unique word $\eta\in L$ that represents the identity.  Let $L'=(L\setminus\{\eta\})\cup \{\varepsilon\}$, where $\varepsilon$ is the empty word.  Then $(X,L')$ is also an automatic structure for~$G$ (see \mbox{\cite[Corollary~II.B.2.5]{BGSS}}), and $\partial L'=\partial L$, so $(X,L')$ is a continuous automatic structure.  The proof for continuous asynchronous automatic structures is the same.
\end{proof}

\begin{proof}[Proof of~\cref{thm:free-products-continuous-automatic}]
Let $(X_G,L_G)$ and $(X_H,L_H)$ be continuous automatic or continuous asynchronous automatic structures on $G$ and~$H$.  By~\cref{lem:ContainsEmptyWord}, we may assume that $L_G$ and $L_H$ both contain the empty word.  Let $X$ be the disjoint union $X_G\cup X_H$, and let $L$ be the language consisting of the empty word together with all finite alternating products of words in $L_G\setminus\{\varepsilon\}$ and words in $L_H\setminus\{\varepsilon\}$.  Then $L$ is a language of normal forms for $G*H$, and indeed $(X,L)$ is an automatic or asynchronous automatic structure for $G*H$ (see \cite[Theorem~A]{BGSS} as well as the discussion of the asynchronous case immediately afterwards).  Thus it suffices to prove that $L$ is continuous, its boundary $\partial L$ is a Cantor space, and the action of $G*H$ on $\partial L$ is faithful.

For continuity we use~\cref{prop:ContinuityConditionMN}.  Let $x\in X$ and $N\in\N$.  Since $x\in X_G\cup X_H$, we can suppose without loss of generality that $x\in X_G$.  Since $L_G$ is a continuous language of normal forms for~$G$, by~\cref{prop:ContinuityConditionMN} there exists an $M\in \N$ so that
\[
|g\land g'|_{L_G}\geq M\quad\Rightarrow\quad |xg\land xg'|_{L_G} \geq N
\]
for all $g,g'\in G$.  Let $M'=\max(1,M+N)$, let $u,u'\in G*H$, and suppose that $|u\land u'|_L\geq M'$.  We wish to prove that $|xu\land xu'|_L \geq N$.  Since $M'>0$, neither $u$ nor $u'$ can be the identity, so they are both alternating words in $G\setminus\{1\}$ and $H\setminus \{1\}$.  Since $M'\geq M$, we can consider the following three cases:
\begin{enumerate}
    \item Both $u$ and $u'$ start with the same element of $G\setminus \{1\}$, whose normal form in $L_G$ has length less than~$M$.
    \item Both $u$ and $u'$ start with elements of $G\setminus \{1\}$ whose normal forms in $L_G$ both have length $M$ or greater.
    \item Both $u$ and $u'$ start with elements of $H\setminus\{1\}$.
\end{enumerate}
In the first case, suppose $u$ and $u'$ both start with some $g\in G\setminus\{1\}$ whose normal form has length less than~$M$. Then $|g^{-1}u\land g^{-1}u'|_L\geq M'-M \geq N$, so $|xu\land xu'|_L = |xg\land xg|_{L_G} + |g^{-1}u\land g^{-1}u'|_L \geq N$.  In the second case, suppose $u$ and $u'$ start with elements $g,g'\in G\setminus\{1\}$, where $|g\land g'|_{L_G}\geq M$.  Then $|xg\land xg'|_{L_G}\geq N$, and it follows that $|xu\land xu'|_L \geq N$.  Finally, if $u$ and $u'$ both start with elements of~$H\setminus \{1\}$, then $|xu\land xu'|_L \geq |u\land u'|_L \geq M' \geq N$, as desired.  By ~\cref{prop:ContinuityConditionMN}, we conclude that $L$ is continuous.

For the rest suppose $|G|\geq 3$ and $|H|\geq 2$.  The boundary $\partial L$ has two different types of words:
\begin{enumerate}
    \item[(1)]  Infinite alternating products of words from $L_G\setminus \{\varepsilon\}$ and $L_H\setminus\{\varepsilon\}$.
    \item[(2)] Words which are the product of a finite word from $L$ and an infinite word from $\partial L_G$ or $\partial L_H$.
\end{enumerate}
No words of type (1) are isolated points, and each word of type (2) is a limit of words of type (1), so $\partial L$ has no isolated points.  Since $\partial L$ is a closed subset of the Cantor space~$X^\omega$, it follows from Brouwer's theorem that $\partial L$ is itself a Cantor space.  For faithfulness, recall that every nontrivial element of $G*H$ is a finite alternating product of elements of $G\setminus\{1\}$ and $H\setminus \{1\}$, and it is easy to see that such a product must act nontrivially on any word of type~(1) which is not eventually periodic.
\end{proof}

\begin{remark}
Though we will not prove it here, it can be shown that the fundamental group of any finite connected graph of groups whose vertex groups are continuous automatic or continuous asynchronous automatic, and whose edge groups are finite, is continuous automatic or continuous asynchronous automatic, respectively.  In addition, the graph product  of continuous automatic groups over a finite graph is continuous automatic.
\end{remark}

\begin{remark}
In a manner similar to \Cref{pro:DirectProduct}, though we have phrased \cref{thm:free-products-continuous-automatic} as a statement about continuous automatic groups, we have actually proven something in general about continuous normal forms for free products.  Specifically, if $L_G$ and $L_H$ are continuous normal forms for two groups $G$ and $H$, where both $L_G$ and $L_H$ contain the empty word, then the set of alternating products of nonempty elements of $L_G$ and $L_H$ together with the empty word is a continuous normal form for~$G*H$.
\end{remark}

\begin{corollary}\label{cor:EmeddingContinuousAutomatic}
Let $G$ be a continuous automatic or continuous asynchronous automatic group.  Then $G$ embeds in a group~$H$ with the same property whose associated normal form boundary~$\partial L$ is a Cantor space, and $H$ acts faithfully on~$\partial L$. \end{corollary}
\begin{proof}
By \cref{prop:FiniteAndFree} and \cref{thm:free-products-continuous-automatic}, the group $H=\Z * G$ suffices as long as $G$ is nontrivial (and $H=F_2 * G$ suffices even for trivial~$G$).
\end{proof}

Combining this with \cref{cor:OftenEmbedsR2} completes the proof of \cref{thm:MainTheorem2}.

\subsection{Extension to groupoids}
\label{ssec:groupoids}

In this section we extend the theory of continuous normal forms to include groupoids.  We will use this material in the next section to prove that continuous automaticity and continuous asynchronous automaticity are commensurability invariants, and again in \cref{sec: background} to prove that cocompactly cubulated groups are continuous automatic.

Recall that a \newword{groupoid} $G$ is a (small) category in which every morphism has an inverse.  We think of $G$ as the set of morphisms, together with source and target functions $s,t\colon G\to\mathrm{Ob}(G)$ and a partially defined binary operation, where $g_1g_2$ is defined if and only if $s(g_1)=t(g_2)$.  An \newword{action} of a groupoid $G$ on a set $A$ consists of a partition $\{A_v\}_{v\in \mathrm{Ob}(G)}$ of $A$
together with a partially defined function $G\times A\to A$ (written $(g,a)\mapsto g\cdot a$) satisfying the following conditions:
\begin{enumerate}
    \item If $g\in G$ and $a\in A$, then $g\cdot a$ is defined if and only if $a\in A_{s(g)}$, in which case $g\cdot a\in A_{t(g)}$.
    \item For each $v\in \mathrm{Ob}(G)$, the identity morphism on $v$ acts as the identity on~$A_v$.
    \item If $g,h\in G$ with $t(h)=s(g)$ and $a\in A_{s(h)}$, then $g\cdot (h\cdot a)=(gh)\cdot a$.
\end{enumerate}
Notice that every $A_v \ne \emptyset$ and that there can be repetition, that is, $A_v$ can
be equal to $A_w$ for some objects $v \ne w$. If $A$ is a topological space, we say that an action of $G$ on $A$ is \newword{continuous} if each $g\in G$ maps $A_{s(g)}$ homeomorphically to $A_{t(g)}$.

A subset $X$ of a groupoid $G$ is called a \newword{category generating set} if it generates $G$ as a category, i.e.\ every morphism in $G$ is a composition of morphisms from~$X$.  As with semigroup generating sets, we allow $X$ to include repeated generators.  In any case, such a generating set has a canonical surjection $\pi\colon X^{\text{allowed}}\to G$, where $X^{\text{allowed}}$ is the subset of $X^*$ consisting of all nonempty composable words.  By convention, we include in $X^{\text{allowed}}$ one copy $\emptystring_v$ of the empty word for each $v\in\mathrm{Ob}(G)$, whose product is the identity at~$v$. A language $L\subseteq X^{\text{allowed}}$ is called a \newword{normal form} for $G$ if $L$ maps bijectively to $G$ under~$\pi$.  In this case, there is a natural action of $G$ on $L$, where:
\begin{enumerate}
    \item $L_v = \bigl\{\alpha \in L \;\bigr|\; t\bigl(\pi(\alpha)\bigr)=v\bigr\}$ for each $v\in \mathrm{Ob}(G)$, and
    \item For each $g\in G$ and $\alpha\in L_{s(g)}$, we define $g\cdot \alpha$ to be the unique element of $L_{t(g)}$ for which $\pi(g\cdot \alpha)=g\,\pi(\alpha)$.
\end{enumerate}
If $L\subseteq X^*$ is a normal form for $G$, the \newword{boundary} of $L$ is the set $\partial L$ of accumulation points of $L$ in $X^\omega$.  This is precisely the disjoint union $\bigcup_{v\in\mathrm{Ob}(G)}\partial L_v$, where $\partial L_v$ is the set of accumulation points of~$L_v$.  We say that $L$ is \newword{continuous} if the natural action of $G$ on $L$ extends to a continuous action of $G$ on $L\cup \partial L$.

An \newword{automatic structure} on a groupoid $G$ is a pair $(X,L)$, where $X$ is a finite category generating set for~$G$, and $L \subseteq X^{\text{allowed}}$ is a regular language with $\pi(L)=G$ such that for each $x\in X$, the relation
\[
R_x = \bigl\{(\alpha,\beta)\in L_{s(x)}\times L_{t(x)} \;\bigr|\; \pi(\beta)=x\,\pi(\alpha)\bigr\} \subseteq X^*\times X^*
\]
is synchronous rational.  A groupoid is \newword{automatic} if it has an automatic structure.  If we instead require that the relations $R_x$ are deterministic rational, then $G$ is \newword{asynchronous automatic}.  As with groups, it is possible to prove that any (asynchronous) automatic groupoid $G$ has an (asynchronous) automatic structure $(X,L)$ for which $L$ is a language of normal forms.  (The proof in \cite[Theorem~7.3.2]{ECHLPT} goes through without much modification.)  A groupoid $G$ is \newword{continuous automatic} if there is an automatic structure $(X,L)$ on $G$ for which $L$ is a continuous language of normal forms.  Continuous asynchronous automatic groupoids are defined similarly.

For the following theorem, a groupoid is \newword{connected} if every pair of objects has at least one morphism between them. The \newword{isotropy group} of a groupoid $G$ at an object $v\in\mathrm{Ob}(G)$ is the group $G_{v\to v}$ of all morphisms from $v$ to~$v$. 

\begin{theorem}\label{thm:groupoid-group}
Let $G$ be a connected groupoid with\/ $|\mathrm{Ob}(G)|<\infty$ and let $v\in\mathrm{Ob}(G)$.  Then $G$ is continuous automatic or continuous asynchronous automatic if and only if the isotropy group $G_{v\to v}$ has the same property.
\end{theorem}
\begin{proof}
Choose for each $w\in \mathrm{Ob}(G)$ an element $h_w\in G$ with $s(h_w)=v$ and $t(h_w)=w$, where for $h_v$ we choose the identity at~$v$.  Let $\rho\colon G\to G_{v\to v}$ be the groupoid homomorphism defined by
\[
\rho(g) = h_{t(g)}^{-1}gh_{s(g)}
\]
and note that $\rho$ is the identity on $G_{v\to v}$.

Suppose first that $G_{v\to v}$ has a continuous automatic or continuous asynchronous automatic structure $(X,L)$.  Let $Y=X\cup \{h_w,h_w^{-1}\}_{w\in \mathrm{Ob}(G)\setminus \{v\}}$, and let $L'\subseteq Y^*$ be the language
\[
L' = \bigcup_{u,w\in \mathrm{Ob}(G)} h_uLh_w^{-1} =  \bigl\{h_u \alpha h_w^{-1} \;\bigr|\; \alpha\in L\text{ and }u,w\in \mathrm{Ob}(G) \bigr\}
\]
where we regard instances of $h_v$ and $h_v^{-1}$ as representing the empty word.  Then $L'$ is a normal form for $G$.  For synchronous automaticity, it is proven in \cite[Section~11.1]{ECHLPT} that $(Y,L')$ is an automatic structure on $G$, and a similar argument holds in the asynchronous case.  

To prove that $L'$ is continuous, note first that $\partial L'=\bigcup_{u\in \mathrm{Ob}(G)} h_u\,\partial L$.  Consider the quotient map
\[
q\colon \mathrm{Ob}(G) \times (L\cup \partial L) \times \mathrm{Ob}(G) \to L'\cup \partial L'
\]
defined by
\[
q(u,\alpha,w) = \begin{cases} h_u\alpha h_w^{-1} & \text{for }\alpha \in L, \\
h_u\alpha & \text{for }\alpha\in \partial L.
\end{cases}
\]
The groupoid $G$ acts continuously on $\mathrm{Ob}(G)\times (L\cup  \partial L)\times \mathrm{Ob}(G)$ by
\[
g\cdot \bigl(s(g),\alpha,w\bigr)= \bigl(t(g),\rho(g)\cdot \alpha,w\bigr)
\]
and this map descends under $q$ to the desired continuous action of $G$ on $L'\cup \partial L'$.  We conclude that $L'$ is a continuous normal form, so $G$ is continuous automatic or continuous asynchronous automatic.

For the converse, suppose $G$ has a continuous automatic or continuous asynchronous automatic structure $(X,L)$, and let
\[
L_{v\to v}= \{\alpha \in L \mid \pi(\alpha)\in G_{v\to v}\}.
\]
Let $Y$ be the alphabet $\{\rho(x) \mid x\in X\}$, with one generator for each element of~$X$.  (So $Y$ might have repeated generators if $\rho$ is not injective on $X$, but this will not concern us.)  Let $\rho_*\colon X^*\to Y^*$ be the natural bijection, and let $L'=\rho_*(L_{v\to v})$.  Then $L'$ is a normal form for $G_{v\to v}$.  It is proven in \cite[Section~11.1]{ECHLPT} that $(Y,L')$ is an automatic structure on~$G_{v\to v}$ in the synchronous case, and a similar argument holds in the asynchronous case.

We claim that $L'$ is continuous. Since $L$ is continuous, we know that $G$ acts continuously on $L\cup \partial L$, so in particular $G_{v\to v}$ acts continuously on $L_{v\to v}\cup \partial L_{v\to v}$.  But the bijection $\rho_*\colon X^*\to Y^*$ extends to a homeomorphism $X^{\leq\omega}\to Y^{\leq \omega}$. This restricts to a  homeomorphism $L_{v\to v}\cup \partial L_{v\to v}\to L'\cup \partial L'$, and the mapping $L_{v\to v}\to L'$ is $G_{v\to v}$-equivariant, so it follows that $G_{v\to v}$ acts continuously on $L'\cup \partial L'$.  We conclude that $G_{v\to v}$ is continuous automatic or continuous asynchronous automatic.
\end{proof}

\begin{remark}\label{rem:GroupoidBoundaryRelationships}
It is worth recording the relationship between the normal form boundaries of $G$ and $G_{v\to v}$ obtained in the proof of \cref{thm:groupoid-group}.  In the first part of the proof, we started with a normal form $L$ for $G_{v\to v}$ and defined a normal form $L'$ for $G$ with the property that $\partial L'$ is homeomorphic to $\mathrm{Ob}(G)\times \partial L$.  In the second part of the proof, we started with a normal form $L$ for $G$, we considered the set $L_{v\to v}=\{\alpha\in L \mid \pi(\alpha)\in G_{v\to v}\}$, and we defined a normal form $L'$ for $G_{v\to v}$ such that $\partial L'$ is homeomorphic to $\partial L_{v\to v}$. 
\end{remark}


\subsection{Commensurability}\label{subsec:Commensurability}
In this section, we show that continuous automaticity and continuous asynchronous automaticity are invariant under commensurability.

\begin{proposition}\label{pro:AutoCommensurable1}
Let $G$ be a group, let $H$ be a finite-index subgroup of $G$, and let $L\subset X^*$ be a continuous normal form for~$H$.  If $P$ is a system of representatives for the left cosets of $H$ in $G$, then
\[
PL = \{p\lambda \mid p\in P,\lambda\in L\}\subseteq (P\sqcup X)^*
\]
is a continuous normal form for $G$, where $\sqcup$ denotes the disjoint union of sets.  In particular, if $H$ is continuous automatic or continuous asynchronous automatic, then so is~$G$.
\end{proposition}
\begin{proof}
Observe that the natural bijection $P\times L\to PL$ extends to a homeomorphism $P\times (L\cup \partial L) \to PL\cup \partial(PL)$.  The induced action of $G$ on $P\times L$ permutes the sets $\{p\}\times L$.  Indeed, each $g\in G$ maps each $\{p\}\times L$ to some $\{p'\}\times L$ via
\[
g\cdot (p,\lambda) = \bigl(p',(p')^{-1}gp\cdot \lambda).
\]
Since the action of each $(p')^{-1}gp$ extends continuously to $L\cup \partial L$, the action of $g$ extends continuously to $P\times (L\cup \partial L)$, so $PL$ is a continuous normal form.

In the case where $(X,L)$ is a continuous automatic or continuous asynchronous automatic structure on~$H$, it is proven in  \cite[Theorems~4.1.4 and~7.3.5]{ECHLPT} that $(P\uplus X,PL)$ is an automatic or asynchronous automatic structure on~$G$, so $G$ is continuous automatic or continuous asynchronous automatic by the result in the previous paragraph.
\end{proof}

We wish to prove the converse to \cref{pro:AutoCommensurable1}, i.e.\ if $G$ is continuous automatic and $H$ has finite index in $G$, then $H$ is continuous automatic.  First, recall that if $X$ is a generating set for $G$ and $P$ is a system of representatives for the right cosets of $H$ in~$G$ (with the identity element representing~$H$), then $H$ has generating set
\[
X_P = \bigl\{pxq^{-1} \;\bigr|\; p,q\in P\text{, }x\in X\text{, and }px\in Hq\bigr\}.
\]
This generating set is indexed by pairs $(p,x)\in P\times X$, where $q$ is uniquely determined by $p$ and $x$, and it might contain duplicate generators if two of the products $pxq^{-1}$ are the same.  Each word $x_1\cdots x_n\in X^*$ has a unique \newword{lift}
\[
\bigl(p_0x_1p_1^{-1}\bigr)\bigl(p_1x_2p_2^{-1}\bigr)\cdots \bigl(p_{n-1}x_np_n^{-1}\bigr) \in X_P^*
\]
for which $p_0$ is the identity.  Note that if $x_1\cdots x_n$ represents an element of~$H$, then $p_n=1$, so the lift represents the same element of~$H$.  If $L$ is a normal form for~$G$, then the set $L_P$ of all lifts of words in $L$ that represent elements of~$H$ is a normal form for~$H$.

\begin{proposition}\label{pro:AutoCommensurable2}
Let $G$ be a group with continuous normal form $L\subseteq X^*$. If $H$ is a finite-index subgroup of $G$ and $P$ is a system of representatives for the right cosets of $H$ in $G$, then $L_P\subseteq X_P^*$ is a continuous normal form for $H$.  In particular, if $G$ is continuous automatic or continuous asynchronous automatic, then so is~$H$.
\end{proposition}
\begin{proof}
The mapping $pxq^{-1}\mapsto x$ is a surjection $X_P\to X$, which induces a surjection $\pi \colon X_P^*\to X^*$.  Lifting determines a mapping $\iota\colon X^*\to X_P^*$ such that $\pi\circ \iota$ is the identity on $X^*$.  Both of these mappings are length-preserving and map prefixes to prefixes, so they extend continuously to the boundary.  This yields continuous maps
\[
\pi\colon X_P^*\cup X_P^\omega\to X^*\cup X^\omega\quad\text{and}\quad
\iota \colon X^*\cup X^\omega \to X_P^*\cup X_P^\omega
\]
such that $\pi\circ \iota$ is the identity on $X^*\cup X^\omega$.  Since both spaces are compact Hausdorff, $\iota$ is a homeomorphism onto its image.

Let $L_H\subseteq L\subseteq X^*$ be the set of all words in $L$ that represent elements of~$H$.  Then $L_P = \iota(L_H)$, so $\iota$ maps $L_H\cup \partial L_H$ homeomorphically to $L_P\cup \partial L_P$.  Since $G$ acts continuously on $L\cup \partial L$, the subgroup $H$ acts continuously on the subspace $L_H\cup \partial L_H$.  But the restriction $\iota\colon L_H\to L_P$ is $H$-equivariant, so the action of $H$ on $L_P$ extends continuously to~$\partial L_P$. Thus $L_P$ is a continuous normal form for~$H$.

In the case where $(X,L)$ is a continuous automatic or continuous asynchronous automatic structure on~$G$, it is proven in  \cite[Theorems~4.1.4 and~7.3.5]{ECHLPT} that $(X_P,L_P)$ is an automatic or asynchronous automatic structure on~$H$, so $H$ is continuous automatic or continuous asynchronous automatic by the argument above.
\end{proof}

A direct application of \Cref{pro:AutoCommensurable1,pro:AutoCommensurable2} yields the following corollary.

\begin{corollary}
\label{cor:commensurable-invariance}
If finitely generated groups $G$ and $H$ are commensurable, then $G$ is continuous automatic (respectively continuous asynchronous automatic) if and only if $H$ is.
\end{corollary}

\subsection{Baumslag--Solitar groups}\label{subsec:BaumslagSolitar}

Recall that the \newword{Baumslag--Solitar groups} are the family of groups
\[
BS(m,n) = \langle x,y \mid yx^m = x^ny\rangle
\]
for $m,n\ne 0$. 

For $m,n\geq 1$, an asynchronous automatic structure $L$ on $BS(m,n)$ is described in \cite[Section~7.4]{ECHLPT}.  In particular, $L$ is the set of all freely reduced words over the generating set $\{x,y,x^{-1},y^{-1}\}$ of the form
\[
x^a y^{\epsilon_1}x^{b_1}\cdots y^{\epsilon_k}x^{b_k}
\]
where $k\geq 0$, $a\in\Z$, each $\epsilon_i=\pm 1$, and each $b_i$ satisfies:
\[
\epsilon_i=1\;\Rightarrow\; 0\leq b_i<m
\qquad\text{and}\qquad 
\epsilon_i=-1\;\Rightarrow\; 0\leq b_i<n.
\]
The left action of $x$ simply replaces $x^a$ by $x^{a+1}$, but the left action of $y$ is more complicated.

\begin{theorem}\label{thm:BSAuto}
The Baumslag--Solitar group $BS(m,n)$
is continuous asynchronous automatic for all $m,n\ne 0$. Thus $BS(m,n)$ embeds into the rational group~$\mathcal{R}_2$.
\end{theorem}
\begin{proof}
For $m,n\geq 1$, we will prove that the automatic structure $L$ described above is continuous using \cref{prop:ContinuityConditionMN}. For negative values of $m$ and $n$,  recall that $BS(-n,-m)= BS(m,n)$, and $BS(m,-n)$ is commensurable to $BS(m,n)$ (see \cite[Lemma~6.1]{CKZ}), so these cases will follow from the results in~\Cref{subsec:Commensurability}. 

For the left action of~$x$ or $x^{-1}$, let $N\in \N$, let $M=N+1$, and let $g,h\in BS(m,n)$ with $|g\land h|_L\geq M$. The left action of $x^{\pm 1}$ on $L$ simply replaces the initial $x^a$ of a normal form with $x^{a\pm 1}$, so it follows easily that $|x^{\pm 1}g\land x^{\pm 1}h|_L\geq M-1 = N$.

For the left action of $y$, let $N\in\mathbb{N}$, let $K= (N+2n)m/n$ and let 
\[
M=\left\lceil\max\biggl(K+\max(m,n),\, N + \left(\frac{K}{m}+1\right)|m-n| + 2n\biggr)\right\rceil.
\]
Let $g,h\in BS(m,n)$ so that $|g\land h|_L \geq M$. We must prove that $|yg\land yh|_L\geq N$.

The left action of $y$ on $L$ works as follows.  If we write $a$ as $qm+r$ for some $q\in\Z$ and $0\leq r< m$, then $yx^a=yx^{qm+r}=x^{qn}yx^r$ in~$BS(m,n)$.  Then the left action of $y$ on $L$ consists of replacing the initial $x^a$ by $x^{qn}yx^r$, and then freely reducing the resulting word.  Such reductions occur if and only if $r=0$ and $\epsilon_1=-1$, in which case we must freely reduce $x^{qn}yy^{-1}x^{b_1}$, where $qn$ might be negative.

Since $M\geq K+\max(m,n)$, there are two cases:
\begin{enumerate}
    \item The normal forms for $g$ and $h$ start with the same $x^a y^{\epsilon_1}x^{b_1}$, where $|a| \leq K$.
    \item There is $a\in\Z$ with $|a|\geq K$ and $x^a$ is a prefix of $g\wedge h$.
\end{enumerate}
In the first case, note first that
\[
|q| \leq \frac{|a|}{m}+1 \leq \frac{K}{m}+1.
\]
When we replace $yx^a=yx^{qm+r}$ by $x^{qn}yx^r$, the length of this prefix reduces by at most $|qn-qm|$, and then the subsequent cancellation (if $r=0$ and $\epsilon_1 = -1$) reduces the length by at most~$2n$ (since in this case $0\leq b_1<n$).  It follows that the normal forms for $yg$ and $yh$ share a common prefix of length at least
\[
M - |qm-qn| - 2n \geq M- \biggl(\frac{K}{m}+1\biggr)\,|m-n| - 2n \geq N,
\]
so $|yg\land yh|_L \geq N$.  

In the second case, note first that
\[
|q| \geq \frac{|a|}{m}-1 \geq \frac{K}{m}-1.
\]
In this case, if $\epsilon_1=-1$ then $b_1<n$, so at most $n$ letters from the word $x^{qn}$ could cancel, so the normal forms for $yg$ and $yh$ will both start with a power of $x$ of size at least
\[
|qn|-n\geq \biggl(\frac{K}{m}-1\biggr)n - n = \biggl(\biggl((N+2n)m/n\biggr)/m-1\biggr)n-n= N,
\]
and therefore $|yg\land yh|_L\geq N$.

The argument for the left action of $y^{-1}$ is similar, with the roles of $m$ and $n$ reversed.  By \cref{prop:ContinuityConditionMN}, we conclude that $L$ is continuous, so $BS(m,n)$ is continuous asynchronous automatic, for $m,n\geq 1$, and hence for all $m,n\ne 0$.
\end{proof}

\subsection{Artin groups of finite type}\label{subsec:ArtinGroups}
Given constants $m_{ij}\in \{2,3,\ldots,\infty\}$ for $1\leq i<j\leq n$, the associated \newword{Artin group} is
\[
A = \langle a_1,\ldots,a_n \mid \underbrace{a_ia_ja_i\cdots}_{m_{ij}}=\underbrace{a_ja_ia_j\cdots}_{m_{ij}}\text{ for all $i<j$ with $m_{ij}\ne \infty$}\rangle,
\]
where the two products are alternating words of length $m_{ij}$. 
The elements $a_1,\ldots,a_n$ are called \newword{Artin generators}.
An Artin group has \newword{finite type} if the quotient (Coxeter) group $W$ obtained by adding the relations $a_i^2=1$ for all~$i$ is finite.  The goal of this subsection is to prove the following theorem.

\begin{theorem}\label{thm:ArtinGroups}
Every Artin group $A$ of finite type has a continuous automatic structure.  Thus every such $A$ embeds into the rational group~$\mathcal{R}_2$.
\end{theorem}

In particular, this theorem holds for braid groups, which correspond to $m_{i,i+1} = 3$, and $m_{ij}=2$ for $j\geq i+2$.  The proof of this theorem occupies the remainder of this section.

Charney~\cite{CharBiautomaticArtin} proved that Artin groups of finite type are automatic (indeed biautomatic), generalizing a proof for braid groups due to Thurston~\cite{ECHLPT}.  This proof was later generalized to the class of Garside groups by Dehornoy~\cite{DehoGarside}.  Charney's proof uses a normal form due to Deligne \cite{Deli}, which we will now describe together with other
standard properties and constructions for Artin groups of finite-type
which can broadly be found in \cite{BrSa,CharBiautomaticArtin,ParisArtinKpi1}.

If $A$ is an Artin group of finite type, the submonoid $A^+$ generated by the Artin generators is called the \newword{positive submonoid}.  This monoid is finitely presented, and by a theorem of Brieskorn and Saito \cite[Proposition~5.5 and Theorem~5.6]{BrSa}, the relations in the positive submonoid are exactly the same as those for the Artin group (see also \cite{Deli,ParisArtinKpi1} for other perspectives).  Since all the relations in $A^+$ equate words of the same length, the length function $x\mapsto |x|$ is a well-defined homomorphism $A^+\to\N$.

There is a natural partial order on $A^+$ defined by $x\leq y$ if $x$ is  a left divisor of $y$, i.e.\ if $xz=y$ for some $z\in A^+$.  The Artin generators have a unique least upper bound $\Delta$ in this partial order, known as the \newword{Garside element}. 
This has the following properties: 

\begin{enumerate}
    \item $A^+$ is generated by the set $(1,\Delta]=\{z \in A^+ \mid 1 < z \le \Delta \}$ of nontrivial left divisors of~$\Delta$.
    \item For each nontrivial $x\in A^+$, there is a unique maximal element $\mathrm{pref}(x)\in (1,\Delta]$ for which $\mathrm{pref}(x)\leq x$.
    \item\label{item:ConjugationProperty} The square $\Delta^2$ lies in the center of~$A$, and conjugation by $\Delta$ is an involution that permutes the Artin generators.
    \item For every $x\in A$ there exists a $j\in \mathbb{N}$ such that $\Delta^jx\in A^+$.
\end{enumerate}
We will describe the Deligne normal form using the generating set $(1,\Delta]$ for~$A$ as opposed to using the Artin generators. First, given any $x\in A^+$, the \newword{left-greedy normal form} for $x$ is the word $x_1\cdots x_n$ over $(1,\Delta]$ for which $x_1=\mathrm{pref}(x)$, and then $x_2=\mathrm{pref}(x_1^{-1}x)$ if the remainder $x_1^{-1}x$ is nontrivial, and so forth.  Note that this process terminates since $|x|$ is finite and each $|x_i|>0$. Note also that it follows from property~(\ref{item:ConjugationProperty}) that conjugation by $\Delta$ permutes the generating set $(1,\Delta]$, and therefore all of the $\Delta$'s in a left-greedy normal form must lie at the beginning of the word.

The \newword{Deligne normal form} for an element $x\in A$ is the word $\Delta^{-j}x_1\cdots x_n$, where $j$ is the smallest non-negative integer for which $\Delta^j x\in A^+$, and $x_1\cdots x_n$ is the left-greedy normal form for~$\Delta^jx$.  Charney~\cite{CharBiautomaticArtin} gave a complete characterization of the language $L$ of all Deligne normal forms.  If $x,y\in (1,\Delta]$, we write $x\to y$ if $\mathrm{pref}(xy)=x$.  Charney proved that
\[
L=\{\Delta^{-j} x_1\cdots x_n \mid x_1\to x_2\to\cdots\to x_n\text{ and }x_1\ne \Delta\text{ if }j>0\}.
\]
It follows that the boundary $\partial L$ is a subshift of finite type (indeed, a topological Markov chain) over the alphabet $(1,\Delta]\cup \{\Delta^{-1}\}$, with the allowed pairs being $xy$ whenever $x\to y$, as well as $\Delta^{-1}\Delta^{-1}$ and $\Delta^{-1}x$ for all $x\in(1,\Delta)$.

\begin{proof}[Proof of \cref{thm:ArtinGroups}]
Charney~\cite{CharBiautomaticArtin} proved that the Deligne normal form $L$ is an automatic structure for~$A$.  We claim that $L$ is a continuous normal form.

We begin by recalling the action of the generators $(1,\Delta]\cup \{\Delta^{-1}\}$ on $L$ as described by Charney.  First, the action of $\Delta^{-1}$ on $L$ consists of prepending $\Delta^{-1}$ and then freely reducing,
and it follows easily that
\[
|x\land x'|_L\geq N+1\quad\Rightarrow\quad |\Delta^{-1}x\land \Delta^{-1}x'|_L \geq N
\]
for all $N\in\mathbb{N}$ and $x,x'\in A$. 
As for elements $y\in (1,\Delta]$, the left-action of $y$ works as follows:
\begin{enumerate}
    \item If $x_1\cdots x_n$ is a left-greedy normal form, then $y\cdot (x_1\cdots x_n)$ starts with $z_1=\mathrm{pref}(yx_1)$.  Furthermore, there exists a $y'\in[1,\Delta]$ so that $yx_1=z_1y'$, and $y\cdot (x_1\cdots x_n)$ is the concatenation of $z_1$ with $y'\cdot (x_2\cdots x_n)$.
    
    \item If $\Delta^{-j}x_1\cdots x_n$ is a Deligne normal form with $j> 0$, then there exists a $y'\in (1,\Delta]$ so that $y\Delta^{-j}=\Delta^{-j} y'$, and $y\cdot (\Delta^{-j}x_1\cdots x_n)$ is obtained by freely reducing the concatenation of $\Delta^{-j}$ with $y'\cdot (x_1\cdots x_n)$.
\end{enumerate}
The free reduction in case (2) only occurs if $y'\cdot (x_1\cdots x_n)$ begins with some power of $\Delta$, in which case some word $\Delta^{-k}\Delta^k$ must be canceled.  It follows from case~(1) that
\[
|x\land x'|_{L}\geq N \quad\Rightarrow\quad |yx\land yx'|_L\geq N
\]
whenever $x,x'\in A^+$, but the case where $x,x'\in A\setminus A^+$ is more complicated.

For this remaining case, the key observation is that if $x_1\cdots x_n$ is a left-greedy normal form and $x_1\ne \Delta$, then at most $|y|$ of the generators at the beginning of $y\cdot (x_1\cdots x_n)$ can be~$\Delta$.  This is because $y\cdot (x_1\cdots x_n)$ is the concatenation of some $z_1\in (1,\Delta]$ with some $y'\cdot (x_2\cdots x_n)$, where $yx_1=z_1y'$.  Since $|y|+|x_1|=|z_1|+|y'|$ and $|z_1|>|x_1|$ whenever $z_1=\Delta$, we  must have $|y'|<|y|$ whenever $z_1=\Delta$, so the result follows by induction on $|y|$.

We now claim that
\[
|x\land x'|_L\geq N+2|y| \quad\Rightarrow\quad |yx\land yx'|_L\geq N
\]
for all $N\in\mathbb{N}$ and $x,x'\in A\setminus A^+$.  To prove this, observe that if the Deligne normal forms for $x$ and $x'$ both start with $\Delta^{-N-|y|}$, then the Deligne normal forms for $yx$ and $yx'$ both start with $\Delta^{-N}$, and hence $|yx\land yx'|_L\geq N$.  If instead the Deligne normal forms for $x$ and $x'$ start with $\Delta^{-j}x_1\cdots x_{k}$ for some $j< N+|y|$ and $k=(N+2|y|)-j>|y|$, then the Deligne normal forms for \(yx\) and \(yx'\) both start with an initial prefix \(\Delta^{-j'}x'_1\cdots x'_{k'}\) of the Deligne normal form of \(y\cdot(\Delta^{-j}x_1\cdots x_k)\), where \(j'+k'\geq j+k-2|y|\geq N\), since the first \(k\) positive factors produced by the left-greedy multiplication algorithm depend only on the first \(k\) input factors, and at most \(|y|\) of these can cancel against the initial negative powers of \(\Delta\).
Thus $|yx\land yx'|_L\geq N$. We conclude that $L$ is a continuous normal form for $A$ by Proposition \ref{prop:ContinuityConditionMN}.
\end{proof}

\section{CAT(0) cube complexes} \label{sec: background}

The goal of this section is to prove that virtually torsion-free, cocompactly cubulated groups are continuously automatic.  Throughout this section, we assume all $\CAT(0)$ cube complexes are locally finite.  In particular, we want to exploit \cref{thm:groupoid-group} and \cref{thm:MainTheorem2}. Hence, we just need to show that the Niblo--Reeves automatic structure \cite{NiReGeometryCubeComplexes} is continuous. In the process of doing so, we describe an important connection between the normal form boundary and the Roller boundary \cite{Rol,BCGNW}. 

\subsection{Hyperplanes and the Roller boundary}
Recall that a \newword{midcube} of the unit cube $[0,1]^n$ is any subspace obtained by setting one of the coordinates equal to $1/2$.  A connected subspace of a $\CAT(0)$ cube complex is called a \newword{hyperplane} if its intersection with each cube $C$ is either empty or is a midcube of~$C$. Every edge of a $\CAT(0)$ cube complex crosses exactly one hyperplane, and each hyperplane separates a $\CAT(0)$ cube complex into two connected components known as \newword{half-spaces}.  See \cite[Chapter~5]{Schw} for further background on hyperplanes and half-spaces.

\begin{figure}
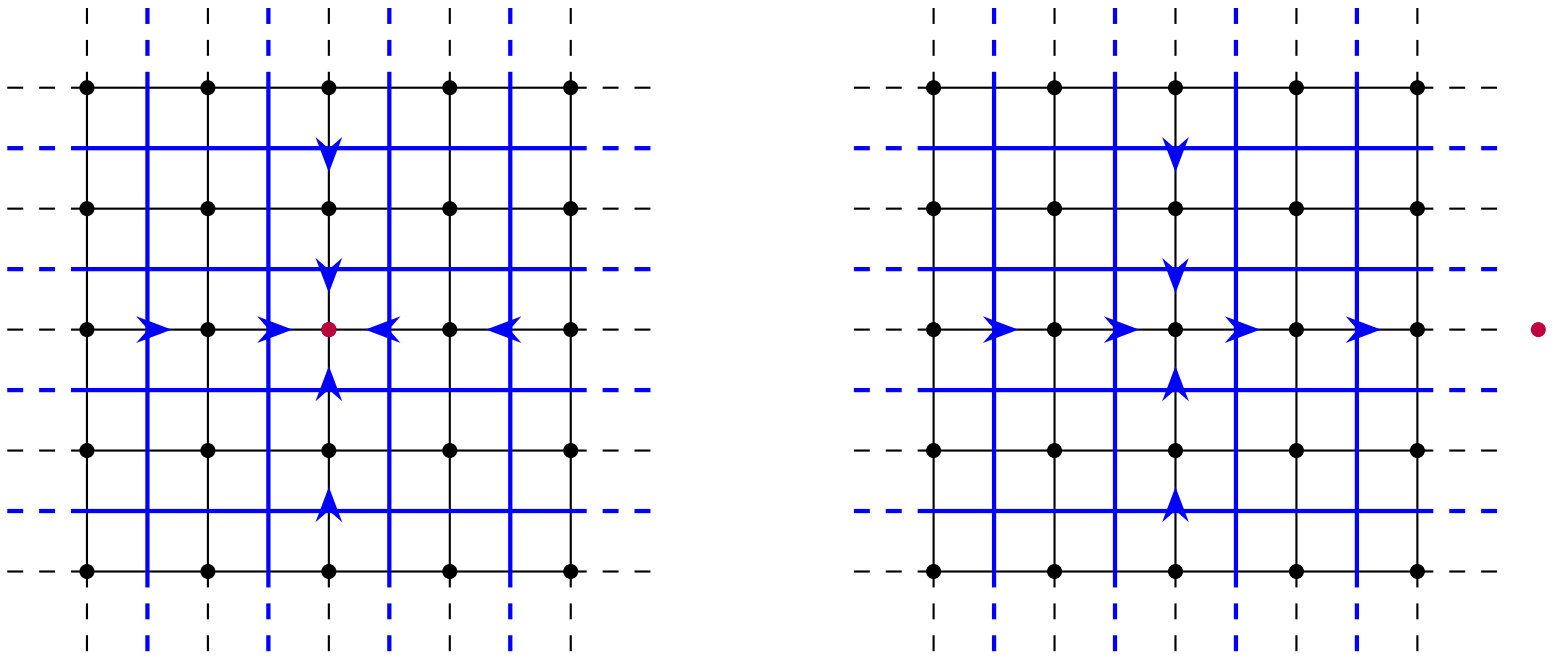

    \centering
\TwoUltrafilters
    \caption{On the left, a geometric representation of $\delta_v$ for some $v \in Y^{(0)}$. On the right, a geometric representation of a function belonging to $\partial Y$.}
    \label{fig:ultrafilters}
\end{figure}

We can use hyperplanes and half-spaces to define the Roller boundary of a $\CAT(0)$ cube complex.  Given a $\CAT(0)$ cube complex $Y$, let $\mathcal{H}(Y)$ be the set of all hyperplanes in~$Y$, and for each hyperplane $H$, let $h_0(H)$ and $h_1(H)$ denote the two corresponding half-spaces, where the assignment of $0$ and $1$ is arbitrary.  Given a vertex $v\in Y^0$, we can define a function $\delta_v\colon \mathcal{H}(Y)\to \{0,1\}$ by
\[
\delta_v(H) = \begin{cases}0 & \text{if }v\in h_0(H), \\ 1 & \text{if }v\in h_1(H).\end{cases}
\]
Then the mapping $v\mapsto \delta_v$ gives an embedding of the discrete space $Y^0$ into the Cantor space $\{0,1\}^{\mathcal{H}(Y)}$.  The set of accumulation points of $Y^0$ in $\{0,1\}^{\mathcal{H}(Y)}$ is known as the \newword{Roller boundary} of~$Y$, denoted~$\partial Y$. See \cref{fig:ultrafilters} for a geometric interpretation.

\subsection{Normal diagonal paths}

If $v\in Y^0$, we say that a hyperplane $H$ is \newword{adjacent} to $v$ if there exists an edge emanating from $v$ that crosses~$H$. 
A \newword{diagonal edge} in a $\CAT(0)$ cube complex $Y$ is any line segment that connects two opposite corners of a cube in~$Y$.  Note that each edge of $Y$ is also a diagonal edge, since it connects two opposite corners of a $1$-cube.  A path of diagonal edges in $Y$ is called a \newword{diagonal path}, and the sequence of cubes crossed by a diagonal path is called a \newword{cube path} in the literature
(see \cite[Section~3]{NiReGeometryCubeComplexes} and compare the conventions in \cite[Definition~2.22 and Remark~2.23]{HartnickIncertiMedici2023}).

We will prefer to deal with diagonal paths rather than cube paths.

\begin{figure}
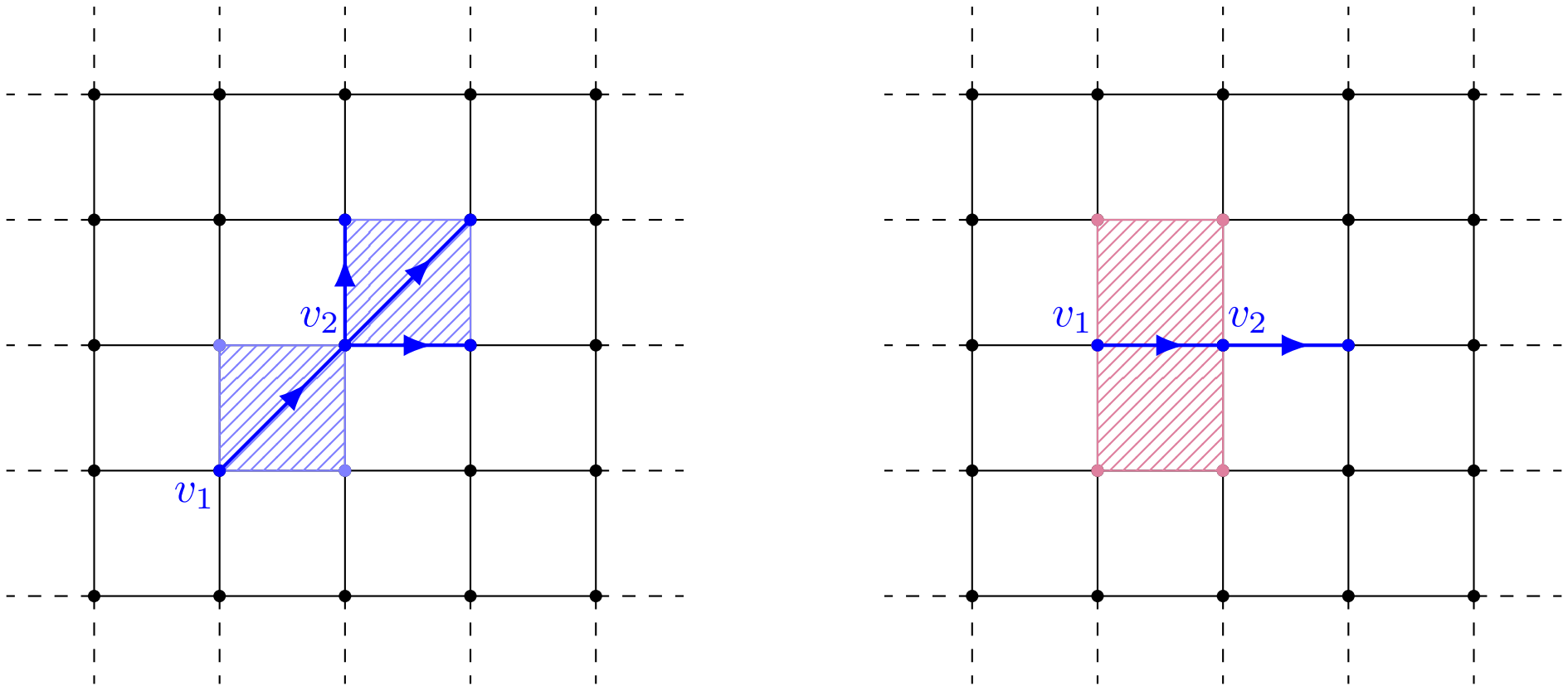

\centering
\CubePaths
    \caption{On the left there are three normal diagonal paths possible after the diagonal edge from $v_1$ to $v_2$, while on the right there is only one possible normal diagonal path to continue such diagonal edge.}
    \label{fig:NCP}
\end{figure}

A diagonal path with vertices $v_0,\ldots,v_n$ is \newword{normal} if for each~$i$, the diagonal edge from $v_i$ to $v_{i+1}$ crosses precisely the set of all hyperplanes that are adjacent to $v_i$ and separate $v_i$ from $v_n$. See \cref{fig:NCP} for an example.
We will use the following facts about normal diagonal paths:

\begin{enumerate}
    \item If $v$ and $w$ are vertices of $Y$, there exists a unique normal diagonal path from $v$ to~$w$.
    \item A diagonal path with vertices $v_0,\ldots,v_n$ is normal if and only if each subpath $v_i,v_{i+1},v_{i+2}$ consisting of two consecutive diagonal edges is normal.  In particular, every subpath of a normal diagonal path is normal.
    \item A normal diagonal path crosses each hyperplane at most once.
\end{enumerate}

\begin{figure}
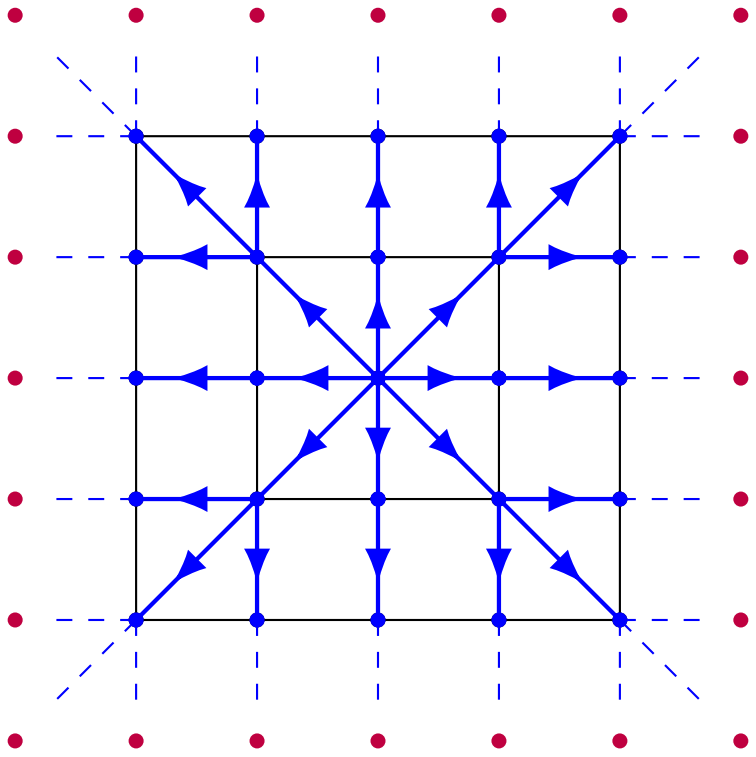

\RollerZSquared
\caption{The Roller boundary for a square-tiled plane is the Gromov boundary of a normal diagonal tree based at any vertex.}
\label{fig:Z2_tree}
\end{figure}

See \cite[Section 3]{NiReGeometryCubeComplexes} for proofs (phrased using normal cube paths).  If $v$ is a vertex of~$Y$, it follows from the statements above that the union of all normal diagonal paths starting at $v$ is a rooted tree of diagonal edges that contains all of the vertices of~$Y$.  We will refer to this as the \newword{normal diagonal tree} rooted at~$v$ (see \cref{fig:Z2_tree}).

The following theorem does not seem to have previously appeared in the literature.

\begin{theorem} \label{thm:homeo-boundaries}
The Roller boundary of a locally finite $\CAT(0)$ cube complex is naturally homeomorphic to the Gromov boundary of any normal diagonal tree.
\end{theorem}
\begin{proof}
Let $Y$ be a locally finite $\CAT(0)$ cube complex with Roller boundary $\partial Y$.  Let $v\in Y^0$ be a vertex in $Y$, let $\mathcal{T}_v$ be the normal diagonal tree rooted at~$v$, and let $\partial\mathcal{T}_v$ be its Gromov boundary.  We will prove that there exists a continuous injection $h\colon Y^0\cup \partial \mathcal{T}_v\to Y^0\cup \partial Y$ which restricts to the identity on~$Y^0$.  Since the domain and codomain are compact Hausdorff and $Y^0$ is dense in both, it follows that $h$ is a homeomorphism.

To define $h$, observe that any infinite path in $\mathcal{T}_v$ starting at the root crosses each hyperplane in $Y$ at most once, since all of its finite prefixes are normal diagonal paths.  It follows that the sequence of vertices on such a path converges to a point in~$\partial Y$, and this determines a mapping $h\colon Y^0\cup \partial\mathcal{T}_v\to Y^0\cup \partial Y$. 

To prove that $h$ is continuous, we claim that each hyperplane $H\in\mathcal{H}(Y)$ is crossed by only finitely many edges of $\mathcal{T}_v$.  This follows from a basic fact of $\mathrm{CAT}(0)$ cubical geometry: if $w$ is a vertex and $H$ is a hyperplane which is not adjacent to~$w$, then there exist only finitely many hyperplanes $H'$ that separate $w$ from $H$, and at least one of these is adjacent to~$w$.  In particular, if there are $n$ hyperplanes that separate the base vertex $v$ from a hyperplane $H$, then any normal diagonal path emanating from $v$ that crosses $H$ must do so after at most $n+1$ steps.  We conclude that all edges of $\mathcal{T}_v$ that cross $H$ lie in the first $n+1$ levels of the tree, so there are finitely many such edges.

Now, for each $H\in \mathcal{H}(Y)$ and $\delta\in \{0,1\}$, consider the set $S(H,\delta)$ of all points in $\{0,1\}^{\mathcal{H}(Y)}$ that assign a $\delta$ to $H$.  Such sets form a subbasis for the topology on $\{0,1\}^{\mathcal{H}(Y)}$, and by the results of the previous paragraph each $h^{-1}\bigl(S(H,\delta)\bigr)$ is clopen in $Y^0\cup \partial \mathcal{T}_v$, so it follows that $h$ is continuous.

Finally, to prove that $h$ is injective, consider any pair of distinct infinite paths $\alpha,\alpha'$ in $\mathcal{T}_v$ starting at the root, which pass through vertices $\{w_n\}$ and $\{w_n'\}$, respectively.  Let $k$ be the maximum integer for which $w_k=w_k'$, so $w_{k+1}$ and $w_{k+1}'$ are distinct vertices connected to $w_k$ by diagonal edges.  Let $H$ be a hyperplane that separates $w_{k+1}$ from $w_{k+1}'$, and suppose without loss of generality that $w_k$ is on the same side of $H$ as $w_{k+1}$, with $w_{k+1}'$ on the opposite side. Now, for all $n > k$, the subpath of $\alpha$ from $w_k$ to $w_n$ is a normal diagonal path, as is the subpath of $\alpha'$ from $w_k$ to~$w_n'$. Since $H$ is adjacent to $w_k$ and the diagonal edge from $w_k$ to $w_{k+1}$ does not cross $H$, all of the vertices $w_n$ for $n> k$ lie on the same side of~$H$ as~$w_k$.  But since the diagonal edge from $w_k$ to $w_{k+1}'$ crosses~$H$, all of the vertices $w_n'$ for $n>k$ lie on the opposite side of~$H$.  It follows that the sequences $\{w_n\}$ and $\{w_n'\}$ do not converge to the same point in $\partial Y$, which proves that $h$ is injective.
\end{proof}

\subsection{Continuous automaticity}

Recall that a group is \newword{cocompactly cubulated} if it acts properly, cocompactly, and cellularly by isometries on a $\CAT(0)$ cube complex.  Such a group is torsion-free if and only if its action on the $\CAT(0)$ cube complex is free.

The goal of this section is to prove the following theorem.

\begin{theorem}\label{thm:CubulatedGroups}
Every torsion-free, cocompactly cubulated group has a continuous automatic structure.  In particular, every such group embeds into~$\mathcal{R}_2$.
\end{theorem}

Let $G$ be a group acting freely, cocompactly, and cellularly by isometries on a $\CAT(0)$ cube complex~$Y$.  Note then that $Y$ is necessarily locally finite.  Let $Y/G$ denote the quotient, with quotient map $q\colon Y\to Y/G$.  Note that $Y/G$ is itself a CW complex, with vertices $(Y/G)^0 = q(Y^0) = Y^0/G$.

Let $\mathcal{G}$ denote the fundamental groupoid $\pi_1(Y/G,Y^0/G)$.  That is, $\mathcal{G}$ is the groupoid whose objects are points in $Y^0/G$, and whose morphisms are homotopy classes of paths between points in~$Y^0/G$.  We use the natural convention\footnote{This convention has the strange property that each element $\gamma\in \mathcal{G}$ is actually a homotopy class of paths from $t(\gamma)$ to $s(\gamma)$.  For this reason, we will avoid the ``source'' and ``target'' terminology for elements of~$\mathcal{G}$, as well as the notations $s$ and~$t$.} for concatenations of paths, where $\gamma\gamma'$ is the path $\gamma$ followed by the path $\gamma'$. The isotropy groups of $\mathcal{G}$ are isomorphic to $\pi_1(Y/G)\cong G$, so by \cref{thm:groupoid-group} it suffices to prove that the groupoid $\mathcal{G}$ is continuous automatic.

We now describe a known automatic structure on $\mathcal{G}$ introduced by Niblo and Reeves \cite{NiReGeometryCubeComplexes}.  Any oriented diagonal edge in $Y$ has an image in $Y/G$, which is a path between two vertices in $Y^0/G$.  Let $X$ be the set of all homotopy classes of such paths.  Note that $X$ is finite, since there are only finitely many $G$-orbits of oriented diagonal edges.  Any diagonal path in $Y$ determines a word in $X^\text{allowed}$, and the set of normal diagonal paths is $G$-invariant, so the normal diagonal paths in $Y$ determine a language $L\subseteq X^\text{allowed}$.  (Note that this includes the empty path at each vertex.) Niblo and Reeves proved that $L$ is a normal form for $\mathcal{G}$, and that  $(X,L)$ is an automatic (actually biautomatic) structure on~$\mathcal{G}$.

\begin{proof}[Proof of \cref{thm:CubulatedGroups}]
We will prove that the automatic structure $(X,L)$ given by Niblo and Reeves \cite{NiReGeometryCubeComplexes} is continuous.

First, observe that there is a natural right action of the groupoid $\mathcal{G}$ on $Y^0$ by monodromy, which we denote by $(v,\gamma)\mapsto v^\gamma$. That is, given a $v\in Y^0$ and a homotopy class of paths $\gamma\in\mathcal{G}$ starting at $q(v)$, we can lift a representative of $\gamma$ to a path in $Y$ starting at~$v$, and we denote the endpoint of this path by $v^\gamma$.

For each vertex $u\in Y^0/G$, let $L_u$ be the set of all words in $L$ that correspond to paths starting at~$u$.  If $v\in Y^0$, then each word in $L_{q(v)}$ determines a normal diagonal path starting at~$v$, and the union of these paths is the normal diagonal tree~$\mathcal{T}_v$.  It follows from this that $L_{q(v)}$ is prefix-closed, and $\partial L_{q(v)}$ is homeomorphic to the Gromov boundary $\partial \mathcal{T}_v$.  Indeed, let $\phi_v\colon L_{q(v)}\to Y^0$ be the natural bijection from the language $L_{q(v)}$ to the nodes of tree $\mathcal{T}_v$ given by $\phi_v(\alpha)=v^{\pi(\alpha)}$, where \mbox{$\pi\colon L\to \mathcal{G}$} is the canonical surjection.  By  \cref{thm:homeo-boundaries}, this mapping $\phi_v$ extends to a homeomorphism $L_{q(v)}\cup \partial L_{q(v)}\to Y^0\cup \partial Y$, where $\partial Y$ is the Roller boundary.  Note that elements of $G$ map normal diagonal trees to normal diagonal trees, so $g\cdot \phi_v(\alpha)=\phi_{g\cdot v}(\alpha)$ for all $g\in G$, $v\in Y^0$, and $\alpha\in L_{q(v)}$.

Our goal is to show that the left action of $\mathcal{G}$ on $L$ extends to a continuous left action of $\mathcal{G}$ on $L\cup \partial L$.  Let $\gamma\in \mathcal{G}$, choose any $v\in Y^0$ so that the paths in $\gamma$ start at $q(v)$, and let $w=v^\gamma$.  Then $\gamma$ acts as the homeomorphism $L_{q(w)}\to L_{q(v)}$ that maps $\alpha\mapsto \beta$ if and only if $\pi(\beta) = \gamma\,\pi(\alpha)$.  Note then that any such $\alpha$ and $\beta$ satisfy
\[
\phi_v(\beta) = v^{\pi(\beta)} = v^{\gamma\,\pi(\alpha)} = (v^\gamma)^{\pi(\alpha)} = w^{\pi(\alpha)} = \phi_w(\alpha)
\]
That is, the left action of $\gamma$ maps $L_{q(w)}$ to $L_{q(v)}$ via $\phi_v^{-1}\circ \phi_w$.  Since $\phi_w$ extends to a homeomorphism $L_{q(w)}\cup \partial L_{q(w)}\to Y^0\cup \partial Y$, and $\phi_v^{-1}$ extends to a homeomorphism $Y^0\cup \partial Y\to L_{q(v)}\cup \partial L_{q(v)}$, the left action of $\gamma$ extends to the composition
\[
L_{q(w)}\cup \partial L_{q(w)}\to Y^0 \cup \partial Y \to L_{q(v)}\cup \partial L_{q(v)},
\]
as desired.

We conclude that $(X,L)$ is a continuous automatic structure on $\mathcal{G}$.  Since the isotropy group $\mathcal{G}_{u\to u}$ is isomorphic to $\pi_1(Y/G,u)\cong G$ for any point $u\in Y^0/G$, it follows from \cref{thm:groupoid-group} that $G$ is continuous automatic. 
\end{proof}

\begin{remark}\label{rem:ItsTheRollerBoundary}
Note that if $v\in Y^0$, then the proof above shows that the Roller boundary $\partial Y$ of $Y$ is homeomorphic to the boundary $\partial L_{q(v)}$ of all normal forms of elements of the groupoid $\mathcal{G}$ that represent paths starting at~$q(v)$.  By \cref{rem:GroupoidBoundaryRelationships}, the normal form boundary for the isotropy group $G_{q(v)\to q(v)}\cong G$ is a subset of this: it is the boundary $\partial L_{q(v)\to q(v)}$ of all normal forms of elements in the isotropy group.  In particular, it is possible to show that the normal form boundary of $G$ is precisely the subset of the Roller boundary $\partial Y$ consisting of points that lie in the closure of the orbit $Gv$ in $Y^0\cup \partial Y$.  This is not typically the whole Roller boundary.  For example, if $Y$ is a square-tiled plane and $\Z^2$ acts on $Y$ by even translations (with four orbits of vertices), then only half of the points in the Roller boundary lie in the corresponding normal form boundary of~$\Z^2$.
\end{remark}

\begin{remark}
Though Niblo and Reeves only define an automatic structure for cocompactly cubulated groups that are torsion-free, \'{S}wi{\fontencoding{T1}\selectfont\k{a}}tkowski extends this result to cocompactly cubulated groups with torsion~\cite{Swi}, and also proves that various other groups are automatic, including groups acting geometrically on 6-systolic simplicial complexes, certain groups acting on buildings, and so forth.  It would be interesting to extend \'{S}wi{\fontencoding{T1}\selectfont\k{a}}tkowski's results to the context of continuous automatic groups.
\end{remark}

\bibliographystyle{belkplain}
\bibliography{belkrefs}

\end{document}

%% file: tikzpictures.tex
\newcommand{\LTwoLanguage}{%
\begin{tikzpicture}[blue,scale=0.8,
  every node/.style={circle, fill=black, inner sep=1pt}]

\def\maxX{2}
\def\maxY{2}

\foreach \x in {-2,...,2} {
  \foreach \y in {-2,...,2} {
    \node at (\x,\y) {};
  }
}

\foreach \x in {-2,...,2} {
  \draw[dashed] (\x,2) -- (\x,2.7);
  \draw[dashed] (\x,-2) -- (\x,-2.7);
}
\foreach \y in {-2,...,2} {
  \draw[dashed] (2,\y) -- (2.7,\y);
  \draw[dashed] (-2,\y) -- (-2.7,\y);
}

\draw[dashed] (2,2) -- (2.7,2.7);
\draw[dashed] (-2,2) -- (-2.7,2.7);
\draw[dashed] (2,-2) -- (2.7,-2.7);
\draw[dashed] (-2,-2) -- (-2.7,-2.7);

\node at (0,0) {};

\tikzset{
  my mid arrow/.style={
    postaction={decorate},
    decoration={markings,
      mark=at position 0.7 with {\arrow{Latex}}
    }
  }
}

\begin{scope}[
  blue,
  every node/.style={circle, fill=blue, inner sep=1pt},
  ->/.style={my mid arrow},
  thick
]

\def\maxdepth{2}

\node at (0,0) {};

\foreach \dx/\dy in {1/0, -1/0, 0/1, 0/-1} {
  \node at (\dx,\dy) {};

  \pgfmathtruncatemacro\px{2*\dx}
  \pgfmathtruncatemacro\py{2*\dy}
  \draw[->] (\dx,\dy) -- (\px,\py);
  \node at (\px,\py) {};

  \pgfmathtruncatemacro\pxx{3*\dx}
  \pgfmathtruncatemacro\pyy{3*\dy}
}

\foreach \dx/\dy in {1/1, -1/1, -1/-1, 1/-1} {
  \draw[->] (0,0) -- (\dx,\dy);
  \node at (\dx,\dy) {};

  \pgfmathtruncatemacro\xB{2*\dx}
  \pgfmathtruncatemacro\yB{2*\dy}
  \draw[->] (\dx,\dy) -- (\xB,\yB);
  \node at (\xB,\yB) {};

  \pgfmathtruncatemacro\px{2*\dx + \dy}
  \pgfmathtruncatemacro\py{2*\dy + \dx}
}

\foreach \dx/\dy in {-1/0, 0/1, 0/-1} {
  \pgfmathtruncatemacro\px{2*\dx}
  \pgfmathtruncatemacro\py{2*\dy}
  \draw[->] (\dx+1,\dy) -- (\px+1,\py);
  \node at (\px+1,\py) {};
}

\foreach \dx/\dy in {1/0, 0/1, 0/-1} {
  \pgfmathtruncatemacro\px{2*\dx}
  \pgfmathtruncatemacro\py{2*\dy}
  \draw[->] (\dx-1,\dy) -- (\px-1,\py);
  \node at (\px-1,\py) {};
}

\foreach \dx/\dy in {1/0, -1/0, 0/-1} {
  \pgfmathtruncatemacro\px{2*\dx}
  \pgfmathtruncatemacro\py{2*\dy}
  \draw[->] (\dx,\dy+1) -- (\px,\py+1);
  \node at (\px,\py+1) {};
}

\foreach \dx/\dy in {1/0, -1/0, 0/1} {
  \pgfmathtruncatemacro\px{2*\dx}
  \pgfmathtruncatemacro\py{2*\dy}
  \draw[->] (\dx,\dy-1) -- (\px,\py-1);
  \node at (\px,\py-1) {};
}

\end{scope}

\foreach \x in {-2,...,2} {
  \node[purple] at (\x,3) {};
  \node[purple] at (\x,-3) {};
}
\foreach \y in {-2,...,2} {
  \node[purple] at (3,\y) {};
  \node[purple] at (-3,\y) {};
}
\node[purple] at (3,3) {};
\node[purple] at (3,-3) {};
\node[purple] at (-3,3) {};
\node[purple] at (-3,-3) {};

\end{tikzpicture}%
}

\newcommand{\LThreeLanguage}{%
\begin{tikzpicture}[blue,scale=0.8,
  every node/.style={circle, fill=black, inner sep=1pt}]

\def\maxX{2}
\def\maxY{2}

\foreach \x in {-2,...,2} {
  \foreach \y in {-2,...,2} {
    \node at (\x,\y) {};
  }
}

\foreach \x in {-2,...,2} {
  \draw[dashed] (\x,2) -- (\x,2.7);
}

\draw[dashed] (0,-2) -- (0,-2.7);

\foreach \y in {-2,...,0} {
  \draw[dashed] (2,\y) -- (2.7,\y);
  \draw[dashed] (-2,\y) -- (-2.7,\y);
}

\node at (0,0) {};

\tikzset{
  my mid arrow/.style={
    postaction={decorate},
    decoration={markings,
      mark=at position 0.7 with {\arrow{Latex}}
    }
  }
}

\begin{scope}[
  blue,
  every node/.style={circle, fill=blue, inner sep=1pt},
  ->/.style={my mid arrow},
  thick
]

\def\maxdepth{2}

\node at (0,0) {};

\foreach \dx/\dy in {1/0, -1/0, 0/1, 0/-1} {
  \node at (\dx,\dy) {};

  \pgfmathtruncatemacro\px{2*\dx}
  \pgfmathtruncatemacro\py{2*\dy}
  \draw[->] (\dx,\dy) -- (\px,\py);
  \node at (\px,\py) {};

  \pgfmathtruncatemacro\pxx{3*\dx}
  \pgfmathtruncatemacro\pyy{3*\dy}
}

\foreach \dx/\dy in {-1/0, 0/1} {
  \pgfmathtruncatemacro\px{2*\dx}
  \pgfmathtruncatemacro\py{2*\dy}
  \draw[->] (\dx+1,\dy) -- (\px+1,\py);
  \node at (\px+1,\py) {};
}

\foreach \dx/\dy in {1/0, 0/1} {
  \pgfmathtruncatemacro\px{2*\dx}
  \pgfmathtruncatemacro\py{2*\dy}
  \draw[->] (\dx-1,\dy) -- (\px-1,\py);
  \node at (\px-1,\py) {};
}

\foreach \dx/\dy in {0/-1} {
  \pgfmathtruncatemacro\px{2*\dx}
  \pgfmathtruncatemacro\py{2*\dy}
  \draw[->] (\dx,\dy+1) -- (\px,\py+1);
  \node at (\px,\py+1) {};
}

\foreach \dx/\dy in {1/0, -1/0, 0/1} {
  \pgfmathtruncatemacro\px{2*\dx}
  \pgfmathtruncatemacro\py{2*\dy}
  \draw[->] (\dx,\dy-1) -- (\px,\py-1);
  \node at (\px,\py-1) {};
}

\foreach \dx/\dy in {-1/0, 0/1} {
  \pgfmathtruncatemacro\px{2*\dx}
  \pgfmathtruncatemacro\py{2*\dy}
  \draw[->] (\dx+1,\dy-1) -- (\px+1,\py-1);
  \node at (\px+1,\py-1) {};
}

\foreach \dx/\dy in {1/0, 0/1} {
  \pgfmathtruncatemacro\px{2*\dx}
  \pgfmathtruncatemacro\py{2*\dy}
  \draw[->] (\dx-1,\dy-1) -- (\px-1,\py-1);
  \node at (\px-1,\py-1) {};
}

\foreach \dx/\dy in {1/0, -1/0} {
  \pgfmathtruncatemacro\px{2*\dx}
  \pgfmathtruncatemacro\py{2*\dy}
  \draw[->] (\dx,\dy-2) -- (\px,\py-2);
  \node at (\px,\py-2) {};
}

\foreach \dx/\dy in {-1/0} {
  \pgfmathtruncatemacro\px{2*\dx}
  \pgfmathtruncatemacro\py{2*\dy}
  \draw[->] (\dx+1,\dy-2) -- (\px+1,\py-2);
  \node at (\px+1,\py-2) {};
}

\foreach \dx/\dy in {1/0} {
  \pgfmathtruncatemacro\px{2*\dx}
  \pgfmathtruncatemacro\py{2*\dy}
  \draw[->] (\dx-1,\dy-2) -- (\px-1,\py-2);
  \node at (\px-1,\py-2) {};
}

\foreach \dx/\dy in {0/1} {
  \pgfmathtruncatemacro\px{2*\dx}
  \pgfmathtruncatemacro\py{2*\dy}
  \draw[->] (\dx+2,\dy) -- (\px+2,\py);
  \node at (\px+2,\py) {};
}

\foreach \dx/\dy in {0/1} {
  \pgfmathtruncatemacro\px{2*\dx}
  \pgfmathtruncatemacro\py{2*\dy}
  \draw[->] (\dx-2,\dy) -- (\px-2,\py);
  \node at (\px-2,\py) {};
}

\foreach \dx/\dy in {0/1} {
  \pgfmathtruncatemacro\px{2*\dx}
  \pgfmathtruncatemacro\py{2*\dy}
  \draw[->] (\dx+2,\dy-1) -- (\px+2,\py-1);
  \node at (\px+2,\py-1) {};
}

\foreach \dx/\dy in {0/1} {
  \pgfmathtruncatemacro\px{2*\dx}
  \pgfmathtruncatemacro\py{2*\dy}
  \draw[->] (\dx-2,\dy-1) -- (\px-2,\py-1);
  \node at (\px-2,\py-1) {};
}

\end{scope}

\foreach \x in {-2,...,2} {
  \node[purple] at (\x,3) {};
}
\node[purple] at (0,-3) {};
\foreach \y in {-2,...,0} {
  \node[purple] at (3,\y) {};
  \node[purple] at (-3,\y) {};
}

\end{tikzpicture}%
}

\newcommand{\AcceptorNotTrim}{%
\begin{tikzpicture}[
  ->,
  >=stealth,
  shorten >=1pt,
  auto,
  thick,
  scale=0.8,
  transform shape
]

\path[use as bounding box] (-3,-3.4) rectangle (3,2);

\node[state] (i)
  [ellipse,fill=blue,draw=none,circular drop shadow,text=white]
  at (-2,0) {$\qstart$};

\node[state] (q1)
  [ellipse,fill=blue,draw=none,circular drop shadow,text=white]
  at (0,-2) {$q_1$};

\node[state] (q2)
  [ellipse,fill=ForestGreen,draw=none,circular drop shadow,text=white]
  at (0,0) {$q_2$};

\node[state] (q3)
  [ellipse,fill=blue,draw=none,circular drop shadow,text=white]
  at (2,1) {$q_3$};

\node[state] (q4)
  [ellipse,fill=ForestGreen,draw=none,circular drop shadow,text=white]
  at (2,-1) {$q_4$};

\node[state] (q5)
  [ellipse,fill=blue,draw=none,circular drop shadow,text=white]
  at (2,-3) {$q_5$};

\path[->]
  (i) edge[bend left] node {$02$} (q2)
      edge[bend right,swap] node {$1$} (q2);

\path[->]
  (q1) edge[loop left] node {$0$} ()
       edge[swap] node {$1$} (q2);

\path[->]
  (q2) edge node {$1$} (q3)
       edge[swap] node {$0$} (q4);

\path[->]
  (q3) edge[loop right] node {$0$} ();

\path[->]
  (q4) edge node {$1$} (q3)
       edge[bend left] node {$1$} (q5);

\path[->]
  (q5) edge[bend left] node {$2$} (q4);

\end{tikzpicture}%
}

\newcommand{\AcceptorTrim}{%
\begin{tikzpicture}[
  ->,
  >=stealth,
  shorten >=1pt,
  auto,
  thick,
  scale=0.8,
  transform shape
]

\path[use as bounding box] (-3,-3.4) rectangle (3,2);

\node[state] (i)
  [ellipse,fill=blue,draw=none,circular drop shadow,text=white]
  at (-2,0) {$\qstart$};

\node[state] (q2)
  [ellipse,fill=ForestGreen,draw=none,circular drop shadow,text=white]
  at (0,0) {$q_2$};

\node[state] (q4)
  [ellipse,fill=ForestGreen,draw=none,circular drop shadow,text=white]
  at (2,-1) {$q_4$};

\node[state] (q5)
  [ellipse,fill=blue,draw=none,circular drop shadow,text=white]
  at (2,-3) {$q_5$};

\path[->]
  (i) edge[bend left] node {$02$} (q2)
      edge[bend right,swap] node {$1$} (q2);

\path[->]
  (q2) edge[swap] node {$0$} (q4);

\path[->]
  (q4) edge[bend left] node {$1$} (q5);

\path[->]
  (q5) edge[bend left] node {$2$} (q4);

\end{tikzpicture}%
}

\newcommand{\RollerZSquared}{%
\begin{tikzpicture}[black,scale=0.8, every node/.style={circle, fill=black, inner sep=1pt}]
  \def\maxX{2}
  \def\maxY{2}

  \foreach \x in {-2,...,2} {
    \foreach \y in {-2,...,2} {
      \ifnum \x<\maxX
        \draw (\x,\y) -- ({\x+1},\y);
      \fi
      \ifnum \y<\maxY
        \draw (\x,\y) -- (\x,{\y+1});
      \fi
      \node at (\x,\y) {};
    }
  }

\begin{scope}[blue]
    \foreach \x in {-2,...,2} {
  \draw[dashed] (\x,2) -- (\x,2.7);
  \draw[dashed] (\x,-2) -- (\x,-2.7);
  }
  \foreach \y in {-2,...,2} {
  \draw[dashed] (2,\y) -- (2.7,\y);
  \draw[dashed] (-2,\y) -- (-2.7,\y);
  }

\draw[dashed] (2,2) -- (2.7,2.7);
\draw[dashed] (-2,2) -- (-2.7,2.7);
\draw[dashed] (2,-2) -- (2.7,-2.7);
\draw[dashed] (-2,-2) -- (-2.7,-2.7);
\end{scope}
\node at (0,0) {};

\tikzset{
  my mid arrow/.style={
    postaction={decorate},
    decoration={markings, mark=at position 0.7 with {\arrow{Latex}}}
  }
}
\begin{scope}[blue,every node/.style={circle, fill=blue, inner sep=1pt},  ->/.style={my mid arrow}, thick]
  \def\maxdepth{2}

  \node at (0,0) {};

  \foreach \dx/\dy in {1/0, -1/0, 0/1, 0/-1} {
     \node at (\dx,\dy) {};
    
    \pgfmathtruncatemacro\px{2*\dx}
    \pgfmathtruncatemacro\py{2*\dy}
    \draw[->] (\dx,\dy) -- (\px,\py);
    \node at (\px,\py) {};

    \pgfmathtruncatemacro\pxx{3*\dx}
    \pgfmathtruncatemacro\pyy{3*\dy}
  }

  \foreach \dx/\dy in {1/1, -1/1, -1/-1, 1/-1} {
    \draw[->] (0,0) -- (\dx,\dy);
    \node at (\dx,\dy) {};

    \pgfmathtruncatemacro\xB{2*\dx}
    \pgfmathtruncatemacro\yB{2*\dy}
    \draw[->] (\dx,\dy) -- (\xB,\yB);
    \node at (\xB,\yB) {};

    \pgfmathtruncatemacro\px{2*\dx + \dy}
    \pgfmathtruncatemacro\py{2*\dy + \dx}
  }
\foreach \dx/\dy in {-1/0, 0/1, 0/-1}{
 \pgfmathtruncatemacro\px{2*\dx}
    \pgfmathtruncatemacro\py{2*\dy}
    \draw[->] (\dx+1,\dy) -- (\px+1,\py);
    \node at (\px+1,\py) {};}

\foreach \dx/\dy in {1/0, 0/1, 0/-1}{
 \pgfmathtruncatemacro\px{2*\dx}
    \pgfmathtruncatemacro\py{2*\dy}
   \draw[->] (\dx-1,\dy) -- (\px-1,\py);
   \node at (\px-1,\py) {};}

\foreach \dx/\dy in {1/0, -1/0, 0/-1}{
 \pgfmathtruncatemacro\px{2*\dx}
    \pgfmathtruncatemacro\py{2*\dy}
   \draw[->] (\dx,\dy+1) -- (\px,\py+1);
   \node at (\px,\py+1) {};}

\foreach \dx/\dy in {1/0, -1/0, 0/1}{
 \pgfmathtruncatemacro\px{2*\dx}
    \pgfmathtruncatemacro\py{2*\dy}
   \draw[->] (\dx,\dy-1) -- (\px,\py-1);
   \node at (\px,\py-1) {};}

\end{scope}

  \foreach \x in {-2,...,2} {
  \node[purple] at (\x,3) {};
  \node[purple] at (\x,-3) {};
  }
  \foreach \y in {-2,...,2} {
  \node[purple] at (3,\y) {};
  \node[purple] at (-3,\y) {};
  }
  \node[purple] at (3,3) {};
  \node[purple] at (3,-3) {};
  \node[purple] at (-3,3) {};
  \node[purple] at (-3,-3) {};
\end{tikzpicture}%
}

\newcommand{\normalDiagTree}{%
\begin{tikzpicture}[black,scale=1, every node/.style={circle, fill=black, inner sep=1pt}]
  \def\maxX{2}
  \def\maxY{2}

  \foreach \x in {-2,...,2} {
    \foreach \y in {-2,...,2} {
      \ifnum \x<\maxX
        \draw (\x,\y) -- ({\x+1},\y);
      \fi
      \ifnum \y<\maxY
        \draw (\x,\y) -- (\x,{\y+1});
      \fi
      \node at (\x,\y) {};
    }
  }

    \foreach \x in {-2,...,2} {
  \draw[dashed] (\x,2) -- (\x,2.7);
  \draw[dashed] (\x,-2) -- (\x,-2.7);
  }
  \foreach \y in {-2,...,2} {
  \draw[dashed] (2,\y) -- (2.7,\y);
  \draw[dashed] (-2,\y) -- (-2.7,\y);
  }
  
\node at (0,0) {};

\tikzset{
  my mid arrow/.style={
    postaction={decorate},
    decoration={markings, mark=at position 0.7 with {\arrow{Latex}}}
  }
}
\begin{scope}[blue,every node/.style={circle, fill=blue, inner sep=1pt},  ->/.style={my mid arrow}, thick]
  \def\maxdepth{2}

  \node at (0,0) {};

  \foreach \dx/\dy in {1/0, -1/0, 0/1, 0/-1} {
     \node at (\dx,\dy) {};
    
    \pgfmathtruncatemacro\px{2*\dx}
    \pgfmathtruncatemacro\py{2*\dy}
    \draw[->] (\dx,\dy) -- (\px,\py);
    \node at (\px,\py) {};

    \pgfmathtruncatemacro\pxx{3*\dx}
    \pgfmathtruncatemacro\pyy{3*\dy}
  }

  \foreach \dx/\dy in {1/1, -1/1, -1/-1, 1/-1} {
    \draw[->] (0,0) -- (\dx,\dy);
    \node at (\dx,\dy) {};

    \pgfmathtruncatemacro\xB{2*\dx}
    \pgfmathtruncatemacro\yB{2*\dy}
    \draw[->] (\dx,\dy) -- (\xB,\yB);
    \node at (\xB,\yB) {};

    \pgfmathtruncatemacro\px{2*\dx + \dy}
    \pgfmathtruncatemacro\py{2*\dy + \dx}
  }
\foreach \dx/\dy in {-1/0, 0/1, 0/-1}{
 \pgfmathtruncatemacro\px{2*\dx}
    \pgfmathtruncatemacro\py{2*\dy}
    \draw[->] (\dx+1,\dy) -- (\px+1,\py);
    \node at (\px+1,\py) {};}

\foreach \dx/\dy in {1/0, 0/1, 0/-1}{
 \pgfmathtruncatemacro\px{2*\dx}
    \pgfmathtruncatemacro\py{2*\dy}
   \draw[->] (\dx-1,\dy) -- (\px-1,\py);
   \node at (\px-1,\py) {};}

\foreach \dx/\dy in {1/0, -1/0, 0/-1}{
 \pgfmathtruncatemacro\px{2*\dx}
    \pgfmathtruncatemacro\py{2*\dy}
   \draw[->] (\dx,\dy+1) -- (\px,\py+1);
   \node at (\px,\py+1) {};}

\foreach \dx/\dy in {1/0, -1/0, 0/1}{
 \pgfmathtruncatemacro\px{2*\dx}
    \pgfmathtruncatemacro\py{2*\dy}
   \draw[->] (\dx,\dy-1) -- (\px,\py-1);
   \node at (\px,\py-1) {};}

\end{scope}
\end{tikzpicture}
}

\newcommand{\PathAutomaton}{%
\begin{tikzpicture}[->,>=stealth,shorten >=1pt,auto, thick,scale=0.7,transform shape]
\node[state] (i) [ellipse,fill=blue,draw=none,circular drop shadow,text=white] at (0,0) {$\qstart$}; 
\node[state] (e) [ellipse,fill=purple,draw=none,circular drop shadow,text=white]   at (2,-2) {}; 
\node[state] (e1) [ellipse,fill=purple,draw=none,circular drop shadow,text=white] at (4,-4) {}; 
\node[state] (eid1) [ellipse,fill=purple,draw=none,circular drop shadow,text=white] at (7,-1) {}; 
\node[state] (eid2) [ellipse,fill=blue,draw=none,circular drop shadow,text=white] at (7,-3) {}; 
\node[state] (n) [ellipse,fill=purple,draw=none,circular drop shadow,text=white] at (2,2) {}; 
\node[state] (ne) [ellipse,fill=purple,draw=none,circular drop shadow,text=white] at (3,0) {}; 
\node[state] (ne1) [ellipse,fill=blue,draw=none,circular drop shadow,text=white]   at (5,0) {}; 
\node[state] (nid1) [ellipse,fill=purple,draw=none,circular drop shadow,text=white] at (7,4) {}; 
\node[state] (nid2) [ellipse,fill=blue,draw=none,circular drop shadow,text=white] at (7,2) {}; 
\node[state,] (wid1) [ellipse,fill=blue,draw=none,circular drop shadow,text=white] at (0,-3) {}; 
\node[state,] (wid2) [ellipse,fill=purple,draw=none,circular drop shadow,text=white] at (0,-5) {}; 
\node[state,] (nw) [ellipse,fill=purple,draw=none,circular drop shadow,text=white] at (0,3) {}; 
\node[state,] (nw1) [ellipse,fill=blue,draw=none,circular drop shadow,text=white] at (-2,5) {}; 
\node[state,] (nw2) [ellipse,fill=blue,draw=none,circular drop shadow,text=white] at (2,5) {}; 

\path[->] 
   (i) edge[swap]  node[pos=0.8] {$(0,\varepsilon)$} (e)
       edge[]  node {$(1,\varepsilon)$} (ne)
       edge[]  node[pos=0.8] {$(2, \varepsilon)$} (n)
       edge[]  node[] {$(3,\varepsilon)$} (nw)
       edge[swap]  node[pos=0.5] {$(4,\varepsilon)$} (wid1);

\path[->] 
   (wid1) edge[bend right, swap]  node[pos=0.5] {$(4,\varepsilon)$} (wid2);

\path[->] 
   (wid2) edge[bend right, swap]  node[pos=0.5] {$(\varepsilon,4)$} (wid1);

\path[->] 
   (ne) edge[bend right, swap]  node[pos=0.5] {$(\varepsilon,1)$} (ne1);

\path[->] 
   (ne1) edge[bend right, swap]  node[pos=0.5] {$(1,\varepsilon)$} (ne)
         edge[bend left]  node[pos=0.5] {$(0,\varepsilon)$} (e)
         edge[bend right, swap]  node[pos=0.5] {$(2,\varepsilon)$} (n);

\path[->] 
   (e) edge[swap]  node[pos=0.5] {$(\varepsilon,0)$} (e1);

\path[->] 
   (e1) edge[bend right]  node[pos=0.5] {$(\varepsilon,0)$} (eid2);

\path[->] 
   (eid1) edge[bend left]  node[pos=0.5] {$(\varepsilon,0)$} (eid2);

\path[->] 
   (eid2) edge[bend left]  node[pos=0.5] {$(0,\varepsilon)$} (eid1);
   
\path[->] 
   (n) edge[bend left]  node[pos=0.3] {$(\varepsilon,1)$} (nid2);

\path[->] 
   (nid1) edge[bend right, swap]  node[pos=0.5] {$(\varepsilon,2)$} (nid2);

\path[->] 
   (nid2) edge[bend right, swap]  node[pos=0.5] {$(2,\varepsilon)$} (nid1);

\path[->] 
   (nw) edge[swap]  node[pos=0.5] {$(\varepsilon,2)$} (nw2)
        edge[bend right,swap]  node[pos=0.5] {$(\varepsilon,3)$} (nw1);

\path[->] 
   (nw2) edge[bend left,swap]  node[pos=0.5] {$(2,\varepsilon)$} (nid1);

\path[->] 
   (nw1) edge[out=240, in=170]  node[pos=0.5] {$(4,\varepsilon)$} (wid1)
         edge[bend right,swap]  node[pos=0.5] {$(3,\varepsilon)$} (nw);

\end{tikzpicture}%
}

\newcommand{\DelayedAutomaton}{%
\begin{tikzpicture}[->,>=stealth,shorten >=1pt,auto, thick,scale=0.8,transform shape]
\tikzstyle{every node}=[font=\tiny]
   \node[state] (i) [ellipse,fill=blue,draw=none,circular drop shadow,text=white,minimum size=0.5cm] at (0,0) {$\varepsilon$}; 
   \node[state] (i0) [ellipse,fill=purple,draw=none,circular drop shadow,text=white,minimum size=0.5cm] at (1.5,-1.5) {$0$}; 
   \node[state] (i1) [ellipse,fill=purple,draw=none,circular drop shadow,text=white,minimum size=0.5cm] at (1.5,0) {$1$}; 
   \node[state] (i2) [ellipse,fill=purple,draw=none,circular drop shadow,text=white,minimum size=0.5cm] at (1.5,1.5) {$2$}; 
   \node[state] (i3) [ellipse,fill=purple,draw=none,circular drop shadow,text=white,minimum size=0.5cm] at (0,1.5) {$3$}; 
   \node[state] (i4) [ellipse,fill=purple,draw=none,circular drop shadow,text=white,minimum size=0.5cm] at (0,-1.5) {$4$}; 
   \node[state] (e) [ellipse,fill=blue,draw=none,circular drop shadow,text=white,minimum size=0.5cm]   at (3,-3) {$0$}; 
   \node[state] (e1) [ellipse,fill=blue,draw=none,circular drop shadow,text=white,minimum size=0.5cm] at (4,-4) {$0$}; 
   \node[state] (eid1) [ellipse,fill=blue,draw=none,circular drop shadow,text=white,minimum size=0.5cm] at (8,-1) {$0$}; 
   \node[state] (eid2) [ellipse,fill=blue,draw=none,circular drop shadow,text=white,minimum size=0.5cm] at (8,-3) {$0$}; 
   \node[state] (n) [ellipse,fill=blue,draw=none,circular drop shadow,text=white,minimum size=0.5cm] at (3,3) {$2$}; 
   \node[state] (ne) [ellipse,fill=purple,draw=none,circular drop shadow,text=white,minimum size=0.5cm] at (4,0) {$1$}; 
   \node[state] (ne') [ellipse,fill=purple,draw=none,circular drop shadow,text=white,minimum size=0.5cm] at (4,1.5) {$2$}; 
   \node[state] (ne'') [ellipse,fill=purple,draw=none,circular drop shadow,text=white,minimum size=0.5cm] at (4,-1.5) {$0$}; 
    \node[state] (ne1) [ellipse,fill=purple,draw=none,circular drop shadow,text=white,minimum size=0.5cm]   at (6,0) {$1$}; 
     \node[state] (ne1') [ellipse,fill=purple,draw=none,circular drop shadow,text=white,minimum size=0.5cm]   at (6,1.5) {$2$}; 
      \node[state] (ne1'') [ellipse,fill=purple,draw=none,circular drop shadow,text=white,minimum size=0.5cm]   at (6,-1.5) {$0$}; 
   \node[state] (nid1) [ellipse,fill=blue,draw=none,circular drop shadow,text=white,minimum size=0.5cm] at (8,5) {$2$}; 
   \node[state] (nid2) [ellipse,fill=blue,draw=none,circular drop shadow,text=white,minimum size=0.5cm] at (8,3) {$2$}; 
   \node[state,] (wid1) [ellipse,fill=blue,draw=none,circular drop shadow,text=white,minimum size=0.5cm] at (0,-3) {$4$}; 
   \node[state,] (wid2) [ellipse,fill=blue,draw=none,circular drop shadow,text=white,minimum size=0.5cm] at (0,-5) {$4$}; 
   \node[state,] (nw) [ellipse,fill=purple,draw=none,circular drop shadow,text=white,minimum size=0.5cm] at (0,4) {$3$}; 
   \node[state,] (nw') [ellipse,fill=purple,draw=none,circular drop shadow,text=white,minimum size=0.5cm] at (-1.5,4) {$4$};
   \node[state,] (nw'') [ellipse,fill=purple,draw=none,circular drop shadow,text=white,minimum size=0.5cm] at (1.5,4) {$2$};
   \node[state,] (nw1') [ellipse,fill=purple,draw=none,circular drop shadow,text=white,minimum size=0.5cm] at (-3,6) {$4$}; 
    \node[state,] (nw1) [ellipse,fill=purple,draw=none,circular drop shadow,text=white,minimum size=0.5cm] at (0,6) {$3$}; 
   \node[state,] (nw2) [ellipse,fill=blue,draw=none,circular drop shadow,text=white,minimum size=0.5cm] at (2,6) {$2$}; 

       \path[->] 
       (i) edge[swap]  node[pos=0.8] {$(0,\varepsilon)$} (i0)
           edge[]  node {$(1,\varepsilon)$} (i1)
           edge[]  node[pos=0.8] {$(2, \varepsilon)$} (i2)
           edge[]  node[] {$(3,\varepsilon)$} (i3)
           edge[swap]  node[pos=0.5] {$(4,\varepsilon)$} (i4);

    \path[->] 
       (i4) edge[swap]  node[pos=0.5] {$(4,\varepsilon)$} (wid1);
      \path[->] 
       (wid1) edge[bend right, swap]  node[pos=0.5] {$(4,\varepsilon)$} (wid2);
       \path[->] 
       (wid2) edge[bend right, swap]  node[pos=0.5] {$(\varepsilon,4)$} (wid1);

        \path[->] 
       (i1) edge[]  node[pos=0.5] {$(1,\varepsilon)$} (ne)
           edge[]  node[pos=0.7] {$(2,\varepsilon)$} (ne')
           edge[swap]  node[pos=0.5] {$(0,\varepsilon)$} (ne'');
       \path[->] 
       (ne) edge[bend right, swap]  node[pos=0.5] {$(\varepsilon,1)$} (ne1);

       \path[->] 
       (ne1) edge[bend right, swap]  node[pos=0.5] {$(1,\varepsilon)$} (ne)
             edge[bend left]  node[pos=0.8] {$(0,\varepsilon)$} (ne'')
             edge[bend right, swap]  node[pos=0.8] {$(2,\varepsilon)$} (ne');
        \path[->] 
       (ne') edge[in=110,out=70]  node[pos=0.5] {$(\varepsilon,1)$} (ne1');
       \path[->] 
       (ne'') edge[out=-70,in=-110, swap]  node[pos=0.5] {$(\varepsilon,1)$} (ne1'');
       \path[->] 
       (ne1') edge[out=30,in=20,swap]  node[pos=0.5] {$(2,\varepsilon)$} (n);
       \path[->] 
       (ne1'') edge[out=-30,in=-20]  node[pos=0.5] {$(0,\varepsilon)$} (e);

    \path[->] 
       (i0) edge[swap]  node[pos=0.5] {$(0,\varepsilon)$} (e);
      \path[->] 
       (e) edge[swap]  node[pos=0.5] {$(\varepsilon,0)$} (e1);
    \path[->] 
       (e1) edge[bend right]  node[pos=0.3] {$(\varepsilon,0)$} (eid2);
    \path[->] 
       (eid1) edge[bend left]  node[pos=0.5] {$(\varepsilon,0)$} (eid2);
    \path[->] 
       (eid2) edge[bend left]  node[pos=0.5] {$(0,\varepsilon)$} (eid1);

    \path[->] 
       (i2) edge[]  node[pos=0.5] {$(2,\varepsilon)$} (n);
    \path[->] 
       (n) edge[bend left]  node[pos=0.5] {$(\varepsilon,1)$} (nid2);

    \path[->] 
       (nid1) edge[bend right, swap]  node[pos=0.5] {$(\varepsilon,2)$} (nid2);
    \path[->] 
       (nid2) edge[bend right, swap]  node[pos=0.5] {$(2,\varepsilon)$} (nid1);

    \path[->] 
       (i3) edge[]  node[pos=0.8] {$(3,\varepsilon)$} (nw)
           edge[]  node[pos=0.5] {$(4,\varepsilon)$} (nw')
           edge[]  node[pos=0.7] {$(2,\varepsilon)$} (nw'');
    \path[->] 
       (nw) edge[bend right,swap]  node[pos=0.5] {$(\varepsilon,3)$} (nw1);
    \path[->] 
       (nw'') edge[swap]  node[pos=0.5] {$(\varepsilon,2)$} (nw2);
    \path[->] 
       (nw') edge[]  node[pos=0.5] {$(\varepsilon,3)$} (nw1');
    \path[->] 
       (nw2) edge[bend left,swap]  node[pos=0.5] {$(2,\varepsilon)$} (nid1);
    \path[->] 
       (nw1') edge[out=240, in=170]  node[pos=0.5] {$(4,\varepsilon)$} (wid1);
    \path[->] 
       (nw1)  edge[bend right,swap]  node[pos=0.5] {$(3,\varepsilon)$} (nw)
              edge[bend left]  node[pos=0.2] {$(2,\varepsilon)$} (nw'')
              edge[bend right,swap]  node[pos=0.2] {$(4,\varepsilon)$} (nw');
\end{tikzpicture}%
}

\newcommand{\ConstructedTransducer}{%
\begin{tikzpicture}[->,>=stealth,shorten >=1pt,auto, thick,scale=0.5,transform shape]
  \node[state] (i) [ellipse,fill=blue,draw=none,circular drop shadow,text=white] at (0,0) {$\qstart$}; 
   \node[state] (e) [ellipse,fill=blue,draw=none,circular drop shadow,text=white]   at (2,-2) {}; 
   \node[state] (e1) [ellipse,fill=blue,draw=none,circular drop shadow,text=white] at (4,-4) {}; 
   \node[state] (n) [ellipse,fill=blue,draw=none,circular drop shadow,text=white] at (2,2) {}; 
   \node[state] (ne) [ellipse,fill=blue,draw=none,circular drop shadow,text=white] at (4,0) {}; 
   \node[state] (nid) [ellipse,fill=blue,draw=none,circular drop shadow,text=white] at (4,4) {}; 
   \node[state,] (wid1) [ellipse,fill=blue,draw=none,circular drop shadow,text=white] at (0,-3) {}; 
   \node[state,] (nw) [ellipse,fill=blue,draw=none,circular drop shadow,text=white] at (0,3) {}; 
   \node[state,] (nw1) [ellipse,fill=blue,draw=none,circular drop shadow,text=white] at (-2,5) {}; 

       \path[->] 
       (i) edge[swap]  node[pos=0.8] {$(0,\varepsilon)$} (e)
           edge[]  node {$(1,\varepsilon)$} (ne)
           edge[]  node[pos=0.8] {$(2,\varepsilon)$} (n)
           edge[]  node[] {$(3,\varepsilon)$} (nw)
           edge[swap]  node[pos=0.5] {$(4,\varepsilon)$} (wid1);

      \path[->] 
       (wid1) edge[loop below, swap]  node[pos=0.5] {$(4,4)$} ();

       \path[->] 
       (ne) edge[loop right]  node[pos=0.5] {$(1,1)$} ()
            edge[bend left]  node[pos=0.5] {$(0,1)$} (e)
            edge[bend right]  node[pos=0.5] {$(2,1)$} (n);

      \path[->] 
       (e)  edge[swap]  node[pos=0.5] {$(0,00)$} (e1);
    \path[->] 
       (e1)
            edge[loop right]  node[pos=0.5] {$(0,0)$} ();

    \path[->] 
       (n) edge[swap]  node[pos=0.3] {$(2,1)$} (nid);

    \path[->] 
       (nid) edge[loop right]  node[pos=0.5] {$(2,2)$} ();

    \path[->] 
       (nw) edge[loop above]  node[pos=0.5] {$(3,3)$} ()
       edge[]  node[pos=0.5] {$(2,2)$} (nid)
       edge[]  node[pos=0.5] {$(4,3)$} (nw1);
    \path[->] 
       (nw1) edge[out=240, in=170]  node[pos=0.5] {$(4,\varepsilon)$} (wid1);
\end{tikzpicture}%
}

\newcommand{\TwoUltrafilters}{%
\begin{tikzpicture}[black,scale=0.8, every node/.style={circle, fill=black, inner sep=1pt}]
  \def\maxX{2}
  \def\maxY{2}

  \foreach \x in {-2,...,2} {
    \foreach \y in {-2,...,2} {
      \ifnum \x<\maxX
        \draw (\x,\y) -- ({\x+1},\y);
      \fi
      \ifnum \y<\maxY
        \draw (\x,\y) -- (\x,{\y+1});
      \fi
      \node at (\x,\y) {};
    }
  }
  \foreach \x in {-2,...,2} {
  \draw[dashed] (\x,2) -- (\x,2.7);
  \draw[dashed] (\x,-2) -- (\x,-2.7);
  }
  \foreach \y in {-2,...,2} {
  \draw[dashed] (2,\y) -- (2.7,\y);
  \draw[dashed] (-2,\y) -- (-2.7,\y);
  }

\begin{scope}[blue,thick]
      \foreach \x in {-1.5,...,1.5} {
  \draw[] (\x,-2) -- (\x,2);
  \draw[dashed] (\x,2) -- (\x,2.7);
  \draw[dashed] (\x,-2) -- (\x,-2.7);
  }
  \foreach \y in {-1.5,...,1.5} {
  \draw[] (-2,\y) -- (2,\y);
  \draw[dashed] (2,\y) -- (2.7,\y);
  \draw[dashed] (-2,\y) -- (-2.7,\y);
  }

  \node[purple] at (0,0) {};

  \draw[-Stealth] (0,0.5) -- (0,0.3); 
  \draw[-Stealth] (0,1.5) -- (0,1.3);
  \draw[-Stealth] (0,-0.5) -- (0,-0.3); 
  \draw[-Stealth] (0,-1.5) -- (0,-1.3);

  \draw[-Stealth] (0.5,0) -- (0.3,0);
  \draw[-Stealth] (1.5,0) -- (1.3,0);
  
  \draw[-Stealth] (-0.5,0) -- (-0.3,0);
  \draw[-Stealth] (-1.5,0) -- (-1.3,0);
\end{scope}

\begin{scope}[xshift=7cm]
  \def\maxX{2}
  \def\maxY{2}

  \foreach \x in {-2,...,2} {
    \foreach \y in {-2,...,2} {
      \ifnum \x<\maxX
        \draw (\x,\y) -- ({\x+1},\y);
      \fi
      \ifnum \y<\maxY
        \draw (\x,\y) -- (\x,{\y+1});
      \fi
      \node at (\x,\y) {};
    }
  }
  \foreach \x in {-2,...,2} {
  \draw[dashed] (\x,2) -- (\x,2.7);
  \draw[dashed] (\x,-2) -- (\x,-2.7);
  }
  \foreach \y in {-2,...,2} {
  \draw[dashed] (2,\y) -- (2.7,\y);
  \draw[dashed] (-2,\y) -- (-2.7,\y);
  }

\begin{scope}[blue,thick]
      \foreach \x in {-1.5,...,1.5} {
  \draw[] (\x,-2) -- (\x,2);
  \draw[dashed] (\x,2) -- (\x,2.7);
  \draw[dashed] (\x,-2) -- (\x,-2.7);
  }
  \foreach \y in {-1.5,...,1.5} {
  \draw[] (-2,\y) -- (2,\y);
  \draw[dashed] (2,\y) -- (2.7,\y);
  \draw[dashed] (-2,\y) -- (-2.7,\y);
  }

  \node[purple] at (3,0) {};

  \draw[-Stealth] (0,0.5) -- (0,0.3); 
  \draw[-Stealth] (0,1.5) -- (0,1.3);
  \draw[-Stealth] (0,-0.5) -- (0,-0.3); 
  \draw[-Stealth] (0,-1.5) -- (0,-1.3);
  \draw[-Stealth] (0.5,0) -- (0.7,0);
  \draw[-Stealth] (1.5,0) -- (1.7,0);
  \draw[-Stealth] (-0.5,0) -- (-0.3,0);
  \draw[-Stealth] (-1.5,0) -- (-1.3,0);
\end{scope}

\end{scope}
\end{tikzpicture}%
}

\newcommand{\CubePaths}{%
\begin{tikzpicture}[black,scale=1, every node/.style={circle, fill=black, inner sep=1pt}]
  \def\maxX{2}
  \def\maxY{2}

  \foreach \x in {-2,...,2} {
    \foreach \y in {-2,...,2} {
      \ifnum \x<\maxX
        \draw (\x,\y) -- ({\x+1},\y);
      \fi
      \ifnum \y<\maxY
        \draw (\x,\y) -- (\x,{\y+1});
      \fi
      \node at (\x,\y) {};
    }
  }

    \foreach \x in {-2,...,2} {
  \draw[dashed] (\x,2) -- (\x,2.7);
  \draw[dashed] (\x,-2) -- (\x,-2.7);
  }
  \foreach \y in {-2,...,2} {
  \draw[dashed] (2,\y) -- (2.7,\y);
  \draw[dashed] (-2,\y) -- (-2.7,\y);
  }
  
\node at (0,0) {};

\tikzset{
  my mid arrow/.style={
    postaction={decorate},
    decoration={markings, mark=at position 0.7 with {\arrow{Latex}}}
  }
}
\fill[pattern color=blue!50,pattern=north east lines,draw=blue!50] (-1,-1) rectangle (0,0);
\node[blue!50] at (-1,0){};
\node[blue!50] at (0,-1){};

\fill[pattern color=blue!50,pattern=north east lines,draw=blue!50] (0,0) rectangle (1,1);

\begin{scope}[blue,every node/.style={circle, fill=blue, inner sep=1pt},  ->/.style={my mid arrow}, thick]
\draw[->] (-1,-1) -- (0,0);
\draw[->] (0,0) -- (1,1);
\draw[->] (0,0) -- (0,1);
\draw[->] (0,0) -- (1,0);

\node at (-1,-1){};
\node [rectangle, draw=none, fill=none] () at (-1.2,-1.2){$v_1$};
\node at (0,0){};
\node [rectangle, draw=none, fill=none] () at (-0.2,0.2){$v_2$};
\node at (1,1){};
\node at (1,0){};
\node at (0,1){};
\end{scope}

\begin{scope}[xshift=7cm]

  \foreach \x in {-2,...,2} {
    \foreach \y in {-2,...,2} {
      \ifnum \x<\maxX
        \draw (\x,\y) -- ({\x+1},\y);
      \fi
      \ifnum \y<\maxY
        \draw (\x,\y) -- (\x,{\y+1});
      \fi
      \node at (\x,\y) {};
    }
  }

    \foreach \x in {-2,...,2} {
  \draw[dashed] (\x,2) -- (\x,2.7);
  \draw[dashed] (\x,-2) -- (\x,-2.7);
  }
  \foreach \y in {-2,...,2} {
  \draw[dashed] (2,\y) -- (2.7,\y);
  \draw[dashed] (-2,\y) -- (-2.7,\y);
  }
  
\node at (0,0) {};

\fill[pattern color=purple!50,pattern=north east lines,draw=purple!50] (-1,-1) rectangle (0,0);
\node[purple!50] at (-1,0){};
\node[purple!50] at (0,-1){};
\node[purple!50] at (-1,-1){};
\node[purple!50] at (-1,1){};
\node[purple!50] at (0,1){};

\fill[pattern color=purple!50,pattern=north east lines,draw=purple!50] (-1,0) rectangle (0,1);

\begin{scope}[blue,every node/.style={circle, fill=blue, inner sep=1pt},  ->/.style={my mid arrow}, thick]
\draw[->] (-1,0) -- (0,0);
\draw[->] (0,0) -- (1,0);

\node at (0,0){};
\node [rectangle, draw=none, fill=none] () at (0.2,0.2){$v_2$};
\node at (-1,0){};
\node [rectangle, draw=none, fill=none] () at (-1.2,0.2){$v_1$};
\node at (1,0){};
\end{scope}
\end{scope}
\end{tikzpicture}%
}

\newcommand{\CubicCones}{%
\begin{tikzpicture}[black,scale=1]
  \def\maxX{2}
  \def\maxY{2}

  \foreach \x in {-2,...,2} {
    \foreach \y in {-2,...,2} {
      \ifnum \x<\maxX
        \draw (\x,\y) -- ({\x+1},\y);
      \fi
      \ifnum \y<\maxY
        \draw (\x,\y) -- (\x,{\y+1});
      \fi
      \node[circle, fill=black, inner sep=1pt] at (\x,\y) {};
    }
  }
 \node at (-1.7,-1.8) {\small $x_0$};
    \foreach \x in {-2,...,2} {
  \draw[dashed] (\x,2) -- (\x,2.7);
  \draw[dashed] (\x,-2) -- (\x,-2.7);
  }
  \foreach \y in {-2,...,2} {
  \draw[dashed] (2,\y) -- (2.7,\y);
  \draw[dashed] (-2,\y) -- (-2.7,\y);
  }

\begin{scope}[every node/.style={circle, minimum size=1.3mm, fill=blue, inner sep=1pt}]
  \foreach \x in {0,...,2}{
  \foreach \y in {0,...,2}{
  \node[] at (\x,\y) {};
  }
  }
\end{scope}
 \node[blue] at (-0.3,-0.2) {\small $v$};
\begin{scope}[every node/.style={circle, minimum size=1.3mm, fill=purple, inner sep=1pt}]
  \foreach \y in {0,...,2}{
  \node at (-1,\y) {};
  }
\end{scope}
 \node[purple] at (-1.3,-0.2) {\small $w$};
  \end{tikzpicture}%
}

\newcommand{\NormalFormAcceptor}{%
\begin{tikzpicture}[->,>=stealth,shorten >=1pt,auto, thick, scale=0.9,transform shape]
   \node[state] (i) [ellipse,fill=ForestGreen,draw=none,circular drop shadow,text=white] at (0,0) {$\qstart$}; 
   \node[state] (x) [ellipse,fill=ForestGreen,draw=none,circular drop shadow,text=white]   at (-2.5,0) {}; 
   \node[state] (X) [ellipse,fill=ForestGreen,draw=none,circular drop shadow,text=white] at (2.5,0) {}; 
    \node[state] (y) [ellipse,fill=ForestGreen,draw=none,circular drop shadow,text=white]   at (0,-2.5) {}; 
   \node[state] (Y) [ellipse,fill=ForestGreen,draw=none,circular drop shadow,text=white] at (0,2.5) {};

       \path[->] 
       (i) 
            edge[]  node {$x^{-1}$} (x)
           edge[swap]  node {$x$} (X)
           edge[]  node {$y^{-1}$} (y)
           edge[swap]  node {$y$} (Y);
           
        \path[->]  
        (x) edge[loop left] node {$x^{-1}$} ()
            edge[] node {$y$} (Y)
            edge[swap] node {$y^{-1}$} (y);
        \path[->]
        (y) edge[loop below] node {$y^{-1}$} ();
        \path[->]
       (X) edge[loop right] node {$x$} ()
            edge[swap] node {$y$} (Y)
            edge[] node {$y^{-1}$} (y);
        \path[->]
        (Y) edge[loop above] node {$y$} ();
\end{tikzpicture}%
}

\newcommand{\SynchronousAcceptor}{%
\begin{tikzpicture}[->,>=stealth,shorten >=1pt,auto, thick, scale=0.7,transform shape]
   \node[state] (i) [ellipse,fill=blue,draw=none,circular drop shadow,text=white] at (0,0) {$\qstart$}; 
   \node[state] (x) [ellipse,fill=blue,draw=none,circular drop shadow,text=white]   at (-2,0) {}; 
   \node[state] (x1) [ellipse,fill=blue,draw=none,circular drop shadow,text=white] at (-4,0) {}; 
   \node[state] (x2) [ellipse,fill=blue,draw=none,circular drop shadow,text=white] at (-6,0) {}; 
   \node[state] (X) [ellipse,fill=blue,draw=none,circular drop shadow,text=white] at (2,0) {}; 
   \node[state] (X1) [ellipse,fill=blue,draw=none,circular drop shadow,text=white] at (4,0) {}; 
   \node[state] (X2) [ellipse,fill=blue,draw=none,circular drop shadow,text=white] at (6,0) {}; 
    \node[state] (y) [ellipse,fill=blue,draw=none,circular drop shadow,text=white]   at (0,-4) {}; 
    \node[state] (y1) [ellipse,fill=blue,draw=none,circular drop shadow,text=white] at (0,-6) {}; 
    \node[state] (y2) [ellipse,fill=ForestGreen,draw=none,circular drop shadow,text=white] at (4,-6) {}; 
   \node[state] (Y) [ellipse,fill=blue,draw=none,circular drop shadow,text=white] at (0,4) {}; 
   \node[state] (Y1) [ellipse,fill=blue,draw=none,circular drop shadow,text=white] at (0,6) {}; 
   \node[state] (Y2) [ellipse,fill=blue,draw=none,circular drop shadow,text=white] at (0,8) {}; 
   \node[state,] (Y3) [ellipse,fill=ForestGreen,draw=none,circular drop shadow,text=white] at (0,10) {};

       \path[->] 
       (i) 
            edge[bend right, swap]  node[pos=0.45] {$(x^{-1},\varepsilon)$} (x)
           edge[bend left]  node[pos=0.45] {$(x,\varepsilon)$} (X)
           edge[]  node {$(y^{-1},\varepsilon)$} (y)
           edge[swap]  node {$(y, \varepsilon)$} (Y);
           
         \path[->]
       (x) edge[bend left] node {$(\varepsilon,x^{-1})$} (x1);
        \path[->]
       (x1) edge[bend left,swap]  node {$(y, \varepsilon)$} (Y)
            edge[bend left,swap]  node {$(\myendmarker, \varepsilon)$} (Y2)
            edge[bend right,swap, near start]  node {$(y^{-1}, \varepsilon)$} (y)
            edge[bend right,swap] node {$(x^{-1}, \varepsilon)$} (x2);
        \path[->]
       (x2) edge[bend right,swap] node {$(\varepsilon,x^{-1})$} (x1);
         \path[->]
       (X) edge[bend right,swap] node {$(\varepsilon,x)$} (X1);
        \path[->]
       (X1) edge[bend right]  node {$(y, \varepsilon)$} (Y)
            edge[bend right]  node {$(\myendmarker, \varepsilon)$} (Y2)
            edge[bend left, near start]  node {$(y^{-1}, \varepsilon)$} (y)
            edge[bend left] node {$(x, \varepsilon)$} (X2);
        \path[->]
       (X2) edge[bend left] node {$(\varepsilon,x)$} (X1);
        \path[->]
        (y) edge[bend left] node {$(\varepsilon,y^{-1})$} (y1)
            edge[bend left,near end] node {$(\varepsilon,\myendmarker)$} (y2);
        \path[->]
        (y1) edge[bend left] node {$(y^{-1},\varepsilon)$} (y);
        \path[->]
        (y2) edge[loop left] node {$(\myendmarker,\varepsilon)$} ();
        \path[->]
        (Y) edge[bend right,swap] node {$(\varepsilon,y)$} (Y1);
        \path[->]
        (Y1) edge[bend right,swap] node {$(y,\varepsilon)$} (Y)
            edge[bend left,swap] node {$(\myendmarker,\varepsilon)$} (Y2);
        \path[->]
        (Y2) edge[bend right,swap] node {$(\varepsilon,y)$} (Y3);
        \path[->]
        (Y3) edge[loop right] node {$(\varepsilon,\myendmarker)$} ();
\end{tikzpicture}%
}